\documentclass[reqno,11pt]{amsart}
\usepackage[T1]{fontenc}
\usepackage{lmodern,amsmath,amssymb,amsthm,mathtools,microtype}
\usepackage[a4paper,margin=1in]{geometry}
\usepackage{enumitem,xcolor,tikz,booktabs,array}
\usepackage[colorlinks=true,linkcolor=blue,citecolor=blue,urlcolor=blue,linktoc=all]{hyperref}
\usepackage{bookmark}
\hypersetup{pdftitle={Sampling densities and functional limits for elephant random walks},pdfsubject={ERW, revised manuscript version}}
\definecolor{navy}{RGB}{29,64,103}
\definecolor{sea}{RGB}{14,107,89}
\allowdisplaybreaks[2]
\setlist[enumerate]{itemsep=3pt,topsep=4pt,leftmargin=2.2em}
\numberwithin{equation}{section}
\newtheorem{theorem}{Theorem}[section]
\newtheorem{proposition}[theorem]{Proposition}
\newtheorem{lemma}[theorem]{Lemma}
\newtheorem{corollary}[theorem]{Corollary}
\newtheoremstyle{illustration}
  {7pt plus 2pt minus 1pt}{6pt plus 1pt minus 1pt}
  {\normalfont}{}{\bfseries}{.}{.45em}{}
\theoremstyle{illustration}
\newtheorem{example}{Example}
\theoremstyle{remark}
\newtheorem{remark}[theorem]{Remark}
\newtheorem*{remark*}{Remark}
\newcommand{\E}{\mathbb E}
\newcommand{\Prob}{\mathbb P}
\newcommand{\R}{\mathbb R}
\newcommand{\N}{\mathbb N}
\newcommand{\F}{\mathcal F}
\newcommand{\M}{\mathcal M}
\newcommand{\one}{\mathbf 1}
\newcommand{\dd}{\,\mathrm d}
\newcommand{\Var}{\operatorname{Var}}

\newcommand{\Rea}{\operatorname{Re}}
\newcommand{\RV}{\mathrm{RV}}
\newcommand{\Normal}{\mathcal N}
\newcommand{\as}{\mathrm{a.s.}}
\newcommand{\doi}[2]{#2. \nolinkurl{https://doi.org/#1}}
\newcommand{\pre}[1]{\nolinkurl{arXiv:#1}}
\newcommand{\ind}[1]{\mathbf{1}_{\{#1\}}}

\title[Sampling densities and functional limits for elephant random walks]
{Sampling densities and functional limits for elephant random walks}

\author{Shaochen Wang}
\address[S. Wang]{School of Mathematics, South China University of Technology, Guangzhou 510640, China}
\email{mascwang@scut.edu.cn}

\author{Guangyu Yang}
\address[G. Yang]{School of Mathematics and Statistics, Zhengzhou University, Zhengzhou 450001, China}
\email{guangyu@edu.zzu.cn}

\date{}


\newcommand{\suppsection}[1]{\refstepcounter{section}\section*{\thesection. #1}}
\newcommand{\suppsubsection}[1]{\refstepcounter{subsection}\subsection*{\thesubsection. #1}}

\begin{document}

\begin{abstract}
In a unified framework, we study how the choice of a past step affects the fluctuations
of an elephant random walk.  For a class of time-dependent sampling laws with either 
positive or negative reinforcement, the distributions of the rescaled
positions $S_n/\sqrt n$ form a tight family if and only if the Mellin
transform of the effective kernel is nowhere equal to one in the closed
half-plane $\Rea z\ge 1/2$. In this setting, tightness alone implies
convergence of the rescaled paths to a Gaussian Volterra process.
For positive reinforcement, we further show that a single moment of the sampling density
determines the phase boundary. At criticality, with the sampling density
held fixed, $S_n/b_n$ can have a nondegenerate limit if and only if
$b_n/\sqrt n$ is slowly varying and tends to infinity. If
$\sum_n b_n^{-2}$ converges, the limit is non-Gaussian and
atomless with full support. Otherwise, the limits on two time scales
are jointly Gaussian.  On the clock determined by the mean displacement, the limit is a scaled
Brownian motion, and its value at time one determines the entire limiting path on linear time.
\end{abstract}

\maketitle
\setcounter{tocdepth}{2}
\vspace{-15pt}
\begingroup
\hypersetup{linkcolor=blue}
\tableofcontents
\endgroup
\vspace{-15pt}

\markboth{Sampling densities and functional limits for elephant random walks}{Sampling densities and functional limits for elephant random walks}


\section{Introduction}\label{sec:intro}


In 2004, Sch\"utz and Trimper~\cite{ST} introduced the elephant random walk
to study the effect of memory on diffusion. At each step
after the first, the walker chooses a past step uniformly and copies
its direction with probability $q$ or reverses it with probability
$1-q$. Their calculation of the mean square displacement showed
a transition from diffusion to superdiffusion at $q=3/4$.

Under uniform recall, the conditional mean of the next step is
proportional to the average of the previous steps. A suitable
deterministic normalization then turns the position into a martingale~\cite{Bercu}.
Baur and Bertoin~\cite{BB} derived functional limits from Janson's
urn theory~\cite{Janson}. Coletti, Gava and Sch\"utz~\cite{CGS,CGSStrong}
established central limit theorems and a strong invariance principle.
In the superdiffusive regime, Kubota and Takei~\cite{KT} studied
fluctuations around the random limit, and Gu\'erin, Laulin and
Raschel~\cite{GLR} proved that, in dimension one, its density is
smooth and strictly positive.

Which part of the past is sampled can affect the phase, even when
the sampling window covers the same fraction of the history. At $q=3/4$,
the walk is superdiffusive when sampling is uniform
over the first half of the history, but diffusive when sampling
is uniform over the most recent half (Section~\ref{ex:windows}). 
For recent memory, da Silva, Cressoni and Viswanathan~\cite[Sections~3.2 and~4]{SilvaWindow}
observed numerically that shortening the window can restore
diffusion. For distant memory, Cressoni, da Silva and
Viswanathan~\cite{CressoniPRL} found that shortening the window
can induce persistence. See also Kenkre~\cite{Kenkre} and
Cressoni et al.~\cite{Cressoni}.

The two half-windows above
also give the smallest and largest critical probabilities, respectively, 
among sampling densities bounded by two.
Even without a limiting density, we can still obtain sharp bounds for tightness 
from an upper bound on the largest sampling probability
(Proposition~\ref{prop:cap}).
The comparison between the two half-windows also depends on how
the window is updated. Gut and Stadtm\"uller~\cite{GSLimited,GSIncreasing} 
considered finite and gradually increasing memories. Roy, Takei and Tanemura formalized
the increasing-memory model in a triangular array and distinguished
it from memory growing along a single walk~\cite{RTT1}; see
also~\cite[Section~5]{RTT2}. In our comparison, by contrast, the
window is updated at every step of a single walk.

To treat moving windows and weighted sampling in a unified
framework, we specify the law of the recalled index at each step.
Let $X_1$ have an arbitrary law on $\{-1,1\}$ and write $S_0=0$,
$S_n=\sum_{k=1}^n X_k$ and $\F_n=\sigma(X_1,\ldots,X_n)$. At time
$n+1$, we choose $K_{n+1}\in\{1,\ldots,n\}$ independently of $\F_n$,
with deterministic probabilities $p_{n,k}=\Prob(K_{n+1}=k)$.
An independent coin toss then determines whether to copy or reverse
$X_{K_{n+1}}$. Initially we take $q\in(0,1)$ constant. With $a=2q-1$,
\begin{equation}\label{eq:model}
 m_{n+1}:=\E(X_{n+1}\mid\F_n)
       =a\sum_{k=1}^n p_{n,k}X_k .
\end{equation}
Equivalently, the walker takes $\operatorname{sgn}(a)X_{K_{n+1}}$
with probability $|a|$ and a fresh fair sign otherwise. This
description connects~\eqref{eq:model} with the step reinforcement
studied by Bertoin~\cite{BertoinDonsker,BertoinScaling,BertoinNRBM,BertoinCounter}
and with the joint invariance principles for positive and negative
reinforcement established by Bertenghi and Rosales-Ortiz~\cite{BRO}.

If $a\ge0$ and the sampling probabilities are proportional to
fixed positive weights $w_k$, we can normalize the weighted sum
$\sum_{k\le n}w_k X_k$ deterministically to obtain a martingale. 
Laulin~\cite{Laulin} introduced a choice
of weights modeling smooth amnesia, and Chen and Laulin~\cite{ChenLaulin}
obtained multidimensional functional limits. For regularly varying
weights, Bertenghi and Laulin~\cite{BL} proved a diffusive invariance
principle. Majumdar and Maulik~\cite{MM} treated all three regimes
for positive reinforcement.

Moving windows introduce an additional difficulty: steps can leave
the window. Hu and Xue~\cite{HX} studied a proportional
recent window by expanding the position in martingale differences
and estimating the coefficients through a delay equation.
Nakano~\cite{Nakano} established a Gaussian limit criterion in terms of
such coefficients and constructed fractional Brownian limits
(Remark~\ref{rem:nakano}).
In another direction, Shiozawa~\cite{Shiozawa}, Zhang~\cite{ZhangSA} 
and Fan and Qi~\cite{FanQi} studied time-dependent copying probabilities 
under uniform recall. Here, we allow both the copying probability and the
choice among several sampling rules to vary simultaneously.
Our aim is to identify which features of the sampling probabilities
determine the phase of the walk and which can still affect its
fluctuations within a phase.

To compare sampling rules as $n$ varies,  we use the relative time
$K_{n+1}/n$. Spread the mass $p_{n,k}$ uniformly over
$((k-1)/n,k/n]$ and denote the resulting density by $f_n$.
We assume that the $L^1$ distances from $f_n$ to a density $f$
tend to zero on average, with bounds on concentration within each sampling law
and on repeated preference for the same step at different times.
With constant reinforcement the \emph{effective kernel} is $g=af$.
When several sampling rules are combined, we apply the
approximation condition to each rule separately. The effective
kernel is then a linear combination of their limiting densities,
with coefficients determined by the mean reinforcement assigned
to each rule. With the sampling framework in place, we now 
turn to its consequences: diffusion, the phase boundary, 
the two time scales, and critical normalizations.

\subsubsection*{Diffusion}
For reinforcement of either sign, Theorem~\ref{th:diff} gives
\[
 \{S_n/\sqrt n:n\ge1\}\ \text{is tight}
 \quad\Longleftrightarrow\quad
 \int_0^1 x^{z-1}g(x)\dd x\ne1
 \quad\text{for every }\Rea z\ge\tfrac12 .
\]
Tightness of this family implies convergence of the
rescaled paths to a Gaussian Volterra process. The spectral condition
must hold throughout the complex half-plane, not just on the
real axis. For example, make four successive uniform draws,
the first from the full past and each subsequent draw from the
prefix ending at the previous one. The diffusive interval is
exactly $3/8<q<17/32$. At the lower endpoint, a conjugate pair
of zeros reaches the line $\Rea z=1/2$
(Section~\ref{ex:draws}).


\subsubsection*{The phase boundary}


For positive reinforcement, the phase boundary has a simpler
description.  Write $g=(2q-1)f$, where $q$ now
denotes the mean copying probability and $f$ the effective
sampling density, which may combine several sampling rules. 
The boundary is determined by the single moment condition
\[
 (2q_c-1)\int_0^1 x^{-1/2}f(x)\dd x=1.
\]
This explains the contrast between the two half-windows under
uniform sampling: their critical probabilities are
$(2+1/\sqrt2)/4$ and $(3+1/\sqrt2)/4$, respectively, compared
with $3/4$ for the full history. 
Alternating between the two half-windows at successive steps
produces a uniform effective density and recovers the critical
limit for uniform recall (Example~\ref{eg:halves}). When recall
is restricted to odd indices, the relative times still converge
weakly to the uniform law, but the critical variance doubles
(Example~\ref{eg:odd}).


\subsubsection*{Two time scales}


At and above criticality, let $B_n$ be the mean displacement
when the first step is positive, and set
$T_n=\sum_{j\le n}B_j^{-2}$. Theorem~\ref{th:main} shows that
$B_n$ is regularly varying with index $\rho\ge1/2$.
If $T_n$ remains bounded, the paths normalized by $B_n$ converge almost
surely, uniformly on compact intervals, to a random multiple
of $t^\rho$. The random amplitude has an atomless, non-Gaussian
law with full support.

In this range, $T_n$ can diverge only at criticality.
When it does, $T_{\lfloor nt\rfloor}/T_n\to1$ for every $t>0$, so a single
Gaussian variable determines the entire limiting path on linear
time. On the time scale $T_j/T_n$, however, the same walk has a
Brownian limit. More precisely, let $\tau_n$ denote the inverse
clock in~\eqref{eq:criticalclock}. Theorem~\ref{th:main} and
Corollary~\ref{cor:clock} together imply the joint convergence
\[
 \left(\frac{S_{\lfloor nt\rfloor}}{B_n\sqrt{T_n}},
       \frac{S_{\tau_n(t)}}{B_{\tau_n(t)}\sqrt{T_n}}\right)_{0\le t\le1}
 \ \Rightarrow\
 C_*\big(\sqrt t\,\mathcal B_1,\mathcal B_t\big)_{0\le t\le1},
\]
where $\mathcal B$ is standard Brownian motion. In particular,
the first limiting path is determined by the endpoint of the
second. For logarithmically weighted recall,
Corollary~\ref{cor:twolog} yields joint process convergence on
the two time scales studied by Majumdar and
Maulik~\cite[Theorem~8.37]{MM}.


\subsubsection*{Critical normalizations}


For fixed regularly varying weights, Majumdar and
Maulik~\cite{MM} showed how a slowly varying factor can determine
whether the critical limit is Gaussian. We instead keep the
effective density $f$ and the critical copying probability fixed
while varying the sampling law. Theorem~\ref{th:inverse}
characterizes the possible positive normalizations: $S_n/b_n$
can have a nondegenerate limit if and only if
\[
 b_n=\sqrt n\,L(n),\qquad L\ \text{slowly varying},\qquad
 L(n)\to\infty .
\]
The limit is Gaussian if and only if $\sum_n b_n^{-2}$ diverges.
In particular, both Gaussian and non-Gaussian limits can occur
with the same density. Our construction uses a vanishing tilt of 
the density in one fixed direction.

The rest of the paper is organized as follows. Section~\ref{sec:results} 
states the results and outlines the proofs. Section~\ref{sec:examples} 
develops the applications and examines the scope of the assumptions. 
Section~\ref{sec:proofs} contains the detailed proofs. 
The supplementary material presents further applications and extensions,
including additional sampling laws (\S S1), walks with retained
steps (\S S2), other increment rules (\S S3), and majority voting
on growing trees (\S S4).


\section{Model and main results}\label{sec:results}



\subsection{Assumptions and notation}\label{sec:model}


We begin with a single sampling rule. Write $P_{jk}=p_{j-1,k}$
for $k<j$ and $P_{jk}=0$ otherwise. Row $j\ge2$ describes the law of the
index recalled at step $j$. For $I_{n,k}=((k-1)/n,k/n]$, define
\[
 \nu_n=\sum_{k=1}^n p_{n,k}\delta_{k/n},\qquad
 f_n(x)=n p_{n,\lceil nx\rceil},\quad 0<x\le1 .
\]
Thus $\nu_n$ is the law of $K_{n+1}/n$ and $f_n$ is its histogram
on the grid $(I_{n,k})$. For a finitely
supported row vector $u$, write $(uP)_k=\sum_{j>k}u_jP_{jk}$. When
$u=\one_J$, the quantity $(uP)_k$ is the expected number of
recalls of step $k$ at times in $J$.

Fix a probability density $f$ on $(0,1)$ and let $F$ denote its
law. For the diffusive theorem, we impose two sampling conditions.
\begin{enumerate}[label=\textup{(H\arabic*)},leftmargin=3em,itemsep=2pt]
\item\label{hyp:int}\emph{Concentration.} For some $1<p_0<2<r_0<\infty$,
\[
 \sup_n\|f_n\|_{p_0}<\infty,\qquad
 \|uP\|_{r_0}\le C\|u\|_{r_0}
 \quad\text{for every finitely supported }u.
\]
\item\label{hyp:avg}\emph{Approximation.} The mean $L^1$ error tends to zero,
\[
 \frac1N\sum_{n=1}^N\|f_n-f\|_1\longrightarrow0 .
\]
\end{enumerate}

The first bound in~\ref{hyp:int} controls concentration within
each sampling law, while the second limits the cumulative
preference for any one step across different times. In operator
notation, the second bound says that $P^\top$ is a bounded
operator on $\ell^{r_0}$. Example~\ref{eg:spikes} distinguishes
the threshold for this operator bound from that for tightness
under diffusive scaling.

Condition~\ref{hyp:avg} permits exceptional rows whose indices
have asymptotic density zero. By contrast, averaging the
histograms before taking the norm would permit persistent
oscillations between adjacent cells (Example~\ref{eg:odd}).

At and above the positive threshold, we must estimate the
influence of the first step on each subsequent increment.
The singular factor $x^{-1/2}$ in the Mellin transform $\M(1/2)$, 
defined in~\eqref{eq:mellin}, makes
the early part of the history particularly important. 
We therefore impose an additional bound near zero
(Example~\ref{eg:early}).
\begin{enumerate}[label=\textup{(H\arabic*)},start=3,leftmargin=3em]
\item\label{hyp:early}\emph{Early steps.}
For some $c_0\in(0,1)$, $\displaystyle\sup_n\|f_n\|_{L^{r_0}(0,c_0)}<\infty$.
\end{enumerate}

We say that $f$ \emph{admissible} if $f\in L^p(0,1)$ for some $p>1$
and $f\in L^s(0,c)$ for some $s>2$ and $c>0$.
Under \ref{hyp:int}--\ref{hyp:early}, the limit $f$ is admissible.
This follows from Fatou's lemma along a subsequence for which
$f_n\to f$ almost everywhere (see also Remark~\ref{rem:singular}). 
Conversely, for any admissible $f$, choose $K_{n+1}=\lceil nU\rceil$, 
where $U$ is an independent random variable with density $f$. 
The construction then satisfies all three conditions.


\subsubsection*{Checking the assumptions}


A cellwise bound often suffices for \ref{hyp:int}
and~\ref{hyp:early}. By Lemma~\ref{lem:rowtest}(ii), 
\ref{hyp:int} and~\ref{hyp:early} hold if
\[
 p_{n,k}\le\int_{I_{n,k}} H(x)\dd x,
\]
where $H\ge0$ has the same integrability as an admissible density,
with no restriction on its mass. One may take, for instance,
$H(x)=C[x^{-\gamma}+\sum_{i=1}^m|x-u_i|^{-\kappa_i}]$
with $0\le\gamma<1/2$, $0<u_i\le1$ and $0<\kappa_i<1$.

To check~\ref{hyp:avg}, one may replace $\|f_n-f\|_1$ by
$\Delta_n=\sum_{k=1}^n|p_{n,k}-F(I_{n,k})|$.
Here, the cell averages of $f$ converge to $f$ in $L^1$ by
continuous approximation, so the two discrepancies have the
same asymptotic behavior. For either discrepancy, the average
over $1\le n\le N$ tends to zero if and only if the average over
the dyadic blocks $m\le n<2m$ does, by nonnegativity and dyadic
summation. In particular, \ref{hyp:int}--\ref{hyp:early} follow from
\begin{equation}\label{eq:elementarytest}
 \max_{k\le n}p_{n,k}\le C/n,\qquad \Delta_n\longrightarrow0 .
\end{equation}

Lemma~\ref{lem:rowtest}(iii) also provides an alternative test based
on cumulative probabilities and bounded variation: 
\begin{equation}\label{eq:cumulativetest}
 \max_{0\le l\le n}\left|\sum_{k=1}^l p_{n,k}-F(l/n)\right|\to0,
 \qquad n\sum_{k<n}|p_{n,k+1}-p_{n,k}|\le C.
\end{equation}
For comparison, we also consider weak convergence
of the sampling measures
\begin{equation}\label{eq:weak}
 \nu_n\Rightarrow F\qquad\text{on }[0,1].
\end{equation}
The condition $\Delta_n\to0$ implies~\eqref{eq:weak}.
Under~\ref{hyp:avg}, however, $\nu_n$ can still converge weakly
to a different law along a set of times of zero asymptotic density
(Example~\ref{eg:exceptional}).


\subsubsection*{Notation}


Write $\F_0=\{\varnothing,\Omega\}$, $m_1=\E X_1$ and
$\xi_j=X_j-m_j$. Then $(\xi_j)_{j\ge1}$ is a martingale-difference
sequence with $|\xi_j|\le2$. We use $\N=\{1,2,\ldots\}$,
$\one_A$ for an indicator, $u_+=\max(u,0)$ and $\Rightarrow$
for weak convergence. We denote a normal law of mean $\mu$ and
variance $\sigma^2$ by $\Normal(\mu,\sigma^2)$. The norm $\|\cdot\|_p$ 
refers to probability for random variables, counting measure for sequences 
and Lebesgue measure for functions. Densities are extended by zero outside $[0,1]$.
We write $u_n\sim v_n$ if $u_n/v_n\to1$ with $v_n\ne0$ eventually.
Unless stated otherwise, constants $C$ are
independent of the time indices and of any free variables in
each estimate, though they may depend on fixed model parameters
and may change between estimates.


\subsubsection*{The phase boundary}


Fix $2<r<r_0$ and write $d=1/r$. For $\Rea z>d$,
substituting the trial mean increment $j^{z-1}$
into~\eqref{eq:model} produces the row multiplier
$a\sum_{k<j}P_{jk}(k/j)^{z-1}$. Since
$\sum_{j\le n}j^{z-1}\sim n^z/z$, the cumulative response
has order $\sqrt n$ on the line $\Rea z=1/2$, exactly the
diffusive scale for $S_n$.  Approximating the rows by the limiting density
leads to the Mellin transform and the critical copying probability
\begin{equation}\label{eq:mellin}
 \M(z)=\int_0^1 x^{z-1} f(x)\dd x,\qquad
 q_c=\frac12\left(1+\frac1{\M(1/2)}\right).
\end{equation}
Conditions~\ref{hyp:int} and \ref{hyp:avg} already imply
$\M(1/r_0)<\infty$ by~\eqref{eq:autoM} in
Lemma~\ref{lem:compact}. Hence $\M$ is analytic on
$\Rea z>d$. On the real interval $(d,\infty)$ it is strictly
decreasing, with $\M(1)=1$. In particular, $1/2<q_c<1$.


\subsection{Functional classification}\label{sec:classification}


For reinforcement of either sign, the conditional mean determines the transition law.
We therefore state the results directly for deterministic coefficients
\begin{equation}\label{eq:linear}
m_j=\sum_{k<j}\mathbf C_{jk}X_k,\qquad
\sum_{k<j}|\mathbf C_{jk}|\le1,\qquad j\ge2 .
\end{equation}
All coefficient and sampling matrices are real and strictly lower
triangular. In~\eqref{eq:model}, $\mathbf C_{jk}=aP_{jk}$, and
$\sum_{k<j}P_{jk}^2$ is the probability that two independent
draws select the same step.
\begin{theorem}\label{th:slln}
If $\limsup_{j\to\infty}\sum_{k<j}|\mathbf C_{jk}|<1$ and
$(\log j)\sum_{k<j}\mathbf C_{jk}^2\to0$, then $m_n\to0$ almost
surely and, for every finite $T>0$,
\[
 \sup_{0\le t\le T}\frac{|S_{\lfloor nt\rfloor}|}{n}
 \longrightarrow0
 \qquad\text{almost surely and in every finite }L^p.
\]
In particular, for~\eqref{eq:model}, the first bound
in~\ref{hyp:int} is sufficient.
\end{theorem}

For the diffusive limit, we consider a finite family of sampling
matrices $P^{(h)}$ with histograms $f_n^{(h)}$ and limiting
densities $f^{(h)}$, $1\le h\le J$. Each component satisfies
\ref{hyp:int} and \ref{hyp:avg}. For this result, we also allow
subprobability rows and limiting measures. We can choose common
$p_0,r_0$ by decreasing them if necessary. Indeed,
$\|uP^{(h)}\|_1\le\|u\|_1$, so interpolation extends the second bound
in~\ref{hyp:int} to all smaller exponents down to one
\cite[Theorem~6.27]{Folland}. We then use the same $r$ and $d$ for all rules.
Suppose that
\begin{equation}\label{eq:signedrows}
 \mathbf C_{jk}=\sum_{h=1}^J a_j^{(h)}P^{(h)}_{jk},\qquad
 \sup_{j,h}|a_j^{(h)}|<\infty,\qquad
 \frac1n\sum_{j=2}^n a_j^{(h)}\to a^{(h)} .
\end{equation}
The coefficients may have either sign, subject to~\eqref{eq:linear}.
Define the effective kernel and its Mellin transform by
\[
 g=\sum_h a^{(h)} f^{(h)},\qquad
 \M_g(z)=\int_0^1 x^{z-1}g(x)\dd x,\quad \Rea z>d.
\]
The full coefficient array $\mathbf C=\left(\mathbf C_{jk}\right)$ determines $g$ uniquely,
independently of the decomposition in~\eqref{eq:signedrows}. 
In fact, setting
$g_n(x)=n \mathbf C_{n+1,\lceil nx\rceil}$ and
using~\eqref{eq:signedrows} with~\ref{hyp:avg} imply
\begin{equation}\label{eq:effective}
 \frac1N\sum_{n=1}^N g_n\longrightarrow g\quad\text{in }L^1(0,1),
 \qquad \|g\|_1\le1 .
\end{equation}
To see this, one can replace each component histogram by its limit with
vanishing mean error, then average the coefficients. Example~\ref{eg:odd} shows that the convergence
in~\eqref{eq:effective} alone does not determine the fluctuations.

For the single-rule model~\eqref{eq:model}, $g=af$. In the
diffusive regime, the kernel $g$ determines the limiting process
through the unique locally bounded solution $R$ of
\begin{equation}\label{eq:R}
 R(v)=1+\int_0^v g(e^{-u})R(v-u)\dd u,\qquad v\ge0.
\end{equation}

Write $D([0,T])$ for the space of right-continuous functions with
left limits, equipped with the Skorokhod $J_1$ topology. Convergence on
$D([0,\infty))$ is understood through restrictions to finite
intervals. All process limits below have continuous paths. 
At continuous paths, convergence in $D([0,T])$
implies convergence in $L^p([0,T])$ and convergence of any
finite collection of time evaluations. Thus our weak limits
hold jointly in these spaces for each finite $p\ge1$.
The path norm uses Lebesgue measure in time. For random
variables, including path suprema, convergence in $L^p$ is understood on
the probability space of the walk.
Let $\mathcal B$ denote standard Brownian motion and
let $\mathcal Z$ have the standard normal law $\Normal(0,1)$.

\begin{theorem}\label{th:diff}
Assume~\eqref{eq:linear}--\eqref{eq:signedrows} with
\ref{hyp:int} and \ref{hyp:avg} for each component.
The laws of $S_n/\sqrt n$, $n\ge1$, are tight if and only if
\begin{equation}\label{eq:spectral}
 1-\M_g(z)\ne0\qquad(\Rea z\ge1/2).
\end{equation}
Under~\eqref{eq:spectral} the conclusions of Theorem~\ref{th:slln}
hold and
\begin{equation}\label{eq:functionaldiff}
 \left(\frac{S_{\lfloor nt\rfloor}}{\sqrt n}\right)_{t\ge0}
 \Rightarrow (G_t)_{t\ge0}
 \qquad\text{in }D([0,\infty)),
\end{equation}
where $G$ is the continuous centered Gaussian Volterra process
\begin{equation}\label{eq:volterra}
 G_0=0,\qquad G_t=\int_0^t R(\log(t/x))\dd\mathcal B_x,\quad t>0 .
\end{equation}
For $s,t>0$, its covariance is
\begin{equation}\label{eq:volterracov}
 \E(G_sG_t)=\Gamma(s,t):=
 \int_0^{s\wedge t}R(\log(s/x))R(\log(t/x))\dd x .
\end{equation}
At the origin, $\Gamma(0,t)=\Gamma(t,0)=0$.
\end{theorem}

\begin{remark}\label{rem:diff}
Under the sampling hypotheses of
Theorem~\ref{th:diff} and~\eqref{eq:spectral},
\begin{equation}\label{eq:diff}
 \frac{S_n}{\sqrt n}\ \Rightarrow\ \Normal(0,\sigma^2),\qquad
 \sigma^2=\int_0^\infty e^{-v}R(v)^2\dd v\in(0,\infty).
\end{equation}
For $g=af$, condition~\eqref{eq:spectral}
holds if $|a|\M(1/2)<1$, and also if $a<0$ and $f$ has a
nondecreasing representative. 
If $p_{n,k}\le p_{n,k+1}$ for every $k<n$, then each histogram
is nondecreasing. Under~\ref{hyp:avg}, we can extract an
$L^1$-convergent subsequence. The cumulative functions of these
histograms are convex and converge uniformly, so their limit is
convex and has a nondecreasing right derivative equal to $f$
almost everywhere. Section~\ref{sec:diff}
verifies~\eqref{eq:spectral} by writing such an $f$ as a
mixture of recent-window densities.

For signed rows, the sampling hypotheses of Theorem~\ref{th:diff} can 
be checked by requiring that the array $(|\mathbf C_{jk}|)$
satisfy~\ref{hyp:int} and that~\ref{hyp:avg} hold for $g_n,g$. The positive
and negative parts of the signed array inherit \ref{hyp:int} by domination and
\ref{hyp:avg} by the $L^1$ contraction property of truncation.
\end{remark}


\subsubsection*{Positive reinforcement}


We now return to probability matrices $P^{(h)}$ with probability
densities $f^{(h)}$, each satisfying \ref{hyp:int} and \ref{hyp:avg}. At and above criticality, we additionally require~\ref{hyp:early}, with
a common $c_0$ obtained by taking the minimum over the rules. Suppose
\begin{equation}\label{eq:positive}
 \begin{gathered}
 \mathbf C_{jk}=aP_{jk},\quad P_{jk}=\sum_h w_{jh}P^{(h)}_{jk},\quad
 w_{jh}\ge0,\qquad \frac1n\sum_{j=2}^n w_{jh}\to w_h,\quad
 \sum_h w_h=1,\\
 a_j=a\sum_h w_{jh},\qquad
 0<\underline a\le a_j\le\overline a<1 .
 \end{gathered}
\end{equation}
Here $a$ is the Ces\`aro mean of $a_j$. Set $w_{1h}=w_h$ and
$a_1=a$. To generate $X_j$ for $j\ge2$, choose rule $h$ with
probability $\pi_{jh}=aw_{jh}/a_j$, then copy the recalled step
with probability $(1+a_j)/2$ and reverse it otherwise.
Thus the sampling probability of step $k$ is $aP_{jk}/a_j$. 
Row $j\ge2$ of $P$ has mass $a_j/a$,
and $m_j=a\sum_{k<j}P_{jk}X_k$. For a single rule, $w_{j1}=1$ yields constant
reinforcement, while $w_{j1}=a_j/a$ allows any sequence in the stated
range with Ces\`aro mean $a$.

Write $q=(1+a)/2$, $f=\sum_h w_h f^{(h)}$, and let $\M_h$
be the Mellin transform of $f^{(h)}$. The critical probability
$q_c$ is then given by~\eqref{eq:mellin} with
$\M=\sum_h w_h\M_h$. Thus $g=af$ and
$a=\int_0^1g(x)\dd x$. By~\eqref{eq:effective}, both $a$ and $f$
are independent of the chosen decomposition of $\mathbf C$. 
Since $w_h=\lim_n(an)^{-1}\sum_{j=2}^n a_j\pi_{jh}$, the
weights in $f$ can differ from the long-run frequencies with which the
rules are used. If $q<q_c$, Theorem~\ref{th:diff} applies since $a\M(1/2)<1$.
For $q\ge q_c$, let $\rho\in[1/2,1)$ be the unique root of
$a\M(\rho)=1$ and define
\begin{equation}\label{eq:mu}
 \mu_\rho=-a\M'(\rho),\qquad C_\rho=(\rho\mu_\rho)^{-1}.
\end{equation}
Here $\mu_\rho$ is the mean of $-\log x$ under the density
$a x^{\rho-1}f(x)$. At $q=q_c$, write $\mu_*=\mu_{1/2}$
and $C_*=2/\mu_*$. 
Define $y$, the mean displacement $B$, and the
clock $T$ by
\begin{equation}\label{eq:y}
 y_1=1,\qquad y_j=a\sum_{k<j}P_{jk}y_k,\qquad
 B_n=\sum_{j=1}^n y_j,\qquad T_n=\sum_{j=1}^n B_j^{-2}.
\end{equation}
Every $y_j$ is positive. If $X_1=1$, then $y_j=\E X_j$ and
$B_n=\E S_n$. In general, $\E S_n=B_n\E X_1$. We also set $B_0=T_0=0$
and write $T_\infty=\lim_n T_n$.

For the asymptotics of the mean increments at $q\ge q_c$, we
now impose~\ref{hyp:early}.
For a single rule with constant reinforcement, write
$\M_j(s)=\sum_{k<j}P_{jk}(k/j)^{s-1}$, $s>d$. For varying rules, 
let $\gamma_j$ denote the ideal multiplier
obtained when the recursion for $y_j$ in~\eqref{eq:y} acts on
$k^{\rho-1}$, with sampling row $j$ replaced by its limiting
densities.
On a second application of the recursion, the
multipliers at the recalled indices must also be taken into
account. With $\gamma_1=b_1^\circ=1$, define for $j\ge2$
\begin{equation}\label{eq:rowM}
 \gamma_j=a\sum_h w_{jh}\M_h(\rho),\quad
 \M_j^\gamma(s)=\frac1{\gamma_j}\sum_{k<j}P_{jk}\gamma_k(k/j)^{s-1},
 \quad b_j^\circ=a\M_j^\gamma(\rho).
\end{equation}
Thus $\gamma_j b_j^\circ$ is the total multiplier when the
recursion acts on $\gamma_k k^{\rho-1}$.
The factors $\gamma_j,b_j^\circ$ are bounded above and away from
zero by~\eqref{eq:positive} and~\eqref{eq:small} below. Also
$\gamma_j$ has Ces\`aro mean one. For $J=1$, $\gamma_j=a_j/a$. For
a single rule with constant reinforcement in~\eqref{eq:model},
$\gamma_j=1$ and $\M_j^\gamma=\M_j$. 
In this last case, weak convergence~\eqref{eq:weak} implies
convergence of $\M_j$ and its derivatives to those of $\M$ on
compact subintervals of $(d,\infty)$ by~\eqref{eq:small}.

For a positive sequence $b=(b_n)$, we write $b\in\RV_\eta$ when
$b_{\lfloor tn\rfloor}/b_n\to t^\eta$ for every $t>0$ as
$n\to\infty$. For a positive measurable function, the same
notation means $b(tx)/b(x)\to t^\eta$ for every $t>0$ as
$x\to\infty$. Elements of $\RV_0$ are said to be slowly varying.
The factor $b_j^\circ$ defined in \eqref{eq:rowM} captures residual row-by-row corrections to the ideal multiplier $\gamma_j$. We call the condition
\begin{equation}\label{eq:balance}
 b_j^\circ\longrightarrow1
\end{equation}
moment balance. Example~\ref{eg:exceptional} shows that moment balance can fail on a sparse set of time indices even for a single sampling rule. 

\begin{theorem}\label{th:main}
Assume~\eqref{eq:positive} with the component conditions
\ref{hyp:int}--\ref{hyp:early} and $q\ge q_c$. Then
\[
 B\in\RV_\rho,\qquad
 \frac{ny_n}{B_n}=\rho\gamma_n b_n^\circ+o(1),\qquad
 (y_n/(\gamma_n b_n^\circ))_{n\ge1}\in\RV_{\rho-1}.
\]
The sequence $y/\gamma=(y_n/\gamma_n)_{n\ge1}$ is regularly
varying if and only if moment balance~\eqref{eq:balance} holds.
The sequence $y$ itself is regularly varying if and only if
$\gamma_j b_j^\circ\to1$, or equivalently,
\begin{equation}\label{eq:intrinsic}
 \sum_{k<j}\mathbf C_{jk}(k/j)^{\rho-1}\longrightarrow1 .
\end{equation}
The index is $\rho-1$ in either case.

\begin{enumerate}[label=\textup{(\roman*)}]
\item If $T_n\to\infty$, then necessarily $q=q_c$ and, for every finite $T>0$,
\begin{equation}\label{eq:functionallinearcrit}
 \left(\frac{S_{\lfloor nt\rfloor}}{B_n\sqrt{T_n}}\right)_{0\le t\le T}
 \Rightarrow (C_*\sqrt t\,\mathcal Z)_{0\le t\le T}
 \qquad\text{in }D([0,T]).
\end{equation}
The amplitude $\mathcal Z$ is standard normal and is the same at all times.
\item If $T_\infty<\infty$, there is a nondegenerate, non-Gaussian
random variable $Z$ on the probability space of the walk such
that, for every finite $T>0$,
\begin{equation}\label{eq:uniformsummable}
 \sup_{0\le t\le T}
 \left|\frac{S_{\lfloor nt\rfloor}}{B_n}-t^\rho Z\right|
 \longrightarrow0
 \qquad\text{almost surely and in every finite }L^p .
\end{equation}
In particular, the normalized paths converge in law in $D([0,T])$.
The law of $Z$ has no atoms and has support $\R$, and
the same distributional properties also hold conditionally on $\{X_1=1\}$ or
$\{X_1=-1\}$, whenever either event has positive probability.
Note that $T_\infty<\infty$ whenever $q>q_c$.
\end{enumerate}
\end{theorem}

\begin{remark}\label{rem:amplitudes}
At time one, Theorem~\ref{th:main}(i) yields
\begin{equation}\label{eq:crit}
 \frac{S_n}{B_n\sqrt{T_n}}\ \Rightarrow\ \Normal(0,C_*^2).
\end{equation}
In part~\textup{(ii)}, the limit $Z$ has mean $\E X_1$, admits the
martingale series representation~\eqref{eq:limitZ} and satisfies
$\E e^{tZ^2}<\infty$ for every $t>0$.
In the diffusive case of Theorem~\ref{th:diff} under~\eqref{eq:spectral}
and in Theorem~\ref{th:main}(i), every absolute moments
in~\eqref{eq:diff} and~\eqref{eq:crit}, respectively, converge
to those of the corresponding Gaussian limits. In all three regimes, the moment
generating functions of the normalized displacement converge locally
uniformly on $\R$ to that of the stated limit.
For uniform recall, the square-exponential integrability of $Z$ was
proved in~\cite[Corollary~2.12]{GLR}. The coefficient argument in
Section~\ref{sec:renew} establishes this property throughout the summable
regime.

The Gaussian limits in the two regimes have different temporal
dependence. In the diffusive case, the covariance is~\eqref{eq:volterracov}.
For uniform recall, $R(v)=e^{av}$ and, for $0<s\le t$,
$\Gamma(s,t)=s(t/s)^a/(1-2a)$, recovering the process
in~\cite{BB}. At criticality with $T_n\to\infty$, the linear-time
covariance is $C_*^2\sqrt{st}$. For fixed regularly varying weights,
this form was obtained in~\cite[Theorem~2.7]{MM}.
Theorem~\ref{th:main} extends it to the present sampling arrays. 
In particular, if $B_n\sim b\sqrt n$ with $b>0$, then
$T_n\sim b^{-2}\log n$, and the critical Gaussian normalization
becomes $B_n\sqrt{T_n}\sim\sqrt{n\log n}$.

There is also a pathwise distinction. In the two Gaussian cases
just described, the walk visits every integer
infinitely often almost surely. Under Theorem~\ref{th:main}(ii)
it tends almost surely to $+\infty$ or $-\infty$ according to the
sign of $Z$. Recurrence follows from the conditional Gaussian convergence
after~\eqref{eq:varianceerror}, while escape follows directly 
from~\eqref{eq:uniformsummable} and $\Prob(Z=0)=0$.
\end{remark}


\subsubsection*{Joint limits on two time scales}


In the divergent case, $T_{\lfloor nt\rfloor}/T_n\to1$ for every
$t>0$. This explains the common Gaussian amplitude in
\eqref{eq:functionallinearcrit}. To distinguish the fluctuations at
different times, we observe the walk on the scale of $T_n$.

\begin{corollary}\label{cor:clock}
Assume the hypotheses of Theorem~\ref{th:main}(i).
Let $\sigma_n:[0,1]\to\N$ be deterministic, nondecreasing and
right-continuous. If $T_{\sigma_n(t)}/T_n\to v(t)$ pointwise for
a finite continuous function $v$, then
\begin{equation}\label{eq:generalclock}
 \left(\frac{S_{\sigma_n(t)}}{B_{\sigma_n(t)}\sqrt{T_n}}\right)_{0\le t\le1}
 \Rightarrow (C_*\mathcal B_{v(t)})_{0\le t\le1}
 \qquad\text{in }D([0,1]).
\end{equation}
The convergence holds jointly with~\eqref{eq:functionallinearcrit}
for any finite family of such time changes in the corresponding product of the
$J_1$ spaces, with the same Brownian motion and
$\mathcal Z=\mathcal B_1$. In particular, the inverse clock
\begin{equation}\label{eq:criticalclock}
 \tau_n(t)=\max\bigl(\{1\}\cup
       \{m\in\N:m\le n,\ T_m\le tT_n\}\bigr),\qquad0\le t\le1,
\end{equation}
gives
\begin{equation}\label{eq:functionalcrit}
 \left(\frac{S_{\tau_n(t)}}{B_{\tau_n(t)}\sqrt{T_n}}\right)_{0\le t\le1}
 \Rightarrow(C_*\mathcal B_t)_{0\le t\le1}
 \qquad\text{in }D([0,1]).
\end{equation}
\end{corollary}

Lemma~\ref{lem:criticaltime} shows that, on the grid $T_m/T_n$,
the polygonal interpolation of $S_m/(B_m\sqrt{T_n})$, started at
zero, converges in law to $C_*\mathcal B$ in the topology of
uniform convergence on compact intervals. It also provides the
uniform $L^p$ approximation~\eqref{eq:uniformapprox} of $S_m/B_m$
on the same grid.


\subsection{Critical scales}\label{sec:critical}


The preceding results identify the normalization of a given walk.
We now vary the sampling law while keeping the effective sampling
density $f$ and the mean copying probability $q=q_c$ fixed.
Let $f$ be admissible and $a=1/\M(1/2)$.
We call a positive sequence $(b_n)$ \emph{attainable} if $S_n/b_n$ 
converges in distribution to a nondegenerate law for some walk satisfying
the hypotheses of Theorem~\ref{th:main} with this $a$ and
effective sampling density $f$. The initial law may be fixed in advance.
In particular, the copying probability may be held equal to
$q_c$ at every step.

\begin{theorem}\label{th:inverse}
The attainable sequences are precisely
\[
 b_n=\sqrt n\,L(n),\qquad L\in\RV_0,\quad L(n)\to\infty .
\]
For an attainable sequence $b$ there are two possibilities:
\begin{enumerate}[label=\textup{(\roman*)}]
\item If $\sum b_n^{-2}=\infty$, every nondegenerate limit is
centered Gaussian, and every positive variance can occur;
\item If $\sum b_n^{-2}<\infty$, every nondegenerate limit is
non-Gaussian and atomless with support $\R$.
\end{enumerate}
The full range of attainable sequences 
and limit types above can be realized with $J=1$ and
$w_{j1}=a_j/a$, where $(a_j)_{j\ge2}$ is any prescribed sequence
in a compact subinterval of $(0,1)$ with Ces\`aro limit $a$.
More precisely, for each target $b_n$, one may choose $\beta_n\to0$ 
and take $P^{(1)}_{n+1,k}$ to be the mass of $I_{n,k}$
under the density $f(x)[1+\beta_n(\bar x-x)]$, where
$\bar x=\int_0^1 x f(x)\dd x$.

Whenever $S_n/b_n\Rightarrow Y$ with $Y$ nondegenerate under these
hypotheses, for every finite $T>0$,
\[
 \left(\frac{S_{\lfloor nt\rfloor}}{b_n}\right)_{0\le t\le T}
 \Rightarrow(\sqrt t\,Y)_{0\le t\le T}
 \qquad\text{in }D([0,T]).
\]
In case~\textup{(ii)}, moreover, one can realize $Y$ on the probability space
of the walk so that convergence holds uniformly on compact time
intervals almost surely and in every finite $L^p$.
\end{theorem}

For each $p>0$, the scale $\sqrt n(1+\log n)^p$ is attainable.
Every nondegenerate limit on this scale is Gaussian for $p\le1/2$
and non-Gaussian for $p>1/2$.
Within the class of Theorem~\ref{th:main}, changing finitely many
rows of the coefficient matrix $\mathbf C$ preserves the order of the normalization.

\begin{remark}\label{rem:finitechanges}
Suppose two walks satisfying the hypotheses of Theorem~\ref{th:main}
have the same coefficients $aP_{jk}$ for all sufficiently large $j$.
Denote their mean displacements and
clocks by $B,T$ and $\widetilde B,\widetilde T$.
Then $\widetilde B_n/B_n\to c\in(0,\infty)$,
so both walks fall into 
the same case of Theorem~\ref{th:main}. 
In the divergent case,
\[
 \frac{\widetilde B_n\sqrt{\widetilde T_n}}
      {B_n\sqrt{T_n}}\longrightarrow1.
\]
In the summable case, however, the law of the amplitude can depend on
the initial rows.
\end{remark}


\subsubsection*{Logarithmic corrections}


At criticality, suppose the mean displacement satisfies
\begin{equation}\label{eq:logresponse}
 B_n\sim b\sqrt n\,(1+\log n)^\lambda,
 \qquad(b>0,\ \lambda<1/2).
\end{equation}
Then $T_n\sim b^{-2}(\log n)^{1-2\lambda}/(1-2\lambda)$, and hence
\begin{equation}\label{eq:functionallogcrit}
 \left(\frac{S_{\lfloor n^t\rfloor}}
 {B_{\lfloor n^t\rfloor}\sqrt{T_n}}\right)_{0\le t\le1}
 \Rightarrow
 \left(C_*\mathcal B_{t^{1-2\lambda}}\right)_{0\le t\le1}
 \quad\text{in }D([0,1]).
\end{equation}
The sampling probabilities also give a direct test for logarithmic
corrections. Substituting the trial increment
$\gamma_j j^{\rho-1}u_j^s$, where $u_j=1+\log j$,  into the recursion for $y_j$
in \eqref{eq:y} introduces the factor $(1-\log(j/k)/u_j)^s$ in the Mellin sum.
Expanding this factor to first order produces a weighted average of $\log(j/k)$,
which we use to normalize $b_j^\circ-1$.
For $j\ge2$, define
\begin{equation}\label{eq:rowdefect}
 \mu_j=-a(\M_j^\gamma)'(\rho),\qquad
 \lambda_j=\frac{u_j(b_j^\circ-1)}{\mu_j}.
\end{equation}
The factors $\gamma_k$ in~\eqref{eq:rowM} are held fixed when
differentiating, so we have
\[
 \mu_j=a\sum_{k<j}P_{jk}\frac{\gamma_k}{\gamma_j}
            (k/j)^{\rho-1}\log(j/k)>0 .
\]

\begin{proposition}\label{prop:log}
Under the hypotheses of Theorem~\ref{th:main}, if
$\lambda_j\to\lambda\in\R$, then
\[
 L_\rho(x):=e^{-\rho x}B_{\lfloor e^x\rfloor},\quad x\ge0,
 \qquad L_\rho\in\RV_\lambda .
\]
\begin{enumerate}[label=\textup{(\roman*)}]
\item Suppose $q=q_c$. If $\lambda<1/2$, then
$B_n^2T_n\sim n\log n/(1-2\lambda)$ and
\eqref{eq:functionallogcrit} holds. If $\lambda>1/2$, then
$T_\infty<\infty$ and~\eqref{eq:uniformsummable} holds with
$\rho=1/2$. For $\lambda\ge1/2$, the processes on the left
of~\eqref{eq:functionallogcrit} are not tight in $D([0,1])$.
\item If, for some $\epsilon>0$,
\begin{equation}\label{eq:lograte}
 \lambda_j=\lambda+O(u_j^{-\epsilon}),
\end{equation}
then $B_n\sim b n^\rho u_n^\lambda$ for some $b>0$.
At $q=q_c$ and $\lambda=1/2$, we have
$T_n\sim b^{-2}\log\log n$, and the time change
\begin{equation}\label{eq:doubleclock}
 M_n(s)=\left\lfloor\exp((\log n)^s)\right\rfloor,
 \qquad0\le s\le1,\quad n\ge3,
\end{equation}
yields
\begin{equation}\label{eq:functionalloglog}
 \left(\frac{S_{M_n(s)}}{B_{M_n(s)}\sqrt{T_n}}
 \right)_{0\le s\le1}
 \Rightarrow(C_*\mathcal B_s)_{0\le s\le1}
 \quad\text{in }D([0,1]).
\end{equation}
Whenever $T_\infty<\infty$, we may replace $B_n$ by
$n^\rho u_n^\lambda$ and $Z$ by $bZ$ in~\eqref{eq:uniformsummable}.
\end{enumerate}
At criticality, the conclusions of part~\textup{(i)} also hold if, instead of assuming
$\lambda_j\to\lambda$, we assume only $L_{1/2}\in\RV_\lambda$ in addition to
the hypotheses of Theorem~\ref{th:main}.
\end{proposition}

\begin{corollary}\label{cor:log}
Suppose $q=q_c$. Under Proposition~\ref{prop:log}(i)
with $\lambda<1/2$, the functional limit can be written with
an explicit normalization,
\begin{equation}\label{eq:applicationscriticalclock}
 \left(\frac{S_{\lfloor n^t\rfloor}}{\sqrt{n^t\log n}}\right)_{0\le t\le1}
 \Rightarrow \left(\frac{C_*\,t^\lambda}{\sqrt{1-2\lambda}}\,
                    \mathcal B_{t^{1-2\lambda}}\right)_{0\le t\le1}
 \quad\text{in }D([0,1]),
\end{equation}
where the limit is zero at $t=0$. For uniform recall with
constant reinforcement, $\lambda=0$ and $C_*=1$, recovering
Baur and Bertoin~\cite[Theorem~2]{BB} on $[0,1]$.

The corresponding one-time Gaussian limits in
Proposition~\ref{prop:log} are
\begin{align}
 &\frac{S_n}{\sqrt{n\log n}}
   \Rightarrow\Normal\!\left(0,\frac{C_*^2}{1-2\lambda}\right)
        &&\text{in \textup{(i)} if }\lambda<1/2,\label{eq:logvar}\\
 &\frac{S_n}{\sqrt{n\log n\log\log n}}
   \Rightarrow\Normal(0,C_*^2)
        &&\text{in \textup{(ii)} if }\lambda=1/2.\label{eq:loglog}
\end{align}
In part~\textup{(ii)} with $\lambda>1/2$,
$S_n/(\sqrt n\,u_n^\lambda)\to bZ$ almost surely and in every finite
$L^p$, with $Z$ as in Theorem~\ref{th:main}(ii).
\end{corollary}

For a single rule, $\|f_n^{(1)}-f\|_1\to0$ implies
$\mu_j\to\mu_\rho$. Indeed, $w_{j1}=\gamma_j$ cancels the
denominator in $\M_j^\gamma$, and the averaging argument
for~\eqref{eq:meanrow} applies row by row, with the logarithmic
factor controlled by~\eqref{eq:small}. For several rules,
however, $\mu_j$ may oscillate, so we normalize
$b_j^\circ-1$ by the corresponding $\mu_j$ in~\eqref{eq:rowdefect}.
The following is a convenient sufficient condition for~\eqref{eq:lograte}:
\begin{equation}\label{eq:logcond}
 a\M_j^\gamma(\rho)=1+\frac{\lambda\mu_\rho}{u_j}
                  +O(u_j^{-1-\epsilon}),\qquad
 \mu_j=\mu_\rho+O(u_j^{-\epsilon}).
\end{equation}

At $\lambda=1/2$, a second logarithmic correction distinguishes
the two types of critical limits.

\begin{corollary}\label{cor:second}
Under the assumptions of Proposition~\ref{prop:log}(i), suppose
$\lambda=1/2$ and
\[
 \omega_j=1+\log u_j,\qquad
 \kappa_j=\omega_j(\lambda_j-1/2)\longrightarrow\theta\in\R.
\]
Then $\mathcal J(x)=e^{-x/2}L_{1/2}(e^x)$ varies regularly with
index $\theta$. If $\theta<1/2$, the variance in~\eqref{eq:loglog}
becomes $C_*^2/(1-2\theta)$ and the limit in~\eqref{eq:functionalloglog}
becomes $C_*\mathcal B_{s^{1-2\theta}}$. If $\theta>1/2$, then
$T_\infty<\infty$. For $\theta\ge1/2$, the processes on the left
of~\eqref{eq:functionalloglog} are not tight in $D([0,1])$.
Every value of $\theta$ can occur for each admissible $f$ in the
one-rule construction of Theorem~\ref{th:inverse}. At
$\theta=1/2$, both $T_\infty<\infty$ and $T_\infty=\infty$ can
occur.
\end{corollary}

For constant reinforcement with sampling probabilities given by
the interval masses of a fixed density, the discretization error
is small enough to yield~\eqref{eq:lograte} with $\lambda=0$.

\begin{corollary}\label{cor:fixed}
Let $J=1$, $w_{j1}=1$, and let $f$ be an admissible density. Take
$P^{(1)}_{n+1,k}=\int_{(k-1)/n}^{k/n}f(x)\dd x$. At $q=q_c$,
\[
 S_n/\sqrt{n\log n}\Rightarrow\Normal(0,C_*^2).
\]
For $q>q_c$, $S_n/n^\rho$ has a nondegenerate, non-Gaussian limit
almost surely and in every finite $L^p$.
\end{corollary}


\subsection{Proof strategy}\label{sec:strategy}


For a general sampling array, we follow the approach of Hu and
Xue~\cite[Lemma~2.1]{HX} and
Nakano~\cite[Proposition~2.4]{Nakano}. For each observation
time $n$, expand the displacement in the innovations as follows,
\[
 S_n=\sum_{k\le n}W_{n,k}D_k,\qquad
 D_1=X_1,\quad D_k=X_k-m_k\quad(k\ge2).
\]
Keeping the initial sign in this expansion accounts for a possibly
biased first step. The backward recursion~\eqref{eq:W} reduces
the problem to estimating the deterministic rows $W_{n,\cdot}$
and their differences at two observation times.
For fixed weights, we instead use an analogue of Bercu's
martingale normalization~\cite{Bercu,MM} in
Section~\ref{sec:fixedproof}.


\subsubsection*{Diffusive limits}


The three estimates in Nakano's Gaussian criterion~\cite[Theorem~3.4]{Nakano} concern the largest coefficient, the
conditional covariance and the squared distance between rows.
Section~\ref{sec:diff} uses the martingale central limit theorem
of Hall and Heyde~\cite[Corollary~3.1]{HH} and
Lemma~\ref{lem:energy} to pass
from these estimates to process convergence, allowing coefficients
of both signs within the same row. The main task is to derive the estimates from the
sampling rules. 

For a proportional recent window, Hu and
Xue~\cite{HX} exploit a delay equation. For general rules, we compare
each sampling matrix with the integral operator
$u(t)\mapsto\int_0^1 f^{(h)}(x)u(tx)\dd x$.
Lemma~\ref{lem:compact} shows that their difference is compact.
In logarithmic time, the integral equation becomes a convolution equation,
so the Paley--Wiener theorem for Volterra equations
\cite[Chapter~2, Theorem~4.1]{GLS} applies under~\eqref{eq:spectral}.
For switching rules, we subtract the Ces\`aro mean of each
coefficient sequence. The resulting oscillations can persist in a single row, 
but the suitable product of the centered multiplier and the sampling operators provides a compact operator. 
Together with a corresponding estimate for partial sums,
this yields~\eqref{eq:inverseclose}.

For necessity, tightness of the one-time laws forces
$\sum_{k\le n}W_{n,k}^2=O(n)$. To obtain this bound, we show
that indices with small unconditional innovation variance have density zero
and control their contribution by~\ref{hyp:int}. Testing the
averaged equation against complex powers then excludes zeros
of $1-\M_g$ up to and including the line $\Rea z=1/2$.


\subsubsection*{Mean displacement and renewal estimates}


For positive reinforcement at and above criticality, the first
coefficient $W_{n,1}=B_n$ provides the natural scale of the early
innovations. Section~\ref{sec:growth} identifies the limits of
rescaled mean increments by the one-sided form of Deny's convolution
theorem~\cite[Theorem~$3'$]{Deny} given in Lemma~\ref{lem:fourier}.
Two applications of the mean recursion~\eqref{eq:y} separate the
variation due to switching rules from the residual errors of an individual
row in~\eqref{eq:rowM}.

Normalizing the coefficients by the mean increments gives the
decreasing Markov chain in~\eqref{eq:Q}. Its visit probabilities determine
$A_{n,k}=W_{n,k}/B_n$ by~\eqref{eq:visits}. To estimate these visit probabilities,
we follow the translation argument in the proof of
Korshunov's renewal theorem~\cite[Theorem~1]{Korshunov}.
Here the distribution of a single logarithmic jump can oscillate
with the starting state. We therefore average the contributions
of the different rules against the occupation measure before
passing to the limit (Lemma~\ref{lem:occupation}). On $m\le k<2m$, as $m,n/m\to\infty$, the quantities
$kv_{n,k}$ and $ky_k/B_k$ approach $\gamma_k/\mu_\rho$ and
$\rho\gamma_k$, respectively, in block mean square. Since $ky_k/B_k$
is bounded away from zero, taking the ratio
in~\eqref{eq:visitfactor} gives~\eqref{eq:blockW}.


\subsubsection*{Time scales}


To compare two rows, we stop the chain on its first entry into a lower
interval. The difference of the two entrance laws has total mass
zero. Iterating the resulting cancellation across successive
intervals gives Lemma~\ref{lem:entrance} and the increment bounds
in Proposition~\ref{prop:block}. At criticality, the squared distance
between rows $A_{l,\cdot}$ and $A_{n,\cdot}$ is at most
$C(T_l-T_n)$ for $l>n$. When $T_n$ diverges, we use the interpolation
in Lemma~\ref{lem:criticaltime} to obtain both the Brownian
limit~\eqref{eq:criticalpath} and the common Gaussian amplitude
on the linear time scale.
For uniform recall the logarithmic-time Brownian limit appears
in~\cite[Theorem~2]{BB}. For fixed regularly varying weights the
common Gaussian amplitude on linear time appears
in~\cite[Theorem~2.7]{MM}. When $T_\infty<\infty$, we apply 
the same maximal inequality to~\eqref{eq:twotimes} 
to obtain almost sure convergence.

Finally, the proof of Theorem~\ref{th:inverse} requires control
of both $B_n$ and its associated time scale. We use the density perturbations in~\eqref{eq:beta} to make $B_n$ grow at the desired rate.
In the non-Gaussian case, the resulting sequence $B_n$ 
already ensures $T_\infty<\infty$. 
In the Gaussian case, we further use a telescoping product in
Section~\ref{sec:scales} to get the required asymptotics of
$B_n\sqrt{T_n}$.


\section{Applications}\label{sec:examples}


\suppressfloats[t]
Table~\ref{tab:memoryrules} collects the phase boundaries for
positive reinforcement. We begin with fixed weights to illustrate 
the role of the clock.
Windows then give sharp bounds when only the largest sampling
probability is controlled. Repeated draws exhibit a second boundary
under negative reinforcement. Finally, the last two subsections distinguish
the effect of a slowly changing sampling rule from that of
concentration at individual indices. Throughout this section, 
unless otherwise specified, we use a single rule
in~\eqref{eq:model} with constant reinforcement $a$, 
so $\gamma_j=1$ at and above criticality.

\begin{table}[!htbp]
\centering
\small
\setlength{\tabcolsep}{4pt}
\renewcommand{\arraystretch}{1.35}
\begin{tabular}{@{}>{\raggedright\arraybackslash}p{.295\textwidth}>{\raggedright\arraybackslash}p{.266\textwidth}>{\raggedright\arraybackslash}p{.253\textwidth}>{\raggedright\arraybackslash}p{.12\textwidth}@{}}
\toprule
Sampling rule & Effective density $f(x)$ & Critical copying\newline probability $q_c$ & Verified in\\
\midrule
Uniform~\cite{Bercu,ST} & $1$ & $3/4$ & Ex.~\ref{eg:fixedgamma}\\
Fixed weights~\cite{BL,Laulin,MM}\newline $\alpha>1/2$ & $\alpha x^{\alpha-1}$ & $1-1/(4\alpha)$ & \S\ref{ex:rv}\\
Early window~\cite{CressoniPRL,Cressoni,RTT2}\newline $0<c<1$ & $c^{-1}\ind{x<c}$ & $(2+\sqrt c)/4$ & \S\ref{ex:windows}\\
Recent window~\cite{HX,SilvaWindow}\newline $0<c<1$ & $c^{-1}\ind{x>1-c}$ & $(3+\sqrt{1-c})/4$ & \S\ref{ex:windows}\\
Location weights of bounded variation~\cite{BorgesGaussian} & $w/\int_0^1 w$ & \eqref{eq:mellin} & \S\ref{ex:windows},\newline Ex.~\ref{eg:gaussianlocation}\\
Iterated draws, $m\ge1$\newline $m=2$ in~\cite{DK} & $\dfrac{(-\log x)^{m-1}}{(m-1)!}$ & $(1+2^{-m})/2$ & Cor.~\ref{cor:nest}\\
Beta masses and ranks\newline $u>1/2,\ v>0$ & $\dfrac{x^{u-1}(1-x)^{v-1}}{\mathrm B(u,v)}$ & $\dfrac12\!\left(1+\dfrac{\mathrm B(u,v)}{\mathrm B(u-1/2,v)}\right)$ & \eqref{eq:betadensity}\\
Delayed amnesia~\cite{DGK}\newline $m\ge1$ & $mx^{m-1}$ & $1-1/(4m)$ & Ex.~\ref{eg:delayed}\\
Power-law ages~\cite{Cruz,MouraQExp}\newline\mbox{$0\le\delta<1,\ c=1$} & $(1-\delta)(1-x)^{-\delta}$ & $\dfrac12\!\left(1+\dfrac{\Gamma(3/2-\delta)}{\sqrt\pi\,\Gamma(2-\delta)}\right)$ & \eqref{eq:ageweights}\\
Windowed ages~\cite{Cruz}\newline\mbox{$0\le\delta<1,\ 0<c<1$} & $(1-\delta)c^{\delta-1}(1-x)^{-\delta}$\newline $\times\one_{\{x>1-c\}}$ & \eqref{eq:mellin}, \eqref{eq:agemellin} & \eqref{eq:ageweights}\\
Two copying probabilities~\cite{LacerdaBias}\newline $0\le a_i<1$, $a>0$ & $f_\beta$ in~\eqref{eq:twodecision} & $1/2+a/(4d_\beta)$ & Ex.~\ref{eg:split}\\
Finite mixtures & $\sum_i\vartheta_i f_i$ & \eqref{eq:mixturecritical} & \S\ref{ex:mixtures}\\
Switching rules~\eqref{eq:positive} & $\sum_h w_h f^{(h)}$ & \eqref{eq:mellin} & \S\ref{ex:mixtures}\\
\bottomrule
\end{tabular}
\par\smallskip
\caption{Effective densities and critical copying probabilities.
The thresholds are for positive reinforcement.
For switching rules the boundary concerns the average copying
probability, with $w_h$ as in~\eqref{eq:positive}. References identify
the sampling rules or their indicated special cases. The rank $\ell$
among $m$ draws gives $u=\ell$, $v=m+1-\ell$, with or without
replacement. See~\cite{DFF} for the extreme ranks with replacement.
For the two-probability rule, $q_c$ refers to the
effective copying probability at fixed density, with $0\le a_i<1$
and $a>0$ in~\eqref{eq:twodecision}. For a prescribed pair
the boundary is $d_\beta=1/2$.}
\label{tab:memoryrules}
\end{table}


\subsubsection*{From distribution functions to Mellin moments}


Write $j=n+1$ and
$F_j^\circ(x)=\Prob(K_j/j\le x)$. Suppose that $F$ has density $f$, and
that $f_n,f$ are uniformly bounded in $L^r(0,c)$ for some $c>0$
and $2<r\le\infty$.
For our estimate, set $d=1/r$, with $d=0$ when $r=\infty$. If, for some $\epsilon>0$,
\begin{equation}\label{eq:rowcdferror}
 \sup_{0\le x\le1}|F_j^\circ(x)-F(x)|=O(n^{-\epsilon}),
\end{equation}
then, for $d<s<1$ and $i=0,1$, we have
\begin{equation}\label{eq:rowmellinerror}
 |\M_j^{(i)}(s)-\M^{(i)}(s)|
 =O\!\left(n^{-\epsilon(s-d)/(1-d)}(1+\log n)^i\right).
\end{equation}
The estimate \eqref{eq:rowmellinerror} is uniform for a family of pairs $(f_n,f)$ for which
the $L^r(0,c)$ norms and the error in \eqref{eq:rowcdferror} are uniformly bounded.

To prove~\eqref{eq:rowmellinerror}, first note that H\"older's inequality near zero and the unit mass bound elsewhere,  imply that
both $F_j^\circ(x)$ and $F(x)$ are bounded by $Cx^{1-d}$.  Consequently,
\[
x^{s-1}(1+|\log x|)|F^\circ_j(x)-F(x)|\to0 \qquad \text{as}\; x\downarrow0.
\]
Thus, integrating by parts in the definition of the Mellin transform gives
\begin{align*}
 |\M_j^{(i)}(s)-\M^{(i)}(s)|&=\left|\int_0^1\bigl(F_j^\circ(x)-F(x)\bigr)
 \frac{d}{dx}\!\left(x^{s-1}(\log x)^i\right)\dd x\right|\\
 &\le C\int_0^1x^{s-2}(1+|\log x|)^i|F_j^\circ(x)-F(x)|\dd x .
\end{align*}
Combining the preceding bounds on $F_j^\circ$ and $F$ with the condition~\eqref{eq:rowcdferror}, we obtain
\[
 |\M_j^{(i)}(s)-\M^{(i)}(s)|
 \le C\int_0^1 x^{s-2}(1+|\log x|)^i
              \min(x^{1-d},n^{-\epsilon})\dd x.
\]
Set $x_0=n^{-\epsilon/(1-d)}$, so that
$x_0^{1-d}=n^{-\epsilon}$. We now split the integral at $x_0$,
using $x^{1-d}$ on $(0,x_0)$ and $n^{-\epsilon}$ on $(x_0,1)$.
The two parts are bounded by
\[
 Cx_0^{s-d}(1+|\log x_0|)^i
 \quad\text{and}\quad
 Cn^{-\epsilon}x_0^{s-1}(1+|\log x_0|)^i,
\]
respectively. Both have the form on the right
of~\eqref{eq:rowmellinerror}, since $|\log x_0|=O(\log n)$. The asserted uniformity
follows from the uniform constants in the hypotheses.

Moreover, suppose that $U$ has density $f\in L^p(0,1)$ for some
$p>1$ and that $|K_j/j-U|\le C/n$. By a simple calculation, we have
\[
 F(x-C/n)\le F_j^\circ(x)\le F(x+C/n).
\]
It follows from H\"older's inequality that
\[
 |F_j^\circ(x)-F(x)|\le F(x+C/n)-F(x-C/n)
 \le Cn^{-(1-1/p)}.
\]
Thus~\eqref{eq:rowcdferror}
holds with $\epsilon=1-1/p$.

For a single rule with constant reinforcement satisfying
\ref{hyp:int}--\ref{hyp:early}, take $s=\rho$ when $q\ge q_c$.
Then~\eqref{eq:rowcdferror} implies~\eqref{eq:logcond} with
$\lambda=0$, by~\eqref{eq:rowmellinerror}. Hence
Proposition~\ref{prop:log}(ii) yields the scales $\sqrt{n\log n}$
at criticality and $n^\rho$ above it. We check the histogram
conditions separately, since a bound on distribution functions
alone would allow the oscillations in Example~\ref{eg:odd}.


\subsection{Fixed weights}\label{ex:rv}


Assign weight $w_k=k^{\alpha-1}L_0(k)>0$ to step $k$ throughout
the walk, with $\alpha>0$ and $L_0\in\RV_0$. Thus
\[
 H_n=\sum_{k\le n}w_k,\qquad p_{n,k}=w_k/H_n .
\]
Karamata's theorem~\cite[Theorem~1.5.11]{BGT} gives
$H_n\sim nw_n/\alpha$. The histograms converge locally uniformly
on $(0,1]$ to $f(x)=\alpha x^{\alpha-1}$, hence in $L^1$ by
Scheff\'e's lemma. This verifies~\ref{hyp:avg} for every $\alpha>0$.

For $\alpha>1/2$, choose $\max(0,1-\alpha)<d_0<1/2$.
Potter's bound~\cite[Theorem~1.5.6]{BGT} gives
$f_n(x)\le Cx^{-d_0}$, so Lemma~\ref{lem:rowtest}(ii)
gives~\ref{hyp:int} and~\ref{hyp:early}. In this range
\[
 \M(z)=\frac{\alpha}{z+\alpha-1}\quad(\Rea z>1-\alpha),
 \qquad q_c=1-\frac1{4\alpha}.
\]
For $0<\alpha\le1/2$, $\M(1/2)=\infty$, which precludes
\ref{hyp:int} by~\eqref{eq:autoM}. Also \ref{hyp:early}
fails by Fatou's lemma. In this range early steps can have a lasting effect
under negative reinforcement (Example~\ref{eg:fixednegative}).

A martingale obtained by normalizing the weighted sum of the signs
allows us to treat both ranges. For $j\ge2$, let
$m_j=a_j\sum_{k<j}w_kX_k/H_{j-1}$ and assume
\begin{equation}\label{eq:fixedcesaro}
 \sup_{j\ge2}|a_j|<1,\qquad
 \frac1n\sum_{j=2}^n a_j\to a.
\end{equation}
The mean $a$ determines the power $\theta$. To retain the effect
of $a_j-a$ on the normalization, define
\begin{equation}\label{eq:fixedslow}
 \begin{aligned}
 \theta&=1-\alpha(1-a),&
 \ell(n)&=L_0(n)^{1-a}
  \exp\left\{-\sum_{j=2}^n(a_j-a)\frac{w_j}{H_{j-1}}\right\},\\
 b_n&=n^\theta/\ell(n),&
 I_n&=\sum_{j\le n}\ell(j)^2/j .
 \end{aligned}
\end{equation}
Write $I_\infty=\lim_n I_n$. For $0<x\le t$ define
\[
 K_{\alpha,a}(t,x)
 =1+a\alpha\int_1^{t/x}u^{\theta-1}\dd u
 =\begin{cases}
 1+a\alpha((t/x)^\theta-1)/\theta,&\theta\ne0,\\
 1+a\alpha\log(t/x),&\theta=0 .
 \end{cases}
\]
For $\alpha>1/2$, substitution in~\eqref{eq:R} gives
$R(\log(t/x))=K_{\alpha,a}(t,x)$. In this case $\theta<1/2$
is equivalent to $(1+a)/2<q_c$. At and above the threshold the
equation $a\M(\rho)=1$ gives $\rho=\theta$, and~\eqref{eq:mu}
yields $C_\rho=a\alpha/\theta$.

\begin{proposition}\label{prop:singularweights}
Under~\eqref{eq:fixedcesaro}, $\ell$ is slowly varying and the
strong law of Theorem~\ref{th:slln} holds for every initial law.
Assume $a\ne0$ if $\theta\ge1/2$.
\begin{enumerate}[label=\textup{(\roman*)}]
\item If $\theta<1/2$, then
\begin{equation}\label{eq:fixedfunctional}
 \left(\frac{S_{\lfloor nt\rfloor}}{\sqrt n}\right)_{t\ge0}
 \Rightarrow
 \left(\int_0^t K_{\alpha,a}(t,x)\dd\mathcal B_x\right)_{t\ge0}
 \quad\text{in }D([0,\infty)).
\end{equation}
The limiting variance at time $1$ is
\begin{equation}\label{eq:weighteddiffV}
 V_{\alpha,a}=
 \frac{2\alpha-1-a}{(1-a)[2\alpha(1-a)-1]}.
\end{equation}
\item If $\theta=1/2$ and $I_n\to\infty$, then for every $T>0$,
\begin{equation}\label{eq:fixedcriticalfunctional}
 \left(\frac{S_{\lfloor nt\rfloor}}{b_n\sqrt{I_n}}\right)_{0\le t\le T}
 \Rightarrow ((2\alpha-1)\sqrt t\,\mathcal Z)_{0\le t\le T}
 \quad\text{in }D([0,T]).
\end{equation}
With $\iota_n(t)=\max(\{1\}\cup\{1\le m\le n:I_m\le tI_n\})$,
\begin{equation}\label{eq:weightedsignedcrit}
 \left(\frac{S_{\iota_n(t)}}{b_{\iota_n(t)}\sqrt{I_n}}\right)_{0\le t\le1}
 \Rightarrow (2a\alpha\mathcal B_t)_{0\le t\le1}
 \quad\text{in }D([0,1]).
\end{equation}
The two convergences hold jointly with $\mathcal Z=\mathcal B_1$.
The coefficient $2a\alpha=2\alpha-1$ may be negative.
\item If $\theta>1/2$, or if $\theta=1/2$ and $I_\infty<\infty$,
then for every $T>0$,
\begin{equation}\label{eq:fixednongaussianfunctional}
 \sup_{0\le t\le T}
 \left|S_{\lfloor nt\rfloor}/b_n-t^\theta Z\right|
 \longrightarrow0\quad\text{almost surely and in every finite }L^p.
\end{equation}
The law of $Z$ is non-Gaussian, has no atoms and has support $\R$,
also conditional on either initial sign of positive probability.
\end{enumerate}
In the Gaussian cases all finite absolute moments at fixed times
converge to those of the limits.
\end{proposition}

If $a_j\ge0$, $a>0$ and $\theta\ge1/2$, the mean displacement
from a positive start satisfies $B_n\sim c'b_n$ for some $c'>0$
by~\eqref{eq:weighted-coefficients} below.
For constant $a>0$ and a symmetric start, the ordinary-time
limits agree with the Rademacher cases of Majumdar and
Maulik~\cite[Theorems~2.2, 2.4 and~2.7]{MM}, with
$\gamma=\alpha-1$ and $p=a$. Their Theorem~2.2(c) gives almost sure
and $L^2$ convergence uniformly on compact intervals in part~(iii).
Bertenghi and Laulin~\cite[Theorem~3.3]{BL} proved a diffusive
invariance principle for $\alpha\ge1$ and
$1-1/\alpha<a<1-1/(2\alpha)$.

\begin{example}[Uniform recall and smooth amnesia]\label{eg:fixedgamma}
For $w_k=1$ we recover $q_c=3/4$, the diffusive variance
$1/(3-4q)$ and the critical variance $1$~\cite{Bercu}.
For a symmetric start in the diffusive regime, see
\cite[Theorems~1.3 and~1.4]{BRO} for both signs of reinforcement and~\cite{BertoinNRBM} for positive reinforcement.
For $a<0$, Bertoin's counterbalancing
theorem~\cite[Theorem~1.2]{BertoinCounter} gives the same
variance with innovation probability $1+a$.

The smooth amnesia model~\cite[(1.3)--(1.4)]{Laulin} has, up to a
common factor,
\[
 w_k=\frac{\Gamma(k+\beta)}{\Gamma(k)},\qquad
 H_n=\frac{\Gamma(n+\beta+1)}{(\beta+1)\Gamma(n)},\qquad \beta\ge0 .
\]
Thus $\alpha=\beta+1$, $L_0(n)\to1$ and the critical variance is
$(2\beta+1)^2$. See~\cite[Theorems~2.3 and~2.7]{Laulin}
and~\cite[Theorems~4.3, 4.6 and~4.7--4.9]{ChenLaulin}.
At $a=\beta/(1+\beta)$ we have $\theta=0$, and the kernel
$1+\beta\log(t/x)$ gives the continuous extension of the diffusive
covariance by dominated convergence.
For time-dependent reinforcement, take $\alpha_n=a_{n+1}$ and
$\varepsilon_n=0$ in Nakano~\cite[Corollary~3.6]{Nakano}.
His condition and kernel then become $\theta<1/2$ and $K_{\beta+1,a}$.
His centering is negligible since $\E S_m=W_{m,1}\E X_1$ and
$\max_{m\le n}|W_{m,1}|=o(\sqrt n)$ by the estimate
following~\eqref{eq:uniformkernel}.
\end{example}

\subsubsection*{Two critical time scales}
For $\alpha>1/2$ take $a_j\equiv a=1-1/(2\alpha)$, so $\theta=1/2$.
Constant $L_0$ gives the usual scale $\sqrt{n\log n}$.
For $L_0(k)=(\log k)^{-\alpha}$ at $k\ge3$, we have instead
$b_k=\sqrt{k\log k}$ and $I_n\sim\log\log n$.
For the latter weights Majumdar and Maulik~\cite[Theorem~8.37]{MM}
proved finite-dimensional convergence on two nonlinear time scales.
In their notation $\gamma=\alpha-1$ and $p=p_c=a$.
Their Remark~8.38 identifies the remaining difficulty, namely
uniform control of the remainder in their Lemma~8.36.
The maximal estimate~\eqref{eq:fixedmax} supplies this control
for bounded steps. A truncation using the same recall choices
then gives both process limits in~\cite[Open Problem~8.39]{MM}
jointly under the original second moment assumption.

\begin{corollary}\label{cor:twolog}
Let $\alpha>1/2$, $a=1-1/(2\alpha)$ and
$w_k=k^{\alpha-1}(\log k)^{-\alpha}$ for $k\ge3$, with $w_1,w_2>0$.
Let $(Y_j)$ be i.i.d.\ with mean zero and variance one.
Set $X_1=Y_1$. At step $j\ge2$ copy $X_k$ with probability
$a w_k/H_{j-1}$ for each $k<j$, and otherwise take $Y_j$.
Make these choices independently at each step and independently
of $(Y_j)$. Write $S_m=\sum_{j=1}^m X_j$. For $n\ge3$ let $x_n(t)=\exp((\log n)^t)$. Then, in the product
of two copies of $D([0,\infty))$,
\begin{equation}\label{eq:twolog}
 \left(
 \frac{S_{\lfloor n^t\rfloor}}{\sqrt{n^t\log n\log\log n}},
 \frac{S_{\lfloor x_n(t)\rfloor}}{\sqrt{x_n(t)(\log n)^t\log\log n}}
 \right)_{t\ge0}
 \Rightarrow
 (2\alpha-1)\big(\sqrt t\,\mathcal B_1,\mathcal B_t\big)_{t\ge0}.
\end{equation}
\end{corollary}

Both limits use the same Brownian motion. At $t=1$ the two
coordinates on the left agree for every $n$.
For symmetric signs the model is the elephant walk with copying
probability $(1+a)/2$. In particular at $\alpha=2$ both choices
of $L_0$ above give limiting variance $9$ at time one, on their
respective scales. The proof of Corollary~\ref{cor:twolog}
is in Section~\ref{sec:fixedproof}.

\begin{example}[Negative reinforcement]\label{eg:fixednegative}
The formula for $H_n$ in Example~\ref{eg:fixedgamma} holds for
every $\beta>-1$ by differencing. With symmetric Rademacher
innovations, the negatively reinforced walk in~\cite[Remark~2.12]{MM}
has these weights with $\beta=\gamma$ and $a=-p$. For $0<p<1$
the diffusive condition is $(\gamma+1)(1+p)>1/2$.
At equality the extra logarithmic factor is essential. For instance,
$\gamma=-3/5$ and $p=1/4$ give $\alpha=2/5$ and $\theta=1/2$.
Proposition~\ref{prop:singularweights}(ii) yields
$S_n/\sqrt{n\log n}\Rightarrow\Normal(0,1/25)$.

The next superdiffusive walk has bounded mean displacement. Take $a=-1/2$, $w_1=1$, $w_2=2$, $w_k=k^{-4/5}$ for
$k\ge3$, and $X_1=1$. The expected weighted sum vanishes at time
$2$ and thereafter, so $\E S_n=1/2$ for all $n\ge2$.
Part~(iii) gives $n^{-7/10}S_n\to Z$ almost surely and in every
finite $L^p$, with $Z$ centered and nondegenerate.
\end{example}

\begin{example}[Alternating reinforcement]\label{eg:fixedalternating}
For $w_k=\Gamma(k-3/5)/\Gamma(k)$, let
$a_j=-1/4+(-1)^j/2+\lambda/\log j$ for all large $j$, with earlier $a_j\in(-1,1)$. Then $\theta=1/2$. Since $w_j/H_{j-1}=2/[5(j-1)]$, the alternating
term in~\eqref{eq:fixedslow} contributes a convergent series,
giving $\ell(n)\sim c(\log n)^{-2\lambda/5}$ with $c>0$.
Hence $I_\infty=\infty$ precisely for $\lambda\le5/4$.
This is the dividing line between parts~(ii) and~(iii) of
Proposition~\ref{prop:singularweights}.
\end{example}

\begin{example}[Vanishing reinforcement]\label{eg:fixedzero}
At $a=0$, the decay of $a_j$ can change the order of the
fluctuations. If $a_j\equiv0$, the steps after the first are
independent fair signs. For $0<\alpha<1/2$, $w_k=k^{\alpha-1}$ and
$a_j=j^{-\delta}$,
$\delta>0$, let $\nu=1-\alpha-\delta$. On compact time intervals,
\begin{equation}\label{eq:zeroexample}
 \frac{S_{\lfloor nt\rfloor}}{\sqrt n}\Rightarrow
 \begin{cases}
   \mathcal B_t,&\nu<1/2,\\
   \mathcal B_t+\sqrt t\,Y,&\nu=1/2 .
 \end{cases}
\end{equation}
For $\nu>1/2$, $S_{\lfloor nt\rfloor}/n^\nu\to t^\nu Y$ uniformly
on compact intervals almost surely and in every finite $L^p$.
In both occurrences $Y$ is non-Gaussian and atomless with support
$\R$, independent of $\mathcal B$ at equality.
See the proof after~\eqref{eq:zeroexpansion}.
\end{example}

\subsection{Windows and location weights}\label{ex:windows}
\begin{figure}[htb]
\centering
\begin{tikzpicture}[x=8.8cm,y=7cm,font=\small]
\draw[gray!35] (0,0.75)--(1,.75);
\draw[gray!35] (1,.5)--(1,.75);
\draw[->] (0,.5)--(1.07,.5) node[right] {$c$};
\draw[->] (0,.5)--(0,1.05) node[above] {$q_c$};
\foreach \pos/\lab in {0.5/{1/2},0.75/{3/4},1/{1}}
  \draw (-.01,\pos)--(.005,\pos) node[anchor=east,xshift=-4pt] {$\lab$};
\foreach \pos/\lab in {0/{0},.25/{1/4},.5/{1/2},.75/{3/4},1/{1}}
  \draw (\pos,.504)--(\pos,.493) node[below] {$\lab$};
\draw[navy,line width=1.1pt] plot[domain=0:1,variable=\t,samples=70]
 ({1-\t*\t},{.75+.25*\t});
\draw[sea,line width=1.1pt,densely dashed] plot[domain=0:1,variable=\t,samples=70]
 ({\t*\t},{.5+.25*\t});
\node[navy,above] at (.55,.94) {Recent steps};
\node[sea,below] at (.52,.652) {Early steps};
\draw[draw=navy,fill=white] (0,1) circle[radius=2pt];
\draw[draw=sea,fill=white] (0,.5) circle[radius=2pt];
\fill[black] (1,.75) circle[radius=2pt];
\end{tikzpicture}
\caption{Extremal critical copying probabilities under $f\le1/c$.
The curves meet at $3/4$ for uniform recall. The open endpoints are limits as $c\downarrow0$.}\label{fig:windows}
\end{figure}
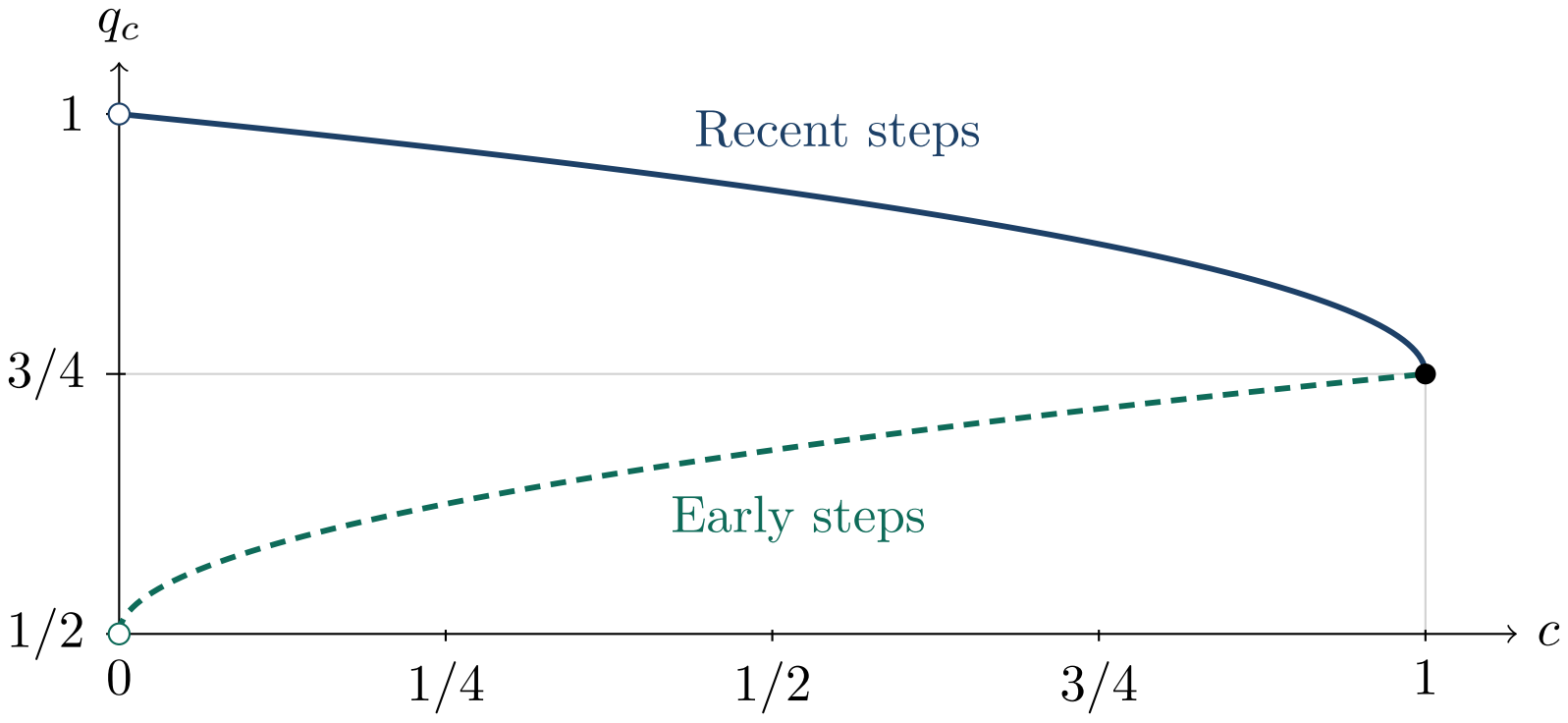

Take integers $1\le\ell_n\le n$ with $\ell_n/n\to c\in(0,1)$.
At step $n+1$ compare uniform recall from the first $\ell_n$ steps
with uniform recall from the last $\ell_n$ steps.
The limiting densities and their Mellin transforms are
\[
 \begin{aligned}
 f_{\rm early}(x)&=c^{-1}\ind{x<c},&
 \M_{\rm early}(z;c)&=\frac{c^{z-1}}{z},\\
 f_{\rm rec}(x)&=c^{-1}\ind{x>1-c},&
 \M_{\rm rec}(z;c)&=\frac{1-(1-c)^z}{cz}.
 \end{aligned}
\]
Indeed, $n\max_k p_{n,k}=n/\ell_n=O(1)$ and
$\Delta_n\le\|f_n-f\|_1\le C|\ell_n/n-c|$, so
\eqref{eq:elementarytest} holds. By~\eqref{eq:mellin} the two
critical probabilities lie on opposite sides of $3/4$ for every
$0<c<1$, as shown in Figure~\ref{fig:windows}.

Among densities $f\le1/c$ the early window maximizes $\M(1/2)$
and the recent window minimizes it. Indeed the distribution
function of $f$ lies between those of the two windows. Since
$x^{-1/2}$ is strictly decreasing, equality at either end determines
the corresponding density almost everywhere. Thus
\begin{equation}\label{eq:windowbounds}
 \frac{2+\sqrt c}{4}\le q_c\le\frac{3+\sqrt{1-c}}{4}.
\end{equation}
Every intermediate value occurs by translating a window of length
$c$. Proposition~\ref{prop:cap}
below gives a version of these bounds without a limiting density.

Write $c_j=\ell_{j-1}/(j-1)$ for $j\ge2$ and use $\M(z;c_j)$
for either transform. For $0<s<1$,
\begin{equation}\label{eq:windowerror}
 \M_j(s)=\M(s;c_j)+O(j^{-s}),\qquad
 \M_j'(s)=\partial_s\M(s;c_j)+O(j^{-s}\log j).
\end{equation}
In fact, if $U$ is uniform on $(0,c_j)$ or $(1-c_j,1)$, then
$K_j=\lceil(j-1)U\rceil$ has the required law and $|K_j/j-U|\le 1/j$.
The comparison densities are uniformly bounded, so
\eqref{eq:rowmellinerror} applies with $d=0$, $\epsilon=1$.
For $\ell_n=cn+O(1)$ the transforms and their first derivatives
change by $O(j^{-1})$ on replacing $c_j$ by $c$.
This gives~\eqref{eq:logcond} with $\lambda=0$ at and above criticality.

For recent steps, \eqref{eq:mellin} and~\eqref{eq:mu} give
\[
 q_c=\frac{3+\sqrt{1-c}}4,\qquad
 C_*^2=\left(1+\frac{(1-c+\sqrt{1-c})\log(1-c)}{2c}\right)^{-2}.
\]
For $a<0$ the nondecreasing density satisfies~\eqref{eq:spectral}
by Remark~\ref{rem:diff}. Taking the right derivative in~\eqref{eq:R}
with $R$ extended by zero to negative arguments gives the delay equation
and initial data in~\cite[(1.2)--(1.3)]{HX}.
The recent window was studied numerically in
\cite[Section~3.2]{SilvaWindow}. With symmetric initial sign and
$\ell_n=\max(1,\lfloor c(n+1)\rfloor)$, Hu and
Xue~\cite[Theorem~1.2]{HX} proved the two fixed-time Gaussian
limits and supercritical almost sure and $L^2$ convergence.
The functional limits here hold for any initial law and
$\ell_n=cn+O(1)$ with the same normalizations.

\subsubsection*{A common variance formula}
Both windows and the rule with two copying probabilities in
Section~\ref{ex:mixtures} give a kernel of the form
\[
 g(x)=r_1\ind{x<\beta}+r_2\ind{x\ge\beta},\qquad 0<\beta<1.
\]
The constants may have opposite signs. Since
$z\M_g(z)=r_2+(r_1-r_2)\beta^z$, a zero in~\eqref{eq:spectral}
corresponds to a root with $\Rea w\ge0$ of
\[
 w+\kappa=b e^{-hw},\qquad w=z-\tfrac12,\quad
 \kappa=\tfrac12-r_2,\quad b=(r_1-r_2)\sqrt\beta,\quad h=-\log\beta.
\]
By the criterion of Hayes~\cite{Hayes} in the form of
Nishiguchi~\cite[Theorem~2.3]{Nishiguchi}, \eqref{eq:spectral}
holds precisely when
\begin{equation}\label{eq:hayes}
 -\kappa\le b<\kappa
 \quad\text{or}\quad
 \left[b<-|\kappa|\ \text{ and }\
       h\sqrt{b^2-\kappa^2}<\arccos(\kappa/b)\right].
\end{equation}
By Theorem~\ref{th:diff}, this is also the exact condition for
tightness of the laws of $S_n/\sqrt n$ under the stated sampling
assumptions. For the two windows,
\[
 (\kappa,b,h)=
 \begin{cases}
 (1/2,\,a/\sqrt c,\,-\log c),&\text{early steps},\\
 (1/2-a/c,\,-a\sqrt{1-c}/c,\,-\log(1-c)),&\text{recent steps}.
 \end{cases}
\]
For $a<0$ recent recall always gives diffusion. For early recall
with $a<0$, diffusion holds when $|b|\le1/2$. If $|b|>1/2$, write
$x=\sqrt{b^2-1/4}$. Then~\eqref{eq:hayes} reduces to
$hx+\arctan(2x)<\pi$. Equality gives the first positive crossing
in~\cite[(10)]{Cressoni}. At and beyond this crossing the laws of
$S_n/\sqrt n$ fail to be tight.

\begin{proposition}\label{prop:windowV}
Under the sampling assumptions of Theorem~\ref{th:diff}, suppose
that $g$ has the two values above and~\eqref{eq:hayes} holds.
Choose $\delta$ with $\delta^2=\kappa^2-b^2$,
and let $U=\cosh(\delta h/2)$, $V=\sinh(\delta h/2)/\delta$.
Then the variance in~\eqref{eq:diff} is
\begin{equation}\label{eq:commonV}
 \sigma^2=\frac{U+(\kappa-b)V}{2(\kappa-b)[U+(\kappa+b)V]} .
\end{equation}
For $\delta^2<0$ use $U=\cos(|\delta|h/2)$, $V=\sin(|\delta|h/2)/|\delta|$,
and for $\delta=0$ use $U=1$, $V=h/2$.
\end{proposition}
\begin{proof}
Let $v(t)=e^{-t/2}R(t)$ for $t\ge0$ and $v(t)=0$ for $t<0$.
Differentiating~\eqref{eq:R} gives $v(0)=1$ and
$v'(t)=-\kappa v(t)+b v(t-h)$ almost everywhere on $(0,\infty)$.
For $s\ge0$ write $D(s)=\int_0^\infty v(t)v(t+s)\dd t$, so
$D(0)=\sigma^2$. This is the covariance function in the delay
model of K\"uchler and Mensch~\cite{KM} with parameters
$(-\kappa,b,h,1)$ in the notation of~\cite[(7)]{KS}.
To see the Yule--Walker relation directly, note that
$v,v'\in L^2(0,\infty)$ by~\eqref{eq:diff}. Differentiating
right translations in $L^2$ gives
\[
 D'(s)=-\kappa D(s)+bD(h-s)\quad(0<s<h),\qquad
 D'(0+)=\int_0^\infty vv'\dd t=-\tfrac12 ,
\]
since $v^2$ has integrable derivative and tends to zero.
Hence $D''=\delta^2D$ on $(0,h)$, giving the formula
of~\cite[Example~2.1, (9)]{KS},
\[
 D(s)=D(0)\cosh(\delta s)-\frac{\sinh(\delta s)}{2\delta},
\]
with the continuous interpretation at $\delta=0$. Taking $s=h/2$
eliminates the delayed argument and avoids the removable
singularity in the hyperbolic case of~\cite[Example~2.1, (8)]{KS}.
Substitution gives
\[
 2D(0)(\kappa-b)[U+(\kappa+b)V]=U+(\kappa-b)V .
\]
Here $\kappa>b$ by~\eqref{eq:hayes}. If the bracket vanished,
both $U+(\kappa\pm b)V$ would vanish, contradicting
$U^2-\delta^2V^2=1$.
\end{proof}

\subsubsection*{The growing prefix}
For early recall $m_{n+1}=aS_{\ell_n}/\ell_n$. The prefix is
updated at each step, as in the proportional model of Cressoni,
da Silva and Viswanathan~\cite{CressoniPRL}.
Roy, Takei and Tanemura~\cite[(5.1)--(5.2)]{RTT2} asked for a
law of large numbers and a central limit theorem for this rule.
For the strong law we can drop the proportionality assumption.

\begin{corollary}\label{cor:early}
For early recall with $\ell_n\to\infty$, the conclusion of
Theorem~\ref{th:slln} holds for every $0<q<1$.
If $\ell_n/n\to c\in(0,1)$, then $q_c=(2+\sqrt c)/4$.
Whenever $(\kappa,b,h)=(1/2,a/\sqrt c,-\log c)$ satisfies
\eqref{eq:hayes}, the functional limit~\eqref{eq:functionaldiff}
holds with variance~\eqref{eq:commonV} at time one.
If $\ell_n=cn+O(1)$, then at $q=q_c$,
\[
 \frac{S_n}{\sqrt{n\log n}}\Rightarrow
 \Normal\!\left(0,(1-\tfrac12\log c)^{-2}\right).
\]
If $\ell_n=cn+O(1)$ and $q>q_c$, $S_n/n^\rho$ converges almost
surely and in every finite $L^p$ to a nondegenerate non-Gaussian
limit, where $\rho=a c^{\rho-1}$.
\end{corollary}
\begin{proof}
By the strong law for bounded martingale differences,
\[
 \frac{S_n}{n}
 =\frac an\sum_{j<n}\frac{S_{\ell_j}}{\ell_j}+o(1)
 \qquad\text{a.s.}
\]
Since $\ell_j\to\infty$, $D=\limsup_n|S_n|/n$ satisfies
$D\le|a|D$, so $D=0$ and $m_{n+1}\to0$. The last step in the
proof of Theorem~\ref{th:slln} now gives the assertions on compact
time intervals.

For proportional prefixes the row bounds above and~\eqref{eq:hayes}
give the diffusive limit by Theorem~\ref{th:diff}, with variance
given by Proposition~\ref{prop:windowV}.
Since $\M(s;c)=c^{s-1}/s$, we have $\mu_*=2-\log c$.
For $\ell_n=cn+O(1)$, apply~\eqref{eq:logvar} and
Proposition~\ref{prop:log}(ii) with $\lambda=0$
by~\eqref{eq:windowerror}.
\end{proof}

The critical line and the supercritical exponent agree with
the scaling analysis of Cressoni et al.~\cite[(8)--(9)]{Cressoni}.

\begin{example}[A logarithmic change in the prefix fraction]\label{eg:prefixdrift}
Fix $q=(2+\sqrt c)/4$ and suppose that, for some $\Delta\in\R$
and $\epsilon>0$,
\[
 \ell_n/n=c+\frac{\Delta}{1+\log n}+O((1+\log n)^{-1-\epsilon}).
\]
For example, round $n(c+\Delta/u_n)$ down to the nearest integer
and restrict it to $[1,n]$. Since $0<c<1$, the restriction acts
only finitely often and rounding costs at most $1/n$ in the fraction.
Since $a\M(1/2;c_j)=\sqrt{c/c_j}$, Taylor expansion
in~\eqref{eq:windowerror} gives~\eqref{eq:logcond} with
\begin{equation}\label{eq:moving}
 \lambda=-\frac{\Delta}{2c(2-\log c)} .
\end{equation}
The logarithmic moment changes by $O(u_j^{-1})$, and
we may replace $\epsilon$ by $\min(\epsilon,1)$. Varying
$\Delta$ therefore gives all three critical limits of
Corollary~\ref{cor:log} at fixed $c$ and $q$. For $\lambda<1/2$, use
\eqref{eq:applicationscriticalclock} with $C_*=(1-\tfrac12\log c)^{-1}$.
At $\lambda=1/2$ the Brownian limit holds on the time
scale~\eqref{eq:doubleclock}. For $\lambda>1/2$ we have
$B_n\sim b_0\sqrt n\,u_n^\lambda$ for some $b_0>0$.
On dividing the linear-time paths by $\sqrt n\,u_n^\lambda$,
\eqref{eq:uniformsummable} gives the limit $b_0\sqrt t\,Z$.
\end{example}

\subsubsection*{Sharp bounds without a limiting density}
The probability bound below holds, for example, for uniform
sampling from any $\ell_n\sim cn$ indices. Their locations may
change arbitrarily between steps.
\begin{proposition}\label{prop:cap}
Let $\mathbf C_{n+1,k}=a_{n+1}p_{n,k}$ in~\eqref{eq:linear}, with
probability rows $(p_{n,k})_{k\le n}$, $\sup_{j\ge2}|a_j|<1$
and $a_j\to a$. Suppose that for some $0<c\le1$,
\[
 \limsup_{n\to\infty} n\max_{k\le n}p_{n,k}\le 1/c .
\]
\begin{enumerate}[label=\textup{(\roman*)}]
\item If $2|a|<\sqrt c$, the processes
$(S_{\lfloor nt\rfloor}/\sqrt n)_{0\le t\le T}$ are tight in
$D([0,T])$ for every finite $T>0$. Every subsequential limit is
a continuous centered Gaussian process.
\item If $2a\ge1+\sqrt{1-c}$, then
$\E S_n^2/n\to\infty$ and the laws of $S_n/\sqrt n$ are not tight.
\end{enumerate}
\end{proposition}
\begin{proof}
(i) Choose $0<d<c$ and $A>|a|$ with $2A<\sqrt d$.
For all large $n$, $|a_{n+1}|\le A$ and $p_{n,k}\le1/(dn)$.
For a finitely supported vector $z$, arrange the $|z_k|$ in
decreasing order on successive unit intervals to obtain $z^*$.
The largest weighted average fills the first $dn$ units at
density $1/(dn)$. Thus, with $\mathbf C=(\mathbf C_{jk})$,
\[
 |(\mathbf C z)_{n+1}|\le A H(dn),\qquad
 H(u)=\int_0^1 z^*(ux)\dd x .
\]
Since $H$ is nonincreasing, Hardy's inequality~\cite[Theorem~330]{HLP} gives
\[
 \sum_{n\ge1}H(dn)^2\le d^{-1}\int_0^\infty H(u)^2\dd u
 \le (4/d)\|z\|_2^2 .
\]
The tail block of $\mathbf C$ is a strict contraction on $\ell^2$.
The finite leading block is strictly lower triangular, so
$R_0=(I-\mathbf C)^{-1}$ is bounded by block inversion.
By~\eqref{eq:W} the coefficient row of $S_l-S_m$ is
$\one_{(m,l]}^\top R_0$, of squared norm at most $\|R_0\|^2(l-m)$.
Lemma~\ref{lem:energy} at times $m/n$ gives tightness with continuous
subsequential limits.

For fixed $k$, $W_{m,k}=o(\sqrt m)$ since it is the sum of the
first $m$ entries of the $\ell^2$ column $R_0 e_k$. Moreover,
by~\eqref{eq:W} and $|\mathbf C_{jk}|\le C/j$,
\[
 |W_{m,k}-1|\le\|W_{m,\cdot}\|_2
       \left(\sum_{j>k}\mathbf C_{jk}^2\right)^{1/2}
 \le C\sqrt{m/k}\quad(k\le m).
\]
Splitting at a large fixed $k$ gives
$\max_{k\le m\le nT}|W_{m,k}|/\sqrt n\to0$.
Theorem~\ref{th:slln} gives $m_j\to0$ almost surely.
For any finite list of times, pass to a further subsequence
on which the inner products of the rescaled rows converge.
The criterion following~\eqref{eq:cltcrit} gives centered Gaussian
finite-dimensional laws for the original subsequential limit.

(ii) Let $w_n=(W_{n,k}/\sqrt n)_{k\ge1}$ as in~\eqref{eq:W}.
Since $a>0$, the backward recursion gives $w_{n,k}\ge0$
for all sufficiently large $k$, uniformly in $n$.
For $0<s<1/2$ take $z_k=k^{-s}$. Filling the latest cells first
minimizes the average, so
\[
 \liminf_{j\to\infty}\frac{(\mathbf C z)_j}{z_j}
 \ge L(s):=\frac ac\int_{1-c}^1 x^{-s}\dd x .
\]
Indeed for $j=n+1$ and fixed $0<d<c$, the minimum of
$\sum_k p_{n,k}z_k/z_j$ under the bound $1/(dn)$ is the average
of $(\lceil nx\rceil/j)^{-s}$ on $(1-d,1)$. Use dominated convergence
and then let $d\uparrow c$.

If a subsequence satisfied $\|w_n\|_2\le K$, then for every
$\epsilon>0$, Cauchy--Schwarz outside a fixed prefix would give
\[
 \frac1{\sqrt n}\sum_{k\le n}k^{-s}
 =w_n(I-\mathbf C)z
 \le O_{s,\epsilon}(1)+K(1-L(s)+\epsilon)_+
                    \left(\sum_{k\le n}k^{-2s}\right)^{1/2}.
\]
The identity uses only the first $n$ coordinates. Divide by
$n^{1/2-s}$, let $n\to\infty$ along the subsequence and send
$\epsilon\downarrow0$. This yields
\[
 \frac1{1-s}\le K\,\frac{(1-L(s))_+}{\sqrt{1-2s}} .
\]
But $L(1/2)=2a/(1+\sqrt{1-c})\ge1$ and $L$ has bounded derivative
near $1/2$. The right side tends to zero as $s\uparrow1/2$.
Hence $\|w_n\|_2\to\infty$. Orthogonality in~\eqref{eq:W} and
$\sup_{j\ge2}|a_j|<1$ give $\E S_n^2/n\ge c_1\|w_n\|_2^2$ for some
$c_1>0$, while~\eqref{eq:innovationmoment} gives
$\E S_n^4/n^2\le C\|w_n\|_2^4$. Apply Paley--Zygmund to $S_n^2$.
\end{proof}

For $a>0$ both bounds are sharp. With $\ell_n=cn+O(1)$ the early
window is critical at the lower endpoint and the recent window
is diffusive for every $1/2<q<(3+\sqrt{1-c})/4$.
Thus for each $q$ strictly between the bounds in~\eqref{eq:windowbounds},
the two windows give different phases under the same probability
bound. Even in (i) this bound leaves the covariance undetermined.
For $c=1/2$ and $0<a<1/(2\sqrt2)$ compare uniform recall
and sampling only odd indices (Examples~\ref{eg:fixedgamma}
and~\ref{eg:odd}).

\subsubsection*{Location weights of bounded variation}
Let $w\ge0$ have bounded variation on $[0,1]$, with
$Z=\int_0^1w(x)\dd x>0$. Choose $x_{n,k}\in I_{n,k}$ and sample
with probabilities proportional to $w(x_{n,k})$. Use uniform
sampling if all weights vanish. This can occur only finitely often.
Indeed, if $w_n(x)=w(x_{n,k})$ for $x\in I_{n,k}$, then
\[
 \|w_n-w\|_1\le\frac1n\sum_{k=1}^n
      \operatorname{osc}_{I_{n,k}} w
 \le \frac{\operatorname{TV}_{[0,1]}(w)}{n}.
\]
This bound also holds for cell averages in place of point values.
In both cases $f_n$ is uniformly bounded and
$\|f_n-w/Z\|_1=O(n^{-1})$, giving~\eqref{eq:elementarytest}.
Spreading the atom at $k/(n+1)$ over $I_{n,k}$ moves it by
at most $1/n$, so~\eqref{eq:rowcdferror} holds with $\epsilon=1$.
The standard scales follow for $q\ge1/2$. For $q<1/2$ diffusion
holds under~\eqref{eq:spectral}.

For any admissible density with mean $\bar x$, strict convexity
of $x^{-1/2}$ in~\eqref{eq:mellin} gives $q_c<(1+\sqrt{\bar x})/2$.
The bound is sharp for each $0<\bar x<1$. The uniform law on
$[\bar x-\epsilon,\bar x+\epsilon]\subset(0,1)$ has the same mean
and its half-order moment tends to $\bar x^{-1/2}$ as $\epsilon\downarrow0$.
The next example gives a smooth family at $\bar x=1/2$.

\begin{example}[Gaussian weights]\label{eg:gaussianlocation}
Borges et al.~\cite[(8)]{BorgesGaussian} use
\begin{equation}\label{eq:gaussianweights}
 w_\eta(x)=\exp\!\left(-\frac{(x-1/2)^2}{2\eta^2}\right),
 \qquad x_{n,k}=\frac{k}{n+1},\quad \eta>0 .
\end{equation}
Their time $t=n+1$ indexes the new step. Let $U_\eta$ have the
normalized density. Although $\E U_\eta=1/2$ for all $\eta$,
$q_c$ decreases strictly from $(1+1/\sqrt2)/2$ to $3/4$ as
$\eta$ increases from zero to infinity.
Indeed, for $\eta_2>\eta_1$ the density ratio of
$|U_{\eta_2}-1/2|$ to $|U_{\eta_1}-1/2|$ is strictly increasing
and crosses one exactly once. Thus the absolute deviation increases
in stochastic order. By symmetry, $\E U_\eta^{-1/2}$ increases
strictly since
$(1/2-r)^{-1/2}+(1/2+r)^{-1/2}$ is strictly increasing on
$(0,1/2)$. As $\eta\downarrow0$, the contribution from
$(0,1/4)$ is exponentially small and $U_\eta\to1/2$ in probability.
As $\eta\to\infty$ the densities converge uniformly to one.
\end{example}

\subsection{Repeated draws, ranks and ages}\label{ex:draws}
Fix $m\in\N$ and start with $N_0=n$. For $1\le i\le m$ draw $N_i$ uniformly
from $\{1,\ldots,N_{i-1}\}$, with fresh randomness at each draw
and at each step. Recall the single sign $X_{N_m}$. This differs
from multiple extraction~\cite{PR}, where reinforcement depends
on several sampled signs. For $m=1$ we recover uniform recall.
For $m=2$ we recover the rule
\[
 p_{n,k}=\frac1n\sum_{j=k}^n\frac1j
\]
of Dhillon and Kataria~\cite[Section~2]{DK}, who obtained
expressions for the mean increments and displacement.

\begin{corollary}\label{cor:nest}
For $m$ draws the critical probability is $(1+2^{-m})/2$.
At criticality $S_n/\sqrt{n\log n}\Rightarrow\Normal(0,m^{-2})$.
For $q>q_c$, $n^{-a^{1/m}}S_n$ converges almost surely and in
every finite $L^p$ to a nondegenerate non-Gaussian variable.
For $m=2$ and $0<q<5/8$,
\[
 S_n/\sqrt n\Rightarrow \Normal\!\left(0,\frac{1-2a}{1-4a}\right).
\]
\end{corollary}
\begin{proof}
For independent uniforms $U_i$ on $(0,1)$, take
$N_i=\lceil N_{i-1}U_i\rceil$, $V_i=\prod_{l=1}^i U_l$ and $V_0=1$.
Then
$K_{n+1}=N_m$ and $0\le N_i/n-V_i\le i/n$. Conditioning on
$N=N_{m-1}$ gives, for every $0<\epsilon<1/2$,
\[
 n p_{n,k}=\E\!\left[\frac nN\one_{\{N\ge k\}}\right]
 \le (n/k)^\epsilon\,\E V_{m-1}^{\epsilon-1}
 =\epsilon^{1-m}(n/k)^\epsilon.
\]
For $k=\lceil nx\rceil$, $0<x<1$, the integrand is bounded by
$1/x$ and converges almost surely to
$\one_{\{V_{m-1}\ge x\}}/V_{m-1}$. Its expectation therefore
converges to the density $f(x)=(-\log x)^{m-1}/(m-1)!$ of $V_m$,
since $-\log V_m$ has the gamma law of shape $m$ and rate one.
Scheff\'e's lemma gives $L^1$ convergence. For any finite $s>2$,
choosing $\epsilon<1/s$ in the displayed bound gives
\eqref{eq:rowtests} with $H=0$. Also
$|K_{n+1}/(n+1)-V_m|\le m/n$, so~\eqref{eq:rowcdferror}
holds since $f\in L^s$.

Here $\M(z)=z^{-m}$. Thus $\rho=a^{1/m}$ for $q\ge q_c$,
$C_*=1/m$ and Proposition~\ref{prop:log}(ii) applies with $\lambda=0$.
The kernel $g(e^{-v})=a v^{m-1}/(m-1)!$ makes~\eqref{eq:R}
equivalent to
\begin{equation}\label{eq:iteratedkernel}
 R_m^{(m)}=aR_m,\qquad R_m(0)=1,\qquad
 R_m^{(j)}(0)=0\quad(1\le j<m).
\end{equation}
For $m=2$, the roots of $z^2=a$ have real parts less than $1/2$
when $q<5/8$. Then $R_2(v)=\cosh(\sqrt a\,v)$ for $a\ge0$
and $R_2(v)=\cos(\sqrt{|a|}\,v)$ for $a<0$.
Integration in~\eqref{eq:diff} gives the stated variance.
\end{proof}

For $a<0$ the largest real part of a root of $z^m=a$ is
$|a|^{1/m}\cos(\pi/m)$. By Theorem~\ref{th:diff}, tightness
of the laws of $S_n/\sqrt n$ is equivalent to this quantity being
strictly less than $1/2$. For $m\le3$ this holds for every $-1<a<0$.
For $m=4$ it is equivalent to $a>-1/4$. At equality the roots
$(1\pm i)/2$ lie on the critical line. Combining this with the
positive threshold gives the interval $3/8<q<17/32$ for diffusion
when $m=4$. Throughout the diffusive regime the kernel
in~\eqref{eq:functionaldiff} is $R_m(\log(t/x))$
from~\eqref{eq:iteratedkernel}. At $q=q_c$ the Brownian
multiplier in~\eqref{eq:applicationscriticalclock} is $1/m$.

\subsubsection*{Ranks and beta densities}
For $u>1/2$ and $v>0$ take the interval masses of
$f(x)=x^{u-1}(1-x)^{v-1}/\mathrm B(u,v)$.
Here $\mathrm B$ denotes the beta function.
The density is admissible since $r(u-1)>-1$ for some $r>2$
and $p(v-1)>-1$ for some $p>1$. We obtain
\begin{equation}\label{eq:betadensity}
 \M(z)=\frac{\mathrm B(u+z-1,v)}{\mathrm B(u,v)},\qquad
 q_c=\frac12\left(1+\frac{\mathrm B(u,v)}{\mathrm B(u-1/2,v)}\right).
\end{equation}
Differentiating at $1/2$ and writing $\psi=\Gamma'/\Gamma$ gives
\begin{equation}\label{eq:beta-critical}
 C_*^2=\frac4{[\psi(u+v-1/2)-\psi(u-1/2)]^2}.
\end{equation}
Corollary~\ref{cor:fixed} gives the critical scale $\sqrt{n\log n}$
and the supercritical scale $n^\rho$, where
$a\mathrm B(u+\rho-1,v)=\mathrm B(u,v)$.

For $q<1/2$, the spectral condition~\eqref{eq:spectral} holds
whenever $0<v\le2$. Indeed $w=z+u-1$ has positive real part for
$\Rea z\ge1/2$. If $0<v\le1$, the binomial series
$(1-x)^{v-1}=\sum_{k\ge0}c_kx^k$ has $c_k\ge0$ and $c_0=1$.
Thus $\mathrm B(w,v)=\sum_{k\ge0}c_k/(w+k)$ has positive real
part, with absolute convergence by comparison with
$\mathrm B(\Rea w,v)$. If $1<v\le2$, the same argument applies to
$w\mathrm B(w,v)=(v-1)\mathrm B(w+1,v-1)$. In both cases
$\mathrm B(w,v)$ cannot be a negative real number.
For $v>2$ one must still check~\eqref{eq:spectral}.

To obtain integer parameters, recall the $\ell$th smallest of $m$
uniform draws, $1\le\ell\le m$. With replacement, rounding
$\lceil nU_i\rceil$ commutes with ordering. The selected index
has the law of $\lceil nU_{(\ell)}\rceil$, so $u=\ell$, $v=m+1-\ell$.
The extreme ranks give the two parent choices in
\cite[Section~5]{DFF} after shifting the labels by one.

Without replacement, use uniform recall for $n<m$. For $n\ge m$,
\[
 p_{n,k}=\binom{k-1}{\ell-1}\binom{n-k}{m-\ell}\Big/\binom nm ,
\]
with impossible choices counted as zero. This is the law with
replacement conditioned on distinct draws. The probability of
a tie is at most $\binom m2/n$, so the two laws differ in total
variation by $O(n^{-1})$. Also $p_{n,k}\le m/n$, the probability
that $k$ is chosen among the $m$ indices. Since the beta density
here is bounded, \eqref{eq:elementarytest} and~\eqref{eq:rowcdferror}
follow with $\epsilon=1$ in the latter. Thus the two rank rules
have the same limiting density, phase boundary and scales at
and above criticality.

\begin{example}[The median of three draws]\label{eg:median}
The median gives $\mathrm{Beta}(2,2)$, hence $\M(1/2)=8/5$
and $q_c=13/16$. As in Example~\ref{eg:gaussianlocation},
the limiting mean recalled fraction is $1/2$. At $q=3/4$ this walk
is diffusive while the uniform walk is critical.
\end{example}

\begin{example}[Delayed amnesia]\label{eg:delayed}
The largest of $m$ distinct indices gives the unit-step model
of Dhillon, Ghosh and Kataria~\cite[(3.1)--(3.2)]{DGK},
with their integer parameter $a$ denoted here by $m$.
For $n\ge m$ the rank formula becomes
\begin{equation}\label{eq:maxsampling}
 p_{n,k}=\frac{\binom{k-1}{m-1}}{\binom nm}
 =\frac{m\Gamma(k)\Gamma(n-m+1)}{\Gamma(k-m+1)\Gamma(n+1)}
 \quad(m\le k\le n),
\end{equation}
with zero mass on $k<m$. Taking $u=m$, $v=1$
in~\eqref{eq:betadensity}--\eqref{eq:beta-critical} gives the boundary
$q_c=1-1/(4m)$ and critical variance $(2m-1)^2$
in~\cite[Proposition~3.1 and Theorem~3.8]{DGK}.

There is an exact reduction to Section~\ref{ex:rv}. After the shift
$k=i+m-1$ the weights are proportional to $\Gamma(i+m-1)/\Gamma(i)$.
This is Laulin's rule with $\beta=m-1$, started from $X_m$.
The initial displacement $S_{m-1}$ is bounded. In particular, at
$\theta=1-2m(1-q)=0$, \eqref{eq:weighteddiffV} gives
$1+2am+2(am)^2$, the continuous extension at time one
of~\cite[(4.6)]{ChenLaulin} in dimension one.
\end{example}

\subsubsection*{Weights on age}
At step $n+1$ the age of step $k$ is $n+1-k$.
Following Cruz-Su\'arez~\cite[Sections~2--3]{Cruz}, restrict
the range of ages to a window. Take integers $1\le h_n\le n$ with
$h_n=cn+O(1)$, $0<c\le1$. For $b>0$ and $0\le\delta<1$ let
\begin{equation}\label{eq:ageweights}
 p_{n,k}=
 \frac{(n-k+b)^{-\delta}\one_{\{k>n-h_n\}}}{H_{h_n}(b)},
 \qquad H_N(b)=\sum_{i=1}^N(i-1+b)^{-\delta}.
\end{equation}
For $b=1$ and $h_n=n$ this is the power-law rule
of~\cite[Table~1]{Cruz}. A constant kernel
($\delta=0$) gives the recent window.

Integral comparison gives $H_N(b)=N^{1-\delta}/(1-\delta)+O(1)$,
where $H_0(b)=0$. Hence
$f_n(x)\le C(1-x)^{-\delta}$ and, almost everywhere,
\[
 f_n(x)\longrightarrow
 f_{c,\delta}(x)=(1-\delta)c^{\delta-1}(1-x)^{-\delta}
                   \one_{\{x>1-c\}}.
\]
The envelope test~\eqref{eq:rowtests} and dominated convergence
give~\ref{hyp:int}--\ref{hyp:early}. For $\ell=\min(n,\lfloor(n+1)x\rfloor)$,
\[
 F_{n+1}^\circ(x)=
 \left[1-\frac{H_{n-\ell}(b)}{H_{h_n}(b)}\right]_+
 =\left[1-\left(\frac{1-x}{c}\right)^{1-\delta}\right]_+
       +O(n^{\delta-1})
\]
uniformly on $[0,1]$. Here $|\ell/n-x|\le1/n$
and $t^{1-\delta}$ is H\"older continuous of order $1-\delta$.
The leading term is the distribution function of $f_{c,\delta}$,
so~\eqref{eq:rowcdferror} holds with $\epsilon=1-\delta$.

The Mellin transform is
\begin{equation}\label{eq:agemellin}
 \M(z)=(1-\delta)c^{\delta-1}\int_0^c u^{-\delta}(1-u)^{z-1}\dd u .
\end{equation}
Since $f_{c,\delta}$ is nondecreasing, Theorem~\ref{th:diff}
and Remark~\ref{rem:diff} give diffusion throughout $0<q<q_c$.
At $q_c$, \eqref{eq:applicationscriticalclock} holds with
$\lambda=0$. Above $q_c$ the scale is $n^\rho$, with $a\M(\rho)=1$.
For $c=1$ the density is $\mathrm{Beta}(1,1-\delta)$, so
\[
 q_c=\frac12\left(1+
 \frac{\Gamma(3/2-\delta)}{\sqrt\pi\,\Gamma(2-\delta)}\right).
\]
For instance, at $\delta=1/2$ the density is no longer square
integrable, yet $q_c=1/2+1/\pi$ and $C_*=1/\log2$
by~\eqref{eq:beta-critical}.

For $\delta\ge1$ the mass concentrates at relative time one.
The same holds for all $\delta\ge0$ if $h_n=\lfloor n^\gamma\rfloor$
with $0<\gamma<1$. In both proportional and power-law windows
the collision probability is $o(1/\log n)$ for $0\le\delta\le1$,
of order $(\log n)^{-2}$ at $\delta=1$
\cite[Proposition~2 and Corollary~1]{Cruz}. These orders hold
for every $b>0$ by comparison with $b=1$. Thus
Theorem~\ref{th:slln} can still apply when the limiting measure
has no density. Further examples with weights depending on age
or distance from a preferred index are given in the supplementary material, Section~S1.

\subsection{Mixtures and logarithmic perturbations}\label{ex:mixtures}

Let $F_i(\dd x)=f_i(x)\dd x$ be the limiting laws of finitely many
rules satisfying \ref{hyp:int}--\ref{hyp:early}. Select rule $i$
at step $n+1$ with probability $\vartheta_{n,i}$. If
$\vartheta_{n,i}\to\vartheta_i$, the mixture satisfies the same
conditions with $f=\sum_i\vartheta_i f_i$. Indeed, the sum of the
component matrices dominates the mixture, so the common exponents
of Section~\ref{sec:classification} suffice for~\ref{hyp:int} and
\ref{hyp:early}. For~\ref{hyp:avg}, average the bound
\[
 \|f_n-f\|_1\le\sum_i\vartheta_{n,i}\|f_n^{(i)}-f_i\|_1
                    +\sum_i|\vartheta_{n,i}-\vartheta_i|.
\]
Weak convergence~\eqref{eq:weak} also passes to the mixture when
it holds for each component. If only the Ces\`aro means of
$\vartheta_{n,i}$ converge to $\vartheta_i$, apply
\eqref{eq:signedrows} or~\eqref{eq:positive} to the components.
For constant reinforcement both cases give
\begin{equation}\label{eq:mixturecritical}
 \M(z)=\sum_i\vartheta_i\M_i(z),\qquad
 q_c=\frac12\left(1+
       \left[\sum_i\vartheta_i\M_i(1/2)\right]^{-1}\right).
\end{equation}
For constant mixing probabilities $\vartheta_i$ and component cell
masses $F_i(I_{n,k})$,
Corollary~\ref{cor:fixed} applies to $\sum_i\vartheta_iF_i$.
At criticality~\eqref{eq:applicationscriticalclock} holds with
$\lambda=0$ and $C_*=2/[-a\sum_i\vartheta_i\M_i'(1/2)]$.

Earlier recall lowers the threshold. If $U_i\sim F_i$ and
$\Prob(U_1>t)\le\Prob(U_2>t)$ for all $t$, then
$\M_1(s)\ge\M_2(s)$ for $1/2\le s<1$ since $x^{s-1}$ decreases.
Consequently $q_c(F_1)\le q_c(F_2)$ and, for fixed $a$ in the common
supercritical range, the roots of $a\M_i(\rho_i)=1$ satisfy
$\rho_1\ge\rho_2$. Both inequalities are strict if the laws differ.
See Figure~\ref{fig:windows}.

\begin{example}[Alternating halves]\label{eg:halves}
At step $j=n+1$ recall uniformly from the first
$\ell_n=\max(1,\lfloor n/2\rfloor)$ indices if $j$ is even,
and from the last $\ell_n$ if $j$ is odd. Each rule satisfies
\eqref{eq:elementarytest}. Although their limiting laws are
different, their equal frequencies give $f=1$ and $q_c=3/4$.

At $a=1/2$, formula~\eqref{eq:rowM} gives $\gamma_j=\sqrt2$ on even
steps and $\gamma_j=2-\sqrt2$ on odd steps $j\ge3$.
For the selected interval $I_j$, summation by parts yields
\[
 \frac1{\ell_n}\left|\sum_{k\in I_j}(\gamma_k-1)
             (k/j)^{-1/2}\log^i(j/k)\right|
 =O(j^{-1/2}\log^i j),\qquad i=0,1 ,
\]
since the partial sums of $\gamma_k-1$ are bounded and the weights
decrease in $k$. Thus~\eqref{eq:windowerror} gives
$b_j^\circ=1+O(j^{-1/2})$ and
\[
 \mu_{2m}\longrightarrow2+\log 2,\qquad
 \mu_{2m+1}\longrightarrow2-(1+\sqrt2)\log 2 .
\]
Both limits are positive, so~\eqref{eq:lograte} holds with
$\lambda=0$. Proposition~\ref{prop:log}(ii) and
Theorem~\ref{th:main} give $B_n\sim b\sqrt n$ for some $b>0$ and
$jy_j/B_j=\gamma_j/2+o(1)$. Since $\mu_*=2$,
\eqref{eq:applicationscriticalclock} gives standard Brownian motion.
Sampling only odd \emph{indices} gives a uniform weak limit of the
sampling laws but twice this critical variance (Example~\ref{eg:odd}).
\end{example}

In the next two examples the limiting kernel is $g=1/2$.
Changing either the reinforcement or the distribution of the
recalled index can alter the critical normalization.

\begin{example}[Sparse changes in the reinforcement]\label{eg:sparseforce}
For uniform recall, $m_{n+1}=a_{n+1}S_n/n$. This is
\cite[(1)]{Shiozawa} with $\varepsilon_n=0$, $\alpha_n=a_{n+1}$,
and~\cite[(3.6)--(3.7)]{ZhangSA} with $d=1$, $p_j=(1+a_j)/2$.
The sequences $a_n,w_n$ in~\cite[Theorem~11]{Shiozawa} are
$B_n=\prod_{j=2}^n(1+a_j/(j-1))$ and $T_n=\sum_{j=1}^n B_j^{-2}$
in our notation. For one-time limits with time-dependent copying
probabilities see also Fan and Qi~\cite[Section~2.1]{FanQi}, where $p_n$
corresponds to $(1+a_{n+1})/2$.

Modify the logarithmic perturbation of
\cite[Examples~23(iii) and~27]{Shiozawa} on a set of density zero.
Let
\[
 E=\{\lceil k\log k\rceil:k\ge2\},\qquad
 a_j=\frac12+\frac{\eta}{\log(j-1)}+\delta\ind{j\in E}
 \quad\text{for all large }j,
\]
where $0<\eta<1/2$, $0\le\delta<1/2$ and the initial coefficients
lie in $(0,1)$. Since $m=\#(E\cap[1,n])\sim n/\log n$, the mean
of $p_j-3/4$ up to $n$ is asymptotic to $(\eta+\delta)/(2\log n)$.
This gives~\eqref{eq:positive} with $a=1/2$ but falls outside
the rate in~\cite[(3.5)]{ZhangSA}. For $\delta>0$ the sequence
$a_j$ has no limit.

The rounding errors are summable, so
\[
 \sum_{\substack{j\le n\\j\in E}}\frac1{j-1}
 =\sum_{k=2}^{m+1}\frac1{k\log k}+c_1+o(1)
 =\log\log n+c_2+o(1).
\]
Applying the same integral comparison to the $\eta$ term in
$\log B_n$, with summable quadratic errors, gives
$B_n\sim b\sqrt n\,(\log n)^\lambda$, where $b>0$ and
$\lambda=\eta+\delta$. Thus $L_{1/2}\in\RV_\lambda$ and $C_*=1$.
Proposition~\ref{prop:log}(i) gives~\eqref{eq:functionallogcrit}
for $\lambda<1/2$ and a non-Gaussian limit for $\lambda>1/2$.
At equality $T_n\sim b^{-2}\log\log n$, so
Corollary~\ref{cor:clock} gives~\eqref{eq:functionalloglog}.
\end{example}

\begin{example}[A vanishing preference for early steps]\label{eg:vanishing}
Let $q=3/4$, $\ell_n=\max(1,\lfloor n/4\rfloor)$ and
\[
 p_{n,k}=\frac{1-\theta_n}{n}
          +\frac{\theta_n}{\ell_n}\ind{k\le\ell_n},
 \qquad \theta_n=\frac{\gamma}{\gamma+1+\log n},\quad \gamma\ge0 .
\]
The histograms converge uniformly to $1$. At $s=1/2$ the two
component moments tend to $2$ and $4$. Thus~\eqref{eq:windowerror}
gives, for $j=n+1$,
\[
 a\M_j(1/2)=1+\frac{\gamma}{u_j}+O(u_j^{-2}),\qquad
 -a\M_j'(1/2)=2+O(u_j^{-1}).
\]
Consequently $\lambda=\gamma/2$ and Corollary~\ref{cor:log} yields
\begin{equation}\label{eq:mixture}
 \begin{array}{ll}
 0\le\gamma<1:& S_n/\sqrt{n\log n}\Rightarrow\Normal(0,(1-\gamma)^{-1}),\\[3pt]
 \gamma=1:& S_n/\sqrt{n\log n\log\log n}\Rightarrow\Normal(0,1),\\[3pt]
 \gamma>1:& S_n/[\sqrt n\,(\log n)^{\gamma/2}]\xrightarrow{L^p}Z_\gamma .
 \end{array}
\end{equation}
In the last case convergence holds almost surely and in every
finite $L^p$, with a nondegenerate non-Gaussian limit.
Proposition~\ref{prop:log} gives, for $0\le\gamma<1$,
\begin{equation}\label{eq:mixturecriticalfunctional}
 \left(\frac{S_{\lfloor n^t\rfloor}}
 {B_{\lfloor n^t\rfloor}\sqrt{T_n}}\right)_{0\le t\le1}
 \Rightarrow (\mathcal B_{t^{1-\gamma}})_{0\le t\le1}
 \quad\text{in }D([0,1]).
\end{equation}
For $\gamma=1$ use~\eqref{eq:functionalloglog}, and for
$\gamma>1$ use~\eqref{eq:uniformsummable} with the normalization
in~\eqref{eq:mixture} and limit $\sqrt t\,Z_\gamma$.

The moment of the second rule determines the logarithmic
correction. For example, replace the quarter window by the cell
masses of the density
$\widetilde f(x)=\ind{x\le1/4}+3x/2$ on $(0,1)$.
The linear term contributes over the whole interval, so
\[
 \int_0^1\widetilde f(x)\dd x=\tfrac14+\tfrac34=1,\qquad
 \int_0^1 x^{-1/2}\widetilde f(x)\dd x
 =\int_0^{1/4}x^{-1/2}\dd x+\frac32\int_0^1 x^{1/2}\dd x=2 .
\]
Thus the two half-order moments coincide. By~\eqref{eq:rowmellinerror}
the discretization error is $O(j^{-\epsilon})$ for some $\epsilon>0$.
Hence $\lambda=0$ and~\eqref{eq:logvar} gives variance $1$
for every $\gamma$.

Return to the quarter window with $\gamma>1$. To illustrate
Remark~\ref{rem:finitechanges}, start with $X_1=1$ and take
$K_3=1$ or $K_3=2$. From step four onwards apply the same mixture
to $X_3,\ldots,X_n$ with history length $n-2$. Both arrays still
satisfy~\eqref{eq:elementarytest}. The two choices give
$m=\E X_3=a$ and $m=a^2$, respectively. For the original mixture
started at $+1$, write $b=\E Z_\gamma>0$ as given by
Proposition~\ref{prop:log}(ii). By sign symmetry, the limit in
the modified walk has law $X_3 Z_\gamma$ with independent factors.
Its mean is $mb$. Normalizing each walk by its own response
therefore gives distinct limiting second moments
$\E Z_\gamma^2/(mb)^2$.
\end{example}

\begin{example}[Exceptional rows]\label{eg:exceptional}
Let $q=3/4$. For $n=2^j$, $j\ge1$, recall uniformly from the
first $n/2$ steps. Otherwise recall uniformly from the entire
history. Then \ref{hyp:int}--\ref{hyp:early} hold with $f=1$.
In the single-rule representation, $b_{n+1}^\circ$ tends to
$\sqrt2$ on the exceptional rows and to $1$ elsewhere.
Hence $y$ fails to vary regularly by Theorem~\ref{th:main}.
Yet $B_n\sim b\sqrt n$ for some $b>0$. Indeed, $B_{n+1}/B_n$
equals $1+1/(2n)$ except on the exceptional rows, where it equals
$1+B_{n/2}/(nB_n)=1+O(1/n)$. The logarithms of the two products
differ by a convergent series since $\sum_j2^{-j}<\infty$.
The usual limits follow from~\eqref{eq:functionallinearcrit}
and~\eqref{eq:functionallogcrit} with $C_*=1$ and $\lambda=0$.

Treating the early window as a second rule of limiting weight zero
gives $\gamma_{n+1}=\sqrt2$ on the exceptional rows and one elsewhere.
Now $b_j^\circ\to1$ by~\eqref{eq:windowerror} and~\eqref{eq:avgselect}
applied to $|\gamma_k-1|$. The two factors depend on the
representation, while their product is asymptotic to
$jy_j/(\rho B_j)$ in either representation.
\end{example}

\subsubsection*{Perturbations of the transition probabilities}
Consider two sign walks with the same initial law. Suppose that
for $n\ge1$ the conditional probabilities $z_n,\widetilde z_n$ of
$X_{n+1}=1$ stay uniformly away from zero and one. If
$\sup_{\text{histories}}|\widetilde z_n-z_n|\le\epsilon_n$ with
$\sum_n\epsilon_n^2<\infty$, their path measures are equivalent.
Indeed, under the first law the one-step likelihood ratio has
conditional second moment
\[
 \frac{\widetilde z_n^2}{z_n}+\frac{(1-\widetilde z_n)^2}{1-z_n}
 =1+\frac{(\widetilde z_n-z_n)^2}{z_n(1-z_n)}\le1+C\epsilon_n^2.
\]
Iteration bounds the likelihood-ratio martingale in $L^2$.
Interchanging the laws gives square-integrable densities in both
directions. Thus almost sure convergence transfers, as does
convergence in every finite $L^p$ by Cauchy--Schwarz at order $2p$.
The conditioning argument following~\eqref{eq:varianceerror}
transfers the Gaussian process limits with unchanged normalizations.
In the summable regime the amplitude may have a different law.
Its support and absence of atoms are preserved, and
$\E e^{tZ^2}<\infty$ still holds for every $t>0$ by Cauchy--Schwarz.
Thus the law remains non-Gaussian.

\begin{example}[Two copying probabilities]\label{eg:split}
In the model of de Lacerda et al.~\cite[(4)--(5)]{LacerdaBias},
recall is uniform and the copying probabilities are $p_1$ on the
first fraction $\beta$ of the history and $p_2$ on the remainder.
Take $0<p_i<1$, $0<\beta<1$, $a_i=2p_i-1$ and define
\[
 g(x)=a_1\ind{x<\beta}+a_2\ind{x\ge\beta},\qquad
 a=\beta a_1+(1-\beta)a_2.
\]
Draw $U$ uniformly on $(0,1)$, recall $\lceil nU\rceil$ and use
$p_1$ if $U<\beta$, $p_2$ otherwise. This gives
$\mathbf C_{n+1,k}=\int_{I_{n,k}}g(x)\dd x$. Comparing $k$ with $n\beta$
instead, assigning equality either way, affects at most one cell.
The conditional probability changes by at most $1/n$.
More generally, a bounded shift of the cut in grid units gives
an $O(1/n)$ change, so the preceding comparison applies.

The signed histograms are bounded with $L^1$ error $O(1/n)$
relative to $g$. By Theorem~\ref{th:diff} and
Proposition~\ref{prop:windowV}, the diffusive process limit
with variance~\eqref{eq:commonV} holds under~\eqref{eq:hayes} with
\[
 \kappa=\tfrac12-a_2,\qquad b=(a_1-a_2)\sqrt\beta,\qquad h=-\log\beta.
\]
This includes opposite signs. For example, $\beta=1/2$ and
$a_1=-a_2=3/4$ give both $0<b<\kappa$ and
$\int_0^1x^{-1/2}|g(x)|\dd x=3/2$.

If $a_1a_2\ge0$ and $a\ne0$, the continuous split has the same
conditional means and hence the same sign law as~\eqref{eq:model}
with $q=(1+a)/2$ and the cell masses of
\begin{equation}\label{eq:twodecision}
 f_\beta(x)=g(x)/a,\qquad
 a\M(z)=\frac{a_2+(a_1-a_2)\beta^z}{z}.
\end{equation}
For $a_1,a_2\ge0$ and $a>0$ the phase boundary is
$d_\beta:=a_1\sqrt\beta+a_2(1-\sqrt\beta)=1/2$.
Below it the walk is diffusive. Above it
$\rho=a_2+(a_1-a_2)\beta^\rho$. At equality,
$C_*=[1-(a_1-a_2)\sqrt\beta\log\beta]^{-1}$ by~\eqref{eq:mu}.
Table~\ref{tab:memoryrules} gives $q_c$ at fixed $f_\beta$.
At fixed ratio $a_1:a_2$ the critical pair is
$(a_1,a_2)/(2d_\beta)$, which is admissible precisely when
$\max(a_1,a_2)<2d_\beta$. For instance, if $a_1=0$ and $\beta\ge1/4$, then
$d_\beta<1/2$ for all $0<a_2<1$.

For the finite partition in~\cite[(1)--(3)]{LacerdaBias} with cuts
$0=t_0<\cdots<t_m=1$ and reinforcements $a_i$ on $(t_{i-1},t_i]$,
$z\M_g(z)=\sum_i a_i(t_i^z-t_{i-1}^z)$ for $\Rea z>0$. Again the
density is $g/a$ if the $a_i$ have a common sign and $a=\int_0^1g\ne0$.
\end{example}

\subsection{Sharpness and scope of the assumptions}\label{ex:scope}

A weak limit of the recalled fraction determines neither the
concentration of a single row nor how often the same index is
favored across rows. We first consider the strong law and then
examine what each of~\ref{hyp:int}--\ref{hyp:early} contributes
to the fluctuation results.

\begin{remark}\label{rem:singular}
Under~\ref{hyp:int} and~\ref{hyp:early}, every subsequential weak
limit of $\nu_n$ has an admissible density. Indeed, spreading each mass over its grid
interval moves it by at most $1/n$. Extract a further subsequence
on which $f_n$ converges weakly in $L^{p_0}(0,1)$ and its restriction
converges weakly in $L^{r_0}(0,c_0)$. Testing against continuous
functions identifies the first limit as the density and the second
as its restriction.
\end{remark}

\begin{example}[Short windows and singular sampling laws]\label{eg:singular}
For uniform sampling from a nonempty deterministic set
$\mathcal I_n\subseteq\{1,\ldots,n\}$ of size $h_n$, one has
\[
 \|f_n\|_{L^{p_0}}^{p_0}=(n/h_n)^{p_0-1},\qquad
 \sum_{k\le n}p_{n,k}^2=h_n^{-1}.
\]
Thus memories with $h_n=o(n)$ lie outside~\ref{hyp:int}, while
the collision criterion in Theorem~\ref{th:slln} applies when
$h_n/\log n\to\infty$.
Initial and recent windows of length $h_n=o(n)$ with
$h_n/\log n\to\infty$ satisfy this criterion and have limits
$\delta_0$ and $\delta_1$, respectively. For a singular continuous
example, let $H$ be the Cantor law, the distribution of
$\sum_{j\ge1}2\varepsilon_j3^{-j}$ for independent Bernoulli
variables $\varepsilon_j$ of parameter $1/2$, and take
$p_{n,k}=H(I_{n,k})$. Write $d_C=\log2/\log3$.
An interval of length $1/n$ meets at most two basic Cantor
intervals of level $\lfloor\log n/\log3\rfloor$, each of mass
$2^{-\lfloor\log n/\log3\rfloor}$. Thus
\[
 \sum_{k\le n}p_{n,k}^2\le\max_{k\le n}p_{n,k}
 \le4n^{-d_C}.
\]
The measures $\nu_n$ converge weakly to $H$, and the collision
criterion gives the uniform strong law in Theorem~\ref{th:slln}.

The same weak sampling limit can accompany different path behavior.
For $p_{n,1}=1$, one has $\nu_n\Rightarrow\delta_0$ and
$S_n/n\to aX_1$ almost surely~\cite[Theorem~5.2(b) and
Remark~5.2]{GSLimited}. Uniform recall from the first $\ell_n$
steps with $\ell_n\to\infty$ and $\ell_n/n\to0$ has the same
sampling limit and satisfies $S_n/n\to0$ by Corollary~\ref{cor:early}.
Recall from the latest step and uniform recall from the latest two
steps both have limit $\delta_1$. Both walks have zero limiting
speed almost surely. Their Gaussian limits have respective variances
$(1+a)/(1-a)$ and $(2+a)/[(1-a)(2-a)]$ by
\cite[Theorems~8.1, 8.2 and~9.1]{GSLimited}.
For latest-step recall, for instance, $m_j=aX_{j-1}$, so the
innovation variance remains equal to $1-a^2$.
\end{example}

\begin{example}[Sampling only odd indices]\label{eg:odd}
A perturbation on the scale of adjacent indices can change both
the diffusive and critical variances while preserving the weak
limit of the sampling laws. If $p_{n,k}=\ind{k\ {\rm odd}}/\lceil n/2\rceil$,
then $p_{n,k}\le2/n$, so Lemma~\ref{lem:rowtest}(ii) gives
\ref{hyp:int} and~\ref{hyp:early} for every finite $r_0>2$. The distribution functions of $\nu_n$ differ from $x$ by
$O(1/n)$ uniformly, giving~\eqref{eq:weak} with $f=1$. However,
$\|f_n-1\|_1\to1$, so~\ref{hyp:avg} fails.
Nevertheless, $N^{-1}\sum_{n\le N} f_n\to1$ in $L^1$. For irrational
$x$, the fractional parts of $nx/2$ are equidistributed, so
$\lceil nx\rceil$ is odd with limiting frequency $1/2$. Now use
$f_n\le2$ and dominated convergence. Thus averaging the histograms
before taking the norm can lose information.
Nor can a finite mixture as in~\eqref{eq:signedrows} represent
these rows for $a\ne0$. Along a common subsequence all component
histograms would converge in $L^1$ by~\ref{hyp:avg}, and all
multipliers would converge by boundedness. This would force an
$L^1$ limit, necessarily uniform for the sampling histograms.

For a direct comparison let $0<a\le1/2$ and
$O_m=\sum_{i\le m}X_{2i-1}$. The conditional means of $X_{2i}$
and $X_{2i+1}$ both equal $aO_i/i$. Thus $O$ is the uniform
elephant walk, and for $m\ge0$, with $U_0=V_0=0$,
\[
 S_{2m+1}=2O_{m+1}-X_1+V_m-U_m,\qquad
 (U_m,V_m)=\sum_{i=1}^m(\xi_{2i+1},\xi_{2i}).
\]
Given $\F_{2i-1}$ the two signs are independent, so the summands
have conditional covariance $(1-a^2O_i^2/i^2)\mathrm{Id}_2\to \mathrm{Id}_2$ almost
surely by Theorem~\ref{th:slln}. For $a<1/2$ the uniform-recall
kernel limit~\eqref{eq:uniformkernel} and the martingale criterion
following~\eqref{eq:cltcrit} give
\[
 \frac{(O_{m+1},U_m,V_m)}{\sqrt{m+1}}
 \Rightarrow \left(\int_0^1 x^{-a}\dd\mathcal B_x,\,
                 \mathcal B_1,\,\mathcal B'_1\right),
\]
where $\mathcal B'$ is independent of $\mathcal B$.
Indeed $U_m$ uses precisely the innovations of $O$ after its
initial sign. The limiting variance of $S_n/\sqrt n$ is therefore
\[
 \tfrac12\left(1+\int_0^1(2x^{-a}-1)^2\dd x\right)
 =\frac1{1-2a}+\frac{2a^2}{(1-a)(1-2a)} .
\]

At $a=1/2$, Doob's inequality and~\eqref{eq:innovationmoment}
give $\E\max_{m\le h}|V_m-U_m|^4\le Ch^2$. Summing the resulting
probability bounds over dyadic blocks yields
\[
 \Prob\left(\max_{m\le n}
 \frac{|V_m-U_m|}{\sqrt{(m+1)\log n}}>\epsilon\right)
 \le \frac{C(1+\log n)}{\epsilon^4(\log n)^2}\to0 .
\]
With $k_n(t)=\lceil\lfloor n^t\rfloor/2\rceil$,
$\log k_n(t)/\log n\to t$ uniformly on $[0,1]$.
The multiplier $2\sqrt{k_n(t)/n^t}$ is bounded and tends to
$\sqrt2$ uniformly away from zero. Apply~\eqref{eq:applicationscriticalclock}
to $O$ at these times, using continuity at zero and the unit
error in passing from an odd to an even endpoint. We obtain
\[
 \left(\frac{S_{\lfloor n^t\rfloor}}{\sqrt{n^t\log n}}\right)_{0\le t\le1}
 \Rightarrow (\sqrt2\,\mathcal B_t)_{0\le t\le1}
 \quad\text{in }D([0,1]).
\]
The mean identity $B_{2m+1}=2\prod_{i\le m}(1+a/i)-1$ also gives
$B_n\sqrt{T_n}\sim\sqrt{n\log n}$ at $a=1/2$.

\end{example}

\begin{example}[A vanishing preference for the first step]\label{eg:firststep}
Fix $0<a<1/2$, start with
$X_1=1$, and take
\[
 p_{n,k}=\frac{1-n^{-1/2}}n+n^{-1/2}\one_{\{k=1\}}.
\]
Here $f_n\to1$ in $L^1$, while
$\|f_n\|_2^2=2-1/n$. Thus the limiting memory is uniform and the row
square norms stay bounded. The first grid interval has height of
order $\sqrt n$. Hence $\|f_n\|_{L^r(0,c)}\to\infty$ for every
$r>2$ and every $0<c<1$, violating~\ref{hyp:early}.
The second bound in~\ref{hyp:int} fails as well, since the first
column is not in $\ell^{r_0/(r_0-1)}$.
To compute the effect of this column, let
$c_n=a(1-n^{-1/2})/n$ and
$\Theta_n=\prod_{i<n}(1+c_i)$. Since
$c_n=a/n+O(n^{-3/2})$, $\Theta_n\sim c_\Theta n^a$ for some $c_\Theta>0$. The mean satisfies
\[
 B_{n+1}=(1+c_n)B_n+a n^{-1/2},\qquad
 B_n=\Theta_n\left(1+a\sum_{i<n}\frac{i^{-1/2}}{\Theta_{i+1}}\right).
\]
Karamata's theorem implies $B_n/\sqrt n\to a/(1/2-a)$. The row
collision probability is $2/n-1/n^2$, so $m_j\to0$ almost surely
by Theorem~\ref{th:slln}. Since $X_1=1$, centering removes the extra first-step term.
The last paragraph of Section~\ref{sec:diff} applies with
$\mathbf C_{n+1,k}=c_n$ for $k\le n$, $D_j=\xi_j$ and $s=1$.
The limiting kernel is $g=a$.
As $B_n$ is increasing, convergence of the rescaled means is
uniform on compact time intervals. Thus, in $D([0,T])$,
\begin{equation}\label{eq:L2counter}
 \left(\frac{S_{\lfloor nt\rfloor}}{\sqrt n}\right)_{0\le t\le T}
 \Rightarrow
 \left(\frac{2a\sqrt t}{1-2a}
         +\int_0^t(t/x)^a\dd\mathcal B_x\right)_{0\le t\le T}.
\end{equation}
By symmetry, a fair first step gives at time one an equal mixture of
normal laws with means $\pm2a/(1-2a)$ and variance $1/(1-2a)$,
which is non-Gaussian.
\end{example}

\begin{example}[A moving preferred index]\label{eg:moving}
The effect changes when the preferred step moves away from the
origin. Consider
\[
 p_{n,k}=\frac{1-n^{-1/3}}n+n^{-1/3}\ind{k=\lfloor\sqrt n\rfloor}.
\]
Here $f_n\to1$ in $L^1$ and $\|f_n\|_{3/2}\le2$, while
$\|f_n\|_{L^2(0,c)}\ge n^{1/6}$ eventually for every $c>0$.
For the operator bound in~\ref{hyp:int}, write
$(Ez)_{n+1}=n^{-1/3}z_{\lfloor\sqrt n\rfloor}$, $ (Ez)_1=0$.
Although the column sums of $E$ are unbounded, for finitely
supported $z$ we have
\[
 \|Ez\|_{3/2}^{3/2}
 =\sum_{k\ge1}|z_k|^{3/2}
    \sum_{n=k^2}^{(k+1)^2-1} (n^{-1/3})^{3/2}
 \le\sum_{k\ge1}|z_k|^{3/2}\frac{2k+1}{k}
 \le3\|z\|_{3/2}^{3/2}.
\]
The uniform part is bounded on $\ell^{3/2}$ by Hardy's inequality.
Duality gives $\|uP\|_3\le C\|u\|_3$, hence~\ref{hyp:int} with
$p_0=3/2$ and $r_0=3$. Theorem~\ref{th:diff} gives the same
diffusive limit as uniform recall for $0<a<1/2$.
\end{example}

\begin{example}[An exceptional row at each geometric scale]\label{eg:early}
At $a=1/2$ use uniform recall except at $j=4^m$, $m\ge1$,
where $P_{jk}=(1-j^{-1/2})/(j-1)+j^{-1/2}\one_{\{k=1\}}$.
The histograms are bounded in $L^2$ and converge to $1$ in $L^1$.
The extra masses have bounded row and column sums. Interpolation
for this part and Lemma~\ref{lem:rowtest}(i) for uniform recall
give the operator bound. Thus \ref{hyp:int}--\ref{hyp:avg}
hold, but \ref{hyp:early} fails.

Let $H_n=\prod_{i<n}(1+1/(2i))\sim2\sqrt{n/\pi}$.
The ratio $B_j/H_j$ is constant between modified rows. At such
a row it increases by
\[
 \frac{1-B_{j-1}/(j-1)}{2\sqrt j\,H_j}\in[0,1/(2\sqrt j)].
\]
Consequently $B_n\sim c\sqrt n$ with
$0<c\le3/\sqrt\pi<2$. Along the modified rows the uniform part
of $b_j^\circ$ tends to one and the added part equals $1/2$.
The mean recursion therefore gives, along $j=4^m$,
\[
 \lim_{m\to\infty}\frac{jy_j}{B_j}=\frac12+\frac{1}{2c}
 >\frac34=\lim_{m\to\infty}\rho\gamma_j b_j^\circ .
\]
Thus an $L^2$ bound in place of~\ref{hyp:early} does not suffice
for the individual increment asymptotics in Theorem~\ref{th:main}.
\end{example}

\begin{example}[Repeated preference for one step]\label{eg:spikes}
We compare the duration of a preference with the diffusive scale. Fix $0<a<1/2$. For dyadic $N\ge2$ let $b_N=\lfloor N^\beta\rfloor$,
$0\le\beta\le1$. For the next $b_N$ steps after $N$, recall step
$N$ with probability $N^{-1/3}$ and otherwise sample uniformly.
Use uniform recall at all other times. Thus, on $N<j\le N+b_N$,
\[
 P_{jk}=\frac{1-N^{-1/3}}{j-1}+N^{-1/3}\one_{\{k=N\}},
 \qquad k<j .
\]
The histograms converge to $1$ in $L^1$. They are uniformly
bounded in $L^{3/2}(0,1)$ and in $L^\infty(0,1/3)$, apart from
finitely many initial rows which do not affect the bounds.

Let $E$ consist of the extra masses $N^{-1/3}$ alone. The
remaining matrix is dominated by uniform sampling. For $1<s<\infty$,
the disjoint time intervals and distinct target indices give
\begin{equation}\label{eq:spikenorm}
 \sup_{u\ne0}\frac{\|uE\|_s}{\|u\|_s}
 =\sup_{N=2^l,\,l\ge1}N^{-1/3} b_N^{1-1/s}.
\end{equation}
Indeed, apply H\"older's inequality on each interval and test
on its indicator. The right side is finite for some $s>2$
exactly when $\beta<2/3$. This is therefore the exact range
of~\ref{hyp:int}, and Theorem~\ref{th:diff} applies in this range.
For $1/3<\beta<2/3$ the sufficient condition
of Lemma~\ref{lem:rowtest}(i) fails. Any part with uniformly bounded $L^s$ histograms, $s>2$,
has entries $O(N^{1/s-1})=o(N^{-1/3})$ on the interval. The
remaining mass in column $N$ is at least $(1-o(1))b_N N^{-1/3}$.

The threshold for the diffusive limit is $5/6$.
For all $\beta$, the row collision probabilities are $O(j^{-2/3})$,
so $m_j\to0$ almost surely by Theorem~\ref{th:slln}.
Define $U_0=0$, $U_1=X_1$ and
$U_j=(1+a/(j-1))U_{j-1}+\xi_j$ for $j\ge2$.
The increments of $U$ satisfy the uniform-recall recursion with
inputs $X_1,\xi_2,\ldots$. Since
$\E(\xi_j^2\mid\F_{j-1})\to1$, the last paragraph of
Section~\ref{sec:diff} gives the usual diffusive limit for $U$.
The recursion for $S$ contains the additional term
$aN^{-1/3}(X_N-S_{j-1}/(j-1))$ on the block after $N$.
Using $\prod_{i=j}^{m-1}(1+a/i)\le C(m/j)^a$ and summing over
dyadic $N$ gives
\[
 \max_{m\le n}|S_m-U_m|
 \le Cn^a\sum_{\substack{N<n\\N\ \mathrm{dyadic}}}N^{\beta-1/3-a}
 =O\big((n^a+n^{\beta-1/3})(1+\log n)\big).
\]
This is $o(\sqrt n)$ for $\beta<5/6$.

For $\beta\ge5/6$, let $Y_N=S_{N+b_N}-S_N$. The coefficient
of $\xi_N$ in $Y_N$ is at least $ab_N N^{-1/3}$ by positivity
in~\eqref{eq:W}. Let $V_N$ be the squared norm of its coefficient
row. Since $\E X_1^2=1$ and $|m_j|\le a$ for $j\ge2$,
orthogonality and~\eqref{eq:innovationmoment} give
$\E Y_N^2\ge(1-a^2)V_N$ and $\E Y_N^4\le C V_N^2$.
Paley--Zygmund therefore yields
\[
 \Prob\{|Y_N|\ge c b_N N^{-1/3}\}\ge c'>0,\qquad
 \frac{b_N N^{-1/3}}{\sqrt N}\sim N^{\beta-5/6}.
\]
At $\beta=5/6$ the rescaled path has an increment of order at least
one over an interval of length $b_N/N\to0$ with probability bounded
away from zero. Its jumps have size $N^{-1/2}$, so any $J_1$ limit
would be continuous. This rules out tightness in $D([0,2])$.

At this endpoint the laws of $S_m/\sqrt m$ are tight but do
not converge. Indeed the dyadic sum above is geometric with
exponent $1/2-a>0$, giving $|S_m-U_m|\le C\sqrt m$.
By~\eqref{eq:innovationmoment} and
$\sum_{j\le m}(m/j)^{2a}=O(m)$, we have $\|U_m\|_4=O(\sqrt m)$.
Thus $S_m^2/m$ is uniformly integrable. Since the coefficient
rows of $S_N$ and $Y_N$ are nonnegative, orthogonality gives
$\E(S_NY_N)\ge0$. Consequently
\[
 \E S_{N+b_N}^2-\E S_N^2\ge\E Y_N^2\ge cN .
\]
As $b_N=o(N)$, this rules out convergence of $\E S_m^2/m$
and hence convergence in law of $S_m/\sqrt m$.

For $\beta>5/6$ the same lower bound on the coefficient and the
same moment argument apply to $S_{2N}$, so $S_{2N}/\sqrt{2N}$
is not tight.
\end{example}

\subsubsection*{Different time and memory conventions}
The terminal-horizon models in~\cite{GSIncreasing,RTT1,RTT2}
choose a prefix for each terminal time $N$ and run a different walk
for each $N$. Corollary~\ref{cor:early} concerns one walk with a
prefix updated at every step. A different issue arises in
\cite{BaurMemory,LaulinReinforced}, where the sampling probabilities
are random because past recalls modify the weights.

\begin{remark}\label{rem:nakano}
Writing $p_{n,k}$ for the sampling weights $\mu_{n,k}$ of
Nakano~\cite{Nakano}, the conditional mean in his model is
\[
 \E(X_{n+1}\mid\F_n)
   =\alpha_n\sum_{k=1}^n p_{n,k}X_k+(1-\alpha_n)\varepsilon_n .
\]
The choice $\varepsilon_n=0$, $\alpha_n=a_{n+1}$ and
$p_{n,k}=aP_{n+1,k}/a_{n+1}$ gives~\eqref{eq:positive}.

The fractional Brownian and Riemann--Liouville limits in
\cite[Theorems~3.1--3.2]{Nakano} use $\alpha_n\to1$ and, for a parameter
$0<\gamma<1/2$, sampling arrays satisfying
\[
 p_{n,n}\longrightarrow\gamma,\qquad
 \nu_n\Rightarrow\delta_1,\qquad
 n^{r-1}\sum_{k\le n}p_{n,k}^r
   \ge n^{r-1}p_{n,n}^r\longrightarrow\infty
 \quad(r>1).
\]
Indeed, let $u_\ell=\Gamma(\ell-\gamma)/[\Gamma(\ell)\Gamma(1-\gamma)]$.
For each fixed $\ell\ge1$, both arrays in \cite[Theorems~3.1--3.2]{Nakano}
give $\alpha_n p_{n,n+1-\ell}\to u_\ell-u_{\ell+1}$.
The limits sum to $u_1=1$. Since $\alpha_n\le1$, we obtain
$\alpha_n\to1$ and tightness of the lag distributions. In particular, their histograms also
fail~\ref{hyp:avg} since for any fixed density $f$,
$\|f_n-f\|_1\ge p_{n,n}-\int_{1-1/n}^1f(x)\dd x$ has a
positive lower limit. In these two constructions $\gamma$ fixes both
the limiting lag weights and the Hurst exponent $1/2+\gamma$.
The weak limit $\delta_1$ retains neither quantity.
Its Mellin transform is identically one and its logarithmic first
moment is zero. These models therefore call for asymptotic conditions
on the lag scale, in addition to the location of the recalled time.
\end{remark}


\section{Proofs of the main results}\label{sec:proofs}


All the proofs start from the innovation coefficients in~\eqref{eq:W}.
The next table separates estimates at one observation time from
those needed for tightness. Lemmas~\ref{lem:serieslaw},
\ref{lem:rowtest} and~\ref{lem:energy} supply, respectively, the
distributional properties of the limiting series, tests on the
sampling laws and a maximal inequality used throughout.

\begin{center}
\small
\begin{tabular}{@{}>{\raggedright\arraybackslash}p{.21\linewidth}>{\raggedright\arraybackslash}p{.46\linewidth}>{\raggedright\arraybackslash}p{.245\linewidth}@{}}
\toprule
Topic & Main estimate & Result\\
\midrule
Diffusion & Operator comparison and tests with complex powers
  in Section~\ref{sec:diff} & Theorem~\ref{th:diff}\\[3pt]
Mean growth & Convolution identity and Proposition~\ref{prop:rv}
 & Theorem~\ref{th:main}\\[3pt]
Two observation times & Entrance laws (Lemma~\ref{lem:entrance})
 and the bound~\eqref{eq:twotimes} on row differences
 & Proposition~\ref{prop:block}\\[3pt]
Path limits & Interpolation on the response clock
 (Lemma~\ref{lem:criticaltime}) and the summable tail bound
 & Theorem~\ref{th:main},\newline Corollary~\ref{cor:clock}\\[3pt]
Critical scales & Finite inputs and density tilts
 (Lemmas~\ref{lem:finiteforcing} and~\ref{lem:prescribe})
 & Theorem~\ref{th:inverse}\\[3pt]
Fixed weights & Weighted martingale and maximal bound~\eqref{eq:fixedmax}
 & Proposition~\ref{prop:singularweights},\newline Corollary~\ref{cor:twolog}\\
\bottomrule
\end{tabular}
\end{center}

\subsection{Innovation representation and diffusive limits}\label{sec:diff}

We use the innovation representation of Nakano~\cite[Proposition~2.4
and Remark~4.1]{Nakano}. For the signed recursion~\eqref{eq:linear},
write $\mathbf C=(\mathbf C_{jk})$, $D_1=X_1$ and $D_k=\xi_k$ for $k\ge2$.
Solving $X=D+\mathbf C X$ on the first $n$ coordinates gives
\begin{equation}\label{eq:W}
 S_n=\sum_{k=1}^n W_{n,k}D_k,\qquad
 W_{n,k}=1+\sum_{j=k+1}^n \mathbf C_{jk}W_{n,j}.
\end{equation}
Indeed, the coefficient row is
$\mathbf1^\top(I-\mathbf C^{[n]})^{-1}$, where $\mathbf C^{[n]}$
is the leading $n\times n$ submatrix and $\mathbf1$ the column
of ones. This formula holds for any forcing $D$. In particular,
the input $(1,0,\ldots)$ gives $W_{n,1}=B_n$ in~\eqref{eq:y}.
We extend $W_{n,k}$ by zero for $k>n$, including $n=0$.

Conditional on $\F_{k-1}$, $\xi_k$ has mean zero, variance $1-m_k^2$
and range of length at most two. For finitely supported real $(c_k)$,
we iterate Hoeffding's bound~\cite[equation~(4.16)]{Hoeffding}
and integrate the resulting tail estimate to obtain
\begin{equation}\label{eq:innovationmoment}
 \E\exp\left(t\sum_k c_k\xi_k\right)
 \le\exp\left(\frac{t^2}{2}\sum_kc_k^2\right),\qquad
 \left\|\sum_k c_k\xi_k\right\|_p
 \le C_p\left(\sum_kc_k^2\right)^{1/2},
\end{equation}
where $t\in\R$ and $1\le p<\infty$. For $(c_k)\in\ell^2$ the partial
sums converge almost surely by the $L^2$ martingale convergence
theorem and in every finite $L^p$ by the second estimate on tails.
Fatou's lemma extends the first estimate to the limit.
By Cauchy--Schwarz the second estimate, with a possibly larger
constant, remains valid for $D_k$ or after replacing any fixed
finite set of innovations by bounded variables.

The next lemma applies to the amplitudes in both
Theorem~\ref{th:main} and Proposition~\ref{prop:singularweights}.
\begin{lemma}\label{lem:serieslaw}
Let $N\ge1$, let $V$ be bounded and $\F_N$-measurable, and let
$(c_k)_{k>N}$ be deterministic and square summable.
Then $Y=V+\sum_{k>N}c_k\xi_k$ satisfies
\begin{equation}\label{eq:series-square}
 \E e^{tY^2}<\infty\qquad(t>0).
\end{equation}
Suppose in addition that $|m_k|\le\theta<1$ almost surely for
all $k>N$. If infinitely many $c_k$ are nonzero, $Y$ has no atoms.
If $\sum_{k>N}|c_k|=\infty$, its support is $\R$.
These conclusions hold also conditional on any finite history of
positive probability.
\end{lemma}
\begin{proof}
For $m\ge N$ write $Y_m=V+\sum_{N<k\le m}c_k\xi_k$,
$s_m^2=\sum_{k>m}c_k^2$ and $\E_m=\E(\,\cdot\mid\F_m)$.
The conditional form of~\eqref{eq:innovationmoment} gives
$\Prob(|Y-Y_m|>u\mid\F_m)\le2e^{-u^2/(2s_m^2)}$ for $s_m>0$.
For fixed $t>0$ choose $m$ with $4ts_m^2<1$.
Then $\E e^{2t(Y-Y_m)^2}<\infty$ by integration if $s_m>0$ and
by equality $Y=Y_m$ otherwise. Boundedness of $Y_m$ gives
\eqref{eq:series-square}.

If every $s_m>0$, set $U_m=(Y-Y_m)/s_m$.
Conditional orthogonality and $|m_k|\le\theta$ for $k>N$ give
$\E_m U_m=0$ and $1-\theta^2\le\E_m U_m^2\le1$. The tail bound gives
$\E_m U_m^4\le C$. For fixed $z\in\R$ write $b_m=(z-Y_m)/s_m$.
By conditional Cauchy--Schwarz,
\[
 \Prob(Y\ne z\mid\F_m)
 \ge\frac{\bigl(\E_m[(U_m-b_m)^2]\bigr)^2}{\E_m[(U_m-b_m)^4]}
 \ge\frac{(1-\theta^2+b_m^2)^2}{8(C+b_m^4)}
 \ge c_\theta>0 .
\]
The left side tends almost surely to $\one_{\{Y\ne z\}}$ by
martingale convergence. Hence $\Prob(Y=z)=0$.

Suppose now that $\sum_{k>N}|c_k|=\infty$. Starting from any
admissible history through $N$, choose each successive sign so
that $c_k(X_k-m_k)$ points towards a prescribed $x\in\R$, breaking ties freely.
Its magnitude lies between $(1-\theta)|c_k|$ and $(1+\theta)|c_k|$.
Thus the partial sums approach $x$ along this choice, since they
cannot stay strictly on one side and the overshoots tend to zero.
Every finite prefix has positive conditional probability since
each sign has probability at least $(1-\theta)/2$. Choose a prefix
with $|Y_m-x|<\epsilon/2$ and $s_m<\epsilon/2$.
The remaining tail is conditionally centered with variance at
most $s_m^2$. Given this prefix, the probability of $|Y-x|<\epsilon$
is therefore at least $1-4s_m^2/\epsilon^2>0$.
The argument can start after any longer prefix.
\end{proof}
In particular every nondegenerate $Y$ in Lemma~\ref{lem:serieslaw}
is non-Gaussian, since a Gaussian of variance $\sigma^2>0$ has
infinite square exponential moment for $t>1/(2\sigma^2)$.

\begin{proof}[Proof of Theorem~\ref{th:slln}]
For deterministic rows $b_j=(b_{jk})_k\in\ell^2$ with
$\|b_j\|_2^2\log j\to0$, the exponential bound
in~\eqref{eq:innovationmoment} gives, for fixed $\epsilon>0$,
\[
 \Prob\left(\left|\sum_k b_{jk}\xi_k\right|>\epsilon\right)
 \le 2\exp\left(-\frac{\epsilon^2}{2\|b_j\|_2^2}\right)
 \le 2j^{-2}
\]
eventually, with the middle term interpreted as zero for a zero row.
The sum tends to zero almost surely by Borel--Cantelli.
The same conclusion holds for any uniformly bounded martingale
differences by rescaling, and also for $D_k$ since $b_{j1}\to0$.

Apply this observation to $b_j=\mathbf C_{j,\cdot}$. Then
$m_j=\sum_{k<j}\mathbf C_{jk}m_k+o(1)$ almost surely. Each fixed prefix
contributes $o(1)$ since $\|\mathbf C_{j,\cdot}\|_2\to0$. Removing such
a prefix and then increasing its length gives
\[
 \limsup_j|m_j|\le\theta\limsup_j|m_j|,\qquad
 \theta=\limsup_{j\to\infty}\sum_{k<j}|\mathbf C_{jk}|<1 .
\]
Thus $m_j\to0$ almost surely. The same observation with
$b_{jk}=\one_{\{k\le j\}}/j$ yields $S_j/j\to0$ by Ces\`aro averaging.
This implies $\max_{k\le nT}|S_k|/n\to0$ by separating a fixed
prefix. The bound $|S_k|\le k$ gives convergence in every finite $L^p$.

By H\"older's inequality on one grid cell, the first bound
in~\ref{hyp:int} gives $\max_{k<j}P_{jk}=O(j^{1/p_0-1})$. The same
bound holds for $\max_{k<j}|\mathbf C_{jk}|$ for any finite combination of
such arrays with bounded coefficients, using the smallest $p_0>1$.
The logarithmic condition follows from
$\|\mathbf C_{j,\cdot}\|_2^2\le\max_{k<j}|\mathbf C_{jk}|$ by~\eqref{eq:linear}.
\end{proof}

The first test separates a part controlled near zero from
a part with bounded column sums. The second is convenient when
a common integrable envelope is available.

\begin{lemma}\label{lem:rowtest}
Fix $1<p_0<2<s<\infty$ and $0<c<1$.
\begin{enumerate}[label=\textup{(\roman*)},leftmargin=2.1em]
\item Write $P=P^0+P^1$ with nonnegative entries and denote their
histograms by $h_{n,0},h_{n,1}$. Suppose
\[
 \sup_n\|h_{n,0}\|_s<\infty,\qquad
 \sup_n\|h_{n,1}\|_{p_0}<\infty .
\]
If $P^1$ has bounded column sums and $P^1_{jk}=0$ for $k\le cj$,
then~\ref{hyp:int} and~\ref{hyp:early} hold for every $2<r_0<s$.
\item Let $H\ge0$ belong to $L^{p_0}(0,1)$ and $L^s(0,c)$.
Write $\bar H_n$ for its averages on the cells $I_{n,k}$. The
same conclusion holds if
\begin{equation}\label{eq:rowtests}
 \sup_n\|(f_n-\bar H_n)_+\|_s<\infty .
\end{equation}
\item Condition~\eqref{eq:cumulativetest} implies
\ref{hyp:int}, \ref{hyp:early} and $f_n\to f$ in $L^1$, hence~\ref{hyp:avg}
and~\eqref{eq:weak}.
\end{enumerate}
\end{lemma}
\begin{proof}
(i) The histogram bounds in~\ref{hyp:int} and~\ref{hyp:early} follow since
$h_{n,1}$ vanishes on $(0,c/2)$ for all sufficiently large $n$.
The row and column sums of $P^1$ are bounded, so it acts boundedly
on every $\ell^p$, $1\le p\le\infty$, by interpolation.
For $s'=s/(s-1)$, H\"older's inequality gives
\[
 |(P^0 z)_{n+1}|\le C\left(\frac1n\sum_{k\le n}|z_k|^{s'}\right)^{1/s'}.
\]
Since $v=r_0/(r_0-1)>s'$, Hardy's inequality~\cite[Theorem~326]{HLP}
at exponent $v/s'$ bounds $P^0$ on $\ell^v$. Duality now gives
the second bound in~\ref{hyp:int}.

(ii) In~\eqref{eq:rowtests} we may replace $H$ by $H\one_{[c,1]}$
since the omitted part is in $L^s$ and cell averaging is contractive.
With $H$ so truncated, define
\[
 P^1_{n+1,k}=\min\left(p_{n,k},\int_{I_{n,k}}H(x)\dd x\right)
 \quad (k\le n),\qquad P^0=P-P^1 .
\]
The two histograms $(f_n-\bar H_n)_+$ and $f_n\wedge\bar H_n$
satisfy the bounds in (i) by~\eqref{eq:rowtests} and Jensen's inequality.
Positive entries of $P^1$ require $k>cn\ge c(n+1)/2$.
For fixed $k$ and $x\ge c$, at most $1+1/c$ integers $n$ satisfy
$k-1<nx\le k$. Thus the column sums are bounded by $(1+1/c)\|H\|_1$.
Apply (i) with $c/2$.

(iii) The second bound in~\eqref{eq:cumulativetest} controls the total
variation of $f_n$ and hence its supremum, since its integral is
bounded. This gives (ii) with $H=0$. The first bound then gives
uniform convergence of the histogram distribution functions to $F$
by continuity of $F$. On $M$ equal intervals the cell averages of
$f_n$ therefore converge to those of $f$ for fixed $M$. The $L^1$
cost of averaging $f_n$ is at most its total variation divided by
$M$. Letting $M\to\infty$ gives the result by the approximation
argument in Section~\ref{sec:model}.
\end{proof}

\subsubsection*{Gaussian limits for weighted innovations}

If $m_j\to0$ almost surely and $t_n>0$, the two conditions
\begin{equation}\label{eq:cltcrit}
 t_n^{-2}\sum_{k\le n} W_{n,k}^2\to V>0,\qquad
 \max_{k\le n}|W_{n,k}|/t_n\to0
\end{equation}
give $S_n/t_n\Rightarrow\Normal(0,V)$. We give the vector form of the martingale
criterion for use also in Example~\ref{eg:odd}.

Let $(Z_k)$ be uniformly bounded martingale differences in a fixed
Euclidean space, with conditional covariance matrices
$\Sigma_k=\E(Z_k Z_k^\top\mid\F_{k-1})\to\Sigma$ almost surely for
a deterministic $\Sigma$. Suppose the deterministic vectors
$c_{n,k}$ have finite support in $k$ for each $n$ and satisfy
\[
 \sup_n\sum_k|c_{n,k}|^2<\infty,\qquad
 \max_k|c_{n,k}|\to0,\qquad
 \sum_k c_{n,k}^\top\Sigma c_{n,k}\to V\ge0 .
\]
Then $\sum_k c_{n,k}^\top Z_k\Rightarrow\Normal(0,V)$.
The same limit holds conditional on any event of positive probability in
$\F_\infty=\sigma(\bigcup_k\F_k)$.

Indeed, let $V_n\ge0$ satisfy
$V_n^2=\sum_k c_{n,k}^\top\Sigma_k c_{n,k}$.
Then $V_n^2\to V$ almost surely, since for each $K$,
\begin{equation}\label{eq:varianceerror}
 \left|V_n^2-\sum_k c_{n,k}^\top\Sigma c_{n,k}\right|
 \le C K\max_k |c_{n,k}|^2+
 \sup_{k>K}\|\Sigma_k-\Sigma\|\sum_k|c_{n,k}|^2 .
\end{equation}
For $V=0$, bounded convergence gives $\E V_n^2\to0$, so the sum
tends to zero in $L^2$. For $V>0$ the conditional Lindeberg
condition holds since the increments are uniformly $o(1)$.
Pad the rows with zeros to give them increasing lengths. The
filtration is the same in every row, as required by
Hall and Heyde~\cite[(3.21), Corollary~3.1]{HH}. Their martingale
central limit theorem gives the stated Gaussian limit.

For $A\in\F_m$ of positive probability omit the first $m$ terms,
whose sum is uniformly $o(1)$ for fixed $m$. Under $\Prob(\cdot\mid A)$
the remaining terms are still martingale differences with the same
conditional covariances. The argument therefore applies under this
law. Approximation of events in $\F_\infty$ in probability by
events in $\bigcup_m\F_m$ gives the general assertion by testing
against bounded continuous functions.
In~\eqref{eq:W} take $Z_k=\xi_k$, $\Sigma_k=1-m_k^2$ and
$c_{n,k}=W_{n,k}/t_n$. The omitted term
$W_{n,1}\E X_1/t_n$ tends to zero by~\eqref{eq:cltcrit}.

Linear combinations give conditional finite-dimensional convergence.
Tightness passes to every such conditional law, so the resulting
Gaussian process limits also hold under $H\,\dd\Prob$ for any
$\F_\infty$-measurable $H\ge0$ with $\E H=1$, by simple function
approximation in $L^1$. Equivalently, convergence is joint with
any fixed $\F_\infty$-measurable random variable, independent of
the Gaussian process in the limit.

The conditional versions of~\eqref{eq:diff} and~\eqref{eq:crit}
give recurrence in Remark~\ref{rem:amplitudes}. Both normalizations
diverge. Write $t_n$ for either normalization and let $A$ be the
event that $S_n$ is eventually bounded above. If $\Prob(A)>0$ then
$\Prob(S_n/t_n>1\mid A)\to0$ by bounded convergence, whereas the
conditional Gaussian limit gives a strictly positive limit.
The same argument rules out an eventual lower bound.
Unit steps then force infinitely many visits to each integer.

Finally, $\E S_n=W_{n,1}\E X_1$ and
$S_n-\E S_n=\sum_{k\le n}W_{n,k}\xi_k$. By~\eqref{eq:innovationmoment},
for $b_n>0$ and $t\in\R$,
\begin{equation}\label{eq:exponentialbound}
 \E\exp\{t(S_n/b_n-\E S_n/b_n)\}
 \le\exp\!\left(\frac{t^2}{2b_n^2}\sum_{k\le n}W_{n,k}^2\right).
\end{equation}
If $b_n^{-2}\sum_{k\le n}W_{n,k}^2$ is bounded, then
$|\E S_n|/b_n$ is bounded too. Hence $\sup_n\E e^{K|S_n/b_n|}<\infty$ for every $K>0$.
Thus weak convergence entails convergence of all absolute moments
and locally uniform convergence of the moment generating functions.
Indeed the bound at $2K$ gives uniform integrability and bounds
their derivatives on $[-K,K]$.

To pass from finite-dimensional limits to process convergence, we
use a common interpolation estimate here and in
Sections~\ref{sec:functional} and~\ref{sec:fixedproof}.

\begin{lemma}\label{lem:energy}
Let $0=u_0<\cdots<u_N=L$ and let $c_0=0,c_1,\ldots,c_N$ be
finitely supported deterministic vectors satisfying
$\|c_j-c_i\|_2^2\le K(u_j-u_i)$ for $i<j$.
Interpolate $Y(u_j)=\sum_k c_{j,k}D_k$ linearly.
For $1\le p<\infty$ and $0<\alpha<1/2$,
\begin{align}
 \left\|\sup_{u\le L}|Y(u)|\right\|_p
    &\le C_p\sqrt{KL},\label{eq:energymax}\\
 \left\|\sup_{0\le s<t\le1}
       \frac{|Y(Lt)-Y(Ls)|}{(t-s)^\alpha}\right\|_p
    &\le C_{p,\alpha}\sqrt{KL}.\label{eq:energymodulus}
\end{align}
For arrays with bounded $K,L$, observation at deterministic
nondecreasing right-continuous times in the respective intervals
gives tightness in $D$ with continuous subsequential limits whenever
these time changes converge pointwise to a continuous function on a
compact interval.
\end{lemma}
\begin{proof}
The interpolated vectors $c(u)$ obey the same squared increment bound.
Indeed, round $u$ to an endpoint of its segment with mean $u$,
using the same uniform random variable for every $u$.
The rounded times $U(u)$ are nondecreasing, so Jensen's inequality
gives $\|c(v)-c(u)\|_2^2\le K\E[U(v)-U(u)]=K(v-u)$ for $u<v$.
By~\eqref{eq:innovationmoment},
\begin{equation}\label{eq:energyincrements}
 \|Y(v)-Y(u)\|_p\le C_p\sqrt{K(v-u)} .
\end{equation}
Apply the quantitative Kolmogorov--Chentsov theorem
\cite[Theorem~1.1]{KU} to $Y(L\,\cdot)$ with moment order $p'>p$
such that $\alpha<1/2-1/p'$. Continuity extends the resulting bound
from rational times to~\eqref{eq:energymodulus}. Taking $s=0$ and
$\alpha=1/4$ gives~\eqref{eq:energymax}. Constant extension to a
common bounded interval preserves~\eqref{eq:energyincrements}, giving
tightness there in the uniform topology. The time changes converge
uniformly by monotonicity and continuity of their limit.
\end{proof}

For nonnegative coordinatewise increasing vectors one may take
$u_j=\|c_j\|_2^2$ and $K=1$, omitting repeated nodes. This also
works for successive truncations of a fixed signed row, since then
$\|c_j-c_i\|_2^2=u_j-u_i$ by orthogonality of disjoint increments.

\subsubsection*{The sampling operator}

We first compare one sampling matrix with its limiting integral
operator. Work on $\mathcal H=L^2([1,\infty),\dd t)$ over the complex
numbers, extending its functions by zero on $(0,1)$. Write $\|T\|$
for the operator norm and $T^*$ for the adjoint. Embed a sequence
$(u_j)\in\ell^2$ as the function equal to $u_j$ on $[j,j+1)$.
For a nonnegative array $P$ and its limiting density $f$, define
\[
 (\mathcal P u)(t)=\sum_{k<j}P_{jk}\int_k^{k+1}u(s)\dd s
 \quad(j\le t<j+1),\qquad
 (\mathcal A_f u)(t)=\int_0^1 f(x)u(tx)\dd x .
\]
The formulas hold almost everywhere and use only arguments
strictly smaller than $t$. In particular $\mathcal P$ vanishes
on the first cell.

\begin{lemma}\label{lem:compact}
Under \ref{hyp:int}--\ref{hyp:avg}, allowing uniformly bounded
row masses, we have
\begin{equation}\label{eq:autoM}
 \int_0^1 x^{1/r_0-1} f(x)\dd x\le\|P^\top\|_{\ell^{r_0}\to\ell^{r_0}}.
\end{equation}
The operators $\mathcal A_f$ and $\mathcal P$ are bounded on
$\mathcal H$ and their difference is compact.
\end{lemma}
\begin{proof}
Set $v=r_0/(r_0-1)$. Write $C$ for the norm in~\eqref{eq:autoM}.
By duality $P$ has norm $C$ on $\ell^v$. Let
$\psi_M(x)=\min(M,x^{-1/v})$, extended continuously at zero, and
$L_j=\sum_{k<j}P_{jk}\psi_M(k/j)$. Testing $P$ on
$z_k=k^{-1/v}\one_{\{k\le N\}}$ gives
\[
 \sum_{j=2}^N\frac{L_j^v}{j}\le\|Pz\|_v^v
 \le C^v\sum_{k=1}^N\frac1k .
\]
For fixed $M$, uniform continuity of $\psi_M$, the bound
$|x-k/j|\le1/j$ on $I_{j-1,k}$ and~\ref{hyp:avg} yield
\[
 \frac1N\sum_{j=2}^N\left|L_j-\int_0^1\psi_M f\right|\longrightarrow0 .
\]
As the terms are bounded, $L_j^v$ has Ces\`aro mean
$(\int_0^1\psi_M f)^v$. Partial summation gives the same
logarithmic mean, so $\int_0^1\psi_M f\le C$.
Monotone convergence proves~\eqref{eq:autoM}.

Minkowski's inequality gives
$\|\mathcal A_f\|\le\int_0^1 x^{-1/2}f(x)\dd x<\infty$ and
$\|\mathcal A_f-\mathcal A_{f\wedge M}\|\to0$.
Replacing $f_n$ by $f_n\wedge M$ removes the matrix
$R_M$ with entries $(P_{n+1,k}-M/n)_+$ for $k\le n$ and zero
elsewhere. Its row sums satisfy
\[
 \sup_n\int_0^1(f_n-M)_+\dd x
 \le M^{1-p_0}\sup_n\|f_n\|_{p_0}^{p_0}\to0 .
\]
Thus $R_M^\top$ tends to zero in operator norm on $\ell^1$.
It is uniformly bounded on $\ell^{r_0}$ since $0\le R_M\le P$
entrywise. By Riesz--Thorin interpolation~\cite[Theorem~6.27]{Folland},
$\|R_M\|_{\ell^2\to\ell^2}=\|R_M^\top\|_{\ell^2\to\ell^2}\to0$.
Cell averaging is contractive, so the same holds for the embedded
operators.

Truncation preserves~\ref{hyp:avg}, so it suffices to treat
$f_n,f\le M$. In the formula for $\mathcal A_f$, replacing $f$ by
\[
 \phi_t(x)=\frac{t}{j-1} f_{j-1}\!\left(\frac{tx-1}{j-1}\right)
 \quad(j\le t<j+1,\ j\ge2)
\]
and taking $\phi_t=0$ on the first cell gives $\mathcal P$, since
$t^{-1}\phi_t(s/t)=P_{jk}$ for $k<s<k+1$ and $k<j$.
On the dyadic intervals $I_i=[2^i,2^{i+1})$, $i\ge0$,
the mean error satisfies
\[
 e_i=2^{-i}\int_{I_i}\|\phi_t-f\|_1\dd t\longrightarrow0.
\]
In fact, replacing $f_{j-1}$ by $f$ in $\phi_t$ costs
$\|f_{j-1}-f\|_1$ in $L^1(\R)$, with vanishing block average by~\ref{hyp:avg}.
The remaining error tends to zero by continuity of translation and
dilation in $L^1(\R)$.

Let $K=\mathcal P-\mathcal A_f$ and let $E_i$ multiply by $\one_{I_i}$.
Then $E_iKE_l=0$ for $l>i$. For $l\le i$ the squared Hilbert--Schmidt
norm is
\[
 \int_{I_i}\frac1t\int_{2^l/t}^{2^{l+1}/t}
   |\phi_t(x)-f(x)|^2\dd x\,\dd t
 \le C_M\min\{e_i,2^{l-i}\}.
\]
Indeed $\phi_t$ is bounded by $3M$, so we can use either the
$L^1$ error or the length of the inner interval. For fixed $h\ge0$,
$\sum_{l\ge0}E_{l+h}KE_l$ is an orthogonal direct sum of compact
blocks whose norms tend to zero as $l\to\infty$. It is therefore
compact, with norm at most $C_M2^{-h/2}$. Summing over $h$ gives
$K$ in operator norm.
\end{proof}

\begin{proof}[Proof of Theorem~\ref{th:diff} and Remark~\ref{rem:diff}]
\emph{The spectral condition.}
On $\Rea z\ge1/2$ we have
$|\M_g(z)|\le\int_0^1 x^{-1/2}|g(x)|\dd x$. For $g=af$ this
gives~\eqref{eq:spectral} whenever $|a|\M(1/2)<1$.
For $a<0$ and $f$ nondecreasing, write $\{f>u\}=(b(u),1)$
up to endpoints for $u\ge0$, taking $b(u)=1$ for the empty set.
The layer-cake formula expresses $f$ as a mixture of uniform
densities on the nonempty intervals with weights $(1-b(u))\dd u$.
For $\Rea z>0$, Fubini's theorem applies since $f$ is bounded
near zero, and gives
\[
 z\M(z)=\int_0^\infty(1-b(u)^z)\dd u,\qquad 0^z=0 .
\]
Its real part is nonnegative. Hence $z=a z\M(z)$ is impossible
in this half-plane.

\emph{The limiting operator.}
Let $\mathcal A=\mathcal A_g=\sum_h a^{(h)}\mathcal A_{f^{(h)}}$.
The unitary map $u\mapsto e^{v/2}u(e^v)$ onto $L^2(0,\infty)$
turns $\mathcal A$ into convolution on the half-line with
\[
 k(v)=e^{-v/2}g(e^{-v}),\qquad
 \widehat k(z)=\M_g(z+1/2)\quad(\Rea z\ge0).
\]
Indeed, $k\in L^1$ by~\eqref{eq:autoM}. Let $\ell$ solve $\ell=k+k*\ell$ in
$L^1_{\mathrm{loc}}$, so $-\ell$ is the resolvent of $-k$
in the convention of
Gripenberg, Londen and Staffans~\cite[Chap.~2, Theorems~3.1 and 3.5]{GLS}.
With $\omega(v)=e^{-v/2}$, equation~\eqref{eq:R} becomes
$\omega R=\omega+k*(\omega R)$. Their variation of constants
formula gives the unique locally bounded solution
\[
 \omega R=\omega+\ell*\omega,\qquad R(v)=1+\int_0^v e^{u/2}\ell(u)\dd u .
\]
In particular $R$ is continuous. Under~\eqref{eq:spectral},
$1-\widehat k(z)$ has no zero on $\Rea z\ge0$. The half-line
Paley--Wiener theorem~\cite[Chap.~2, Theorem~4.1]{GLS} gives
$\ell\in L^1$. Thus $T_{\mathcal A}=(I-\mathcal A)^{-1}$
acts in logarithmic coordinates as $u\mapsto u+\ell*u$.
Young's inequality gives boundedness on $L^2$ and
$\sigma^2=\|\omega R\|_2^2<\infty$. Since $R(0)=1$, $\sigma^2>0$.

\emph{Averaging the coefficients.}
For each $h=1,\ldots,J$ let
$\mathcal P_h,\mathcal A_h$ be the operators of
Lemma~\ref{lem:compact} for $P^{(h)}, f^{(h)}$, respectively.
Separate the Ces\`aro means of the coefficients from their
fluctuations by writing
\[
 \mathcal Q=\sum_h a^{(h)}\mathcal P_h,\qquad
 \mathcal D=\sum_h M_h\mathcal P_h,\qquad
 \mathcal C=\mathcal Q+\mathcal D,
\]
where $M_h$ multiplies by $a_j^{(h)}-a^{(h)}$ on $[j,j+1)$, $j\ge2$,
and by zero on the first cell. Thus $\mathcal C$ represents
$\mathbf C$. By Lemma~\ref{lem:compact}, $\mathcal Q-\mathcal A$
is compact.

For $0\le t\le1$ let $m=\lfloor nt\rfloor$ and
$\psi_{n,t}=n^{-1/2}\one_{[1,m+1)}$. For any $t_n\in[0,1]$,
$\psi_{n,t_n}\rightharpoonup0$ in $\mathcal H$ by testing against
compactly supported functions and using $\|\psi_{n,t_n}\|_2\le1$.
The centered term $\mathcal D$ need not be compact. For example,
with uniform sampling and multipliers $(-1)^j$, the first $n$
nonzero output cells of $\mathcal D\psi_{n,1}$ all have modulus
$n^{-1/2}$. We will cancel the term linear in $\mathcal D$ by
multiplying $I-\mathcal C$ on the right by $I+\mathcal D$.
For this we show that
\[
 \mathcal P_i M_j\mathcal P_l\ \text{is compact},\qquad
 \sup_{0\le t\le1}\|\mathcal P_i^*M_j\psi_{n,t}\|_{\mathcal H}\to0
 \quad(1\le i,j,l\le J).
\]
By Lemma~\ref{lem:compact} we may replace $\mathcal P_i,\mathcal P_l$
by $\mathcal A_i,\mathcal A_l$. For the second assertion use the
compactness of the adjoint difference and $M_j\psi_{n,t_n}
\rightharpoonup0$. Minkowski's inequality turns approximation of the
densities in $L^1((0,1),x^{-1/2}\dd x)$ into operator norm
approximation. By linearity in each density it therefore suffices
to use interval indicators supported in $[\epsilon,1]$, $0<\epsilon<1$.

For the multiplier $\varphi$ of $M_j$, \eqref{eq:signedrows} gives
$\int_1^x\varphi(u)\dd u=o(x)$. Integration by parts yields
\[
 \eta(y):=\sup_{I\subset[y,y/\epsilon]}
   \left|\int_I \varphi(u)\frac{\dd u}{u}\right|\to0\qquad(y\to\infty),
\]
where the supremum is over intervals. The kernel of
$\mathcal A_i M_j\mathcal A_l$ at $(x,s)$ is
\[
 \frac1x\int_s^x f^{(i)}(u/x)\varphi(u)f^{(l)}(s/u)\frac{\dd u}{u}
 \quad(s\le x).
\]
The two indicators restrict $u$ to a single interval in
$[\epsilon x,x]$. Thus for $x\ge1/\epsilon$ the absolute kernel is bounded by
$x^{-1}\eta(\epsilon x)\one_{\{\epsilon^2x\le s\le x\}}$.
The dilation bound in the proof of Lemma~\ref{lem:compact},
applied to $\one_{[\epsilon^2,1]}$, bounds the norm on $x\ge L$
by $2\sup_{y\ge\epsilon L}\eta(y)\to0$. The rest is Hilbert--Schmidt. Similarly,
\[
 |(\mathcal A_i^*M_j\psi_{n,t})(s)|
 \le n^{-1/2}\eta(s)\one_{\{1\le s\le n+1\}},
\]
whose squared norm is at most $n^{-1}\int_1^{n+1}\eta(s)^2\dd s\to0$.
This proves the claim.

Consequently $\mathcal C\mathcal D$ is compact, as it is a finite
sum of such products preceded by bounded multipliers. Thus
\[
 (I-\mathcal C)(I+\mathcal D)
 =I-\mathcal A-(\mathcal Q-\mathcal A)-\mathcal C\mathcal D
\]
is a compact perturbation of $I-\mathcal A$. Both factors on the
left are injective by induction on the cells. Multiplying on the
left by $T_{\mathcal A}$ and applying the Fredholm
alternative~\cite[Theorem~4.25(a)]{RudinFA} shows that the product
is onto.
Hence $T_{\mathcal C}=(I-\mathcal C)^{-1}$ exists and is bounded.
Multiplication gives
\[
 T_{\mathcal C}-(I+\mathcal D)T_{\mathcal A}
 =T_{\mathcal C}(\mathcal Q-\mathcal A+\mathcal C\mathcal D)T_{\mathcal A},
\]
a compact operator. Its adjoint sends every $\psi_{n,t_n}$ to zero
in norm. Since also $\sup_t\|\mathcal D^*\psi_{n,t}\|_{\mathcal H}\to0$,
we obtain
\begin{equation}\label{eq:inverseclose}
 \sup_{0\le t\le1}
 \|(T_{\mathcal C}^*-T_{\mathcal A}^*)\psi_{n,t}\|_{\mathcal H}
 \longrightarrow0 .
\end{equation}

\emph{Strong law.}
On cell-constant functions $T_{\mathcal C}$ represents
$T=(I-\mathbf C)^{-1}$ on $\ell^2$, and on their orthogonal complement
it is the identity. Triangularity gives $m_j=\sum_{k<j}(\mathbf C_{j,\cdot}T)_kD_k$
by finite substitution. The cell estimate in the proof of
Theorem~\ref{th:slln} gives
\[
 \|\mathbf C_{j,\cdot}T\|_2^2\le\|T\|^2\sum_{k<j}\mathbf C_{jk}^2
 \le\|T\|^2\max_{k<j}|\mathbf C_{jk}|=O(j^{1/p_0-1}).
\]
Applying the concentration estimate in that proof to $b_j=\mathbf C_{j,\cdot}T$
gives $m_j\to0$ almost surely for the full range of row sums
in~\eqref{eq:linear}. The same averaging argument gives the conclusion for $S_n$.

\emph{Convergence of the coefficients.}
For $t\ge0$ let $K_t(x)=R(\log(t/x))$ on $0<x\le t$ and zero
elsewhere. By~\eqref{eq:W}, $T_{\mathcal C}^*\psi_{n,t}$ equals
$W_{m,j}/\sqrt n$ on $[j,j+1)$. Its continuous counterpart satisfies
\[
 (T_{\mathcal A}^*\psi_{n,t})(s)=n^{-1/2}K_{m+1}(s)
 \qquad\text{for a.e. }s\ge1 .
\]
Indeed $\mathcal A^*u(s)=\int_s^\infty g(s/x)u(x)\dd x/x$, so
\eqref{eq:R} gives $(I-\mathcal A^*)K_{m+1}=\one_{[1,m+1)}$
on $[1,\infty)$ up to a null set.

By substitution $\|K_t\|_2^2=t\sigma^2$.
Continuity of dilations gives continuity of $t\mapsto K_t$ in
$L^2(0,\infty)$ for $t>0$, and the norm formula gives it at zero.
By compactness of $\{K_t:0\le t\le2\}$ in $L^2$, integrals of
$K_t^2$ over sets of vanishing measure tend to zero uniformly in
this range, as one sees by taking a finite net.

Apply the isometry $U_nh(x)=\sqrt n\,h(nx)\one_{\{x\ge1/n\}}$ from
$\mathcal H$ to $L^2(0,\infty)$. The two rescaled functions are
\[
 U_nT_{\mathcal C}^*\psi_{n,t}
 =\sum_{j=1}^m W_{m,j}\one_{[j/n,(j+1)/n)}=:K_{n,t},
 \qquad U_nT_{\mathcal A}^*\psi_{n,t}
 =K_{(m+1)/n}\one_{[1/n,\infty)}
 \quad\text{a.e.}
\]
As $|(m+1)/n-t|\le1/n$, uniform continuity and the bound on
integrals over small sets turn~\eqref{eq:inverseclose} into
\begin{equation}\label{eq:uniformkernel}
 \sup_{0\le t\le1}\|K_{n,t}-K_t\|_2\longrightarrow0.
\end{equation}

\emph{Process convergence.}
We establish the maximal coefficient, conditional covariance and
increment estimates of Nakano~\cite[Theorem~3.4]{Nakano} with
$r_n=\sqrt n$ and $\beta=1$. We give the argument for our arrays,
which allow coefficients of both signs in the same row. The $L^2$ norm of $K_{n,t}$ on the $j$th cell is
$|W_{m,j}|/\sqrt n$. By~\eqref{eq:uniformkernel} and the same
small-set bound for $K_t^2$,
$\max_{j\le m\le n}|W_{m,j}|/\sqrt n\to0$. Taking inner products gives
\begin{equation}\label{eq:diffcov}
 \frac1n\sum_{j\le n}W_{\lfloor ns\rfloor,j}W_{\lfloor nt\rfloor,j}
 \longrightarrow\langle K_s,K_t\rangle=\Gamma(s,t)
 \qquad(0\le s,t\le1).
\end{equation}
Inserting the factors $1-m_j^2$ in the sum preserves this limit
almost surely by~\eqref{eq:varianceerror} and polarization. Finally,
\begin{equation}\label{eq:diffincrements}
 \|K_{n,t}-K_{n,s}\|_2^2
 \le\|T_{\mathcal C}^*\|^2\|\psi_{n,t}-\psi_{n,s}\|_{\mathcal H}^2
 \le C\,\frac{|\lfloor nt\rfloor-\lfloor ns\rfloor|}{n}.
\end{equation}
In particular $\|K_t-K_s\|_2^2\le C|t-s|$, so the Gaussian
process in~\eqref{eq:volterra} has a continuous version by
Kolmogorov's criterion. For the signed rows, the martingale criterion following
\eqref{eq:cltcrit} gives the finite-dimensional limits by
\eqref{eq:diffcov} and the maximal coefficient bound. The vectors
$(W_{m,j}/\sqrt n)_{j\ge1}$ at nodes $m/n$ satisfy the hypotheses
of Lemma~\ref{lem:energy} by~\eqref{eq:diffincrements}. Observing
the interpolation at $\lfloor nt\rfloor/n$ gives tightness in
$D([0,1])$ with continuous limits. This proves the process limit
on $[0,1]$ and gives~\eqref{eq:diff} at $t=1$.
At $s=t=1$, \eqref{eq:diffcov} supplies the bound needed
in~\eqref{eq:exponentialbound} for the diffusive moment assertions
in Remark~\ref{rem:amplitudes}.
For a positive integer $L$, use the subsequence $Ln$ and rescale
time by $t/L$. Brownian scaling identifies $\sqrt L\,G_{t/L}$
on $[0,L]$ with $G_t$ in law. Restriction to arbitrary finite
intervals proves~\eqref{eq:functionaldiff}.

\emph{Necessity of the spectral condition.}
We now assume only~\eqref{eq:linear}--\eqref{eq:signedrows},
\ref{hyp:int}--\ref{hyp:avg} and tightness of the laws of
$S_n/\sqrt n$. We first show that the rows
$w_n=(W_{n,j}/\sqrt n)_{j\ge1}$ are bounded in $\ell^2$.
We allow individual innovations to have zero variance.

Tightness and $|S_n|\le n$ give $S_n/n\to0$ in $L^2$.
Write $X^{(n)}(x)=X_{\lceil nx\rceil}$ for $0<x\le1$. For every
$h$, $\int_0^1 f^{(h)}(x)X^{(n)}(x)\dd x\to0$ in $L^2$.
Indeed, for an interval the integral of $X^{(n)}$ is a difference
of partial sums divided by $n$, up to an error of at most $2/n$.
The assertion follows by $L^1$ approximation. Replacing $f^{(h)}$
by $f_n^{(h)}$ costs at most $\|f_n^{(h)}-f^{(h)}\|_1$.
By~\ref{hyp:avg}, \eqref{eq:signedrows} and $|m_j|\le1$, we obtain
$n^{-1}\sum_{j\le n}\E m_j^2\to0$. Thus
$B=\{j:\E m_j^2>1/2\}$ has density zero.

Let $E_N$ project onto the coordinates in $B\cap(N,\infty)$.
By H\"older's inequality and the first bound in~\ref{hyp:int},
\[
 \|\mathbf C E_N\|_{\ell^\infty\to\ell^\infty}
 \le C\sup_{j>N}
 \left(\frac{\#(B\cap[1,j-1])}{j-1}\right)^{1-1/p_0}
 \longrightarrow0 .
\]
The second bound in~\ref{hyp:int} gives a uniform bound on
$\ell^{r_0/(r_0-1)}$ by duality. By interpolation fix $N\ge1$
such that $\|\mathbf C E_N\|_{\ell^2\to\ell^2}\le1/4$.
Write $u_n$ for $w_n$ with its first $N$ entries set to zero.
By~\eqref{eq:W} and triangularity,
\[
 \|E_Nu_n\|_2\le1+\|E_N\mathbf C^\top u_n\|_2
              \le1+\tfrac14\|u_n\|_2,\qquad
 \|w_n\|_2\le C_N(1+\|u_n\|_2).
\]
For the last bound, solve the first $N$ equations using the fixed
inverse of $I-(\mathbf C^{[N]})^\top$ and boundedness of
$\mathbf C$ on $\ell^2$.

If $\|w_n\|_2\to\infty$ along a subsequence, then $\|u_n\|_2\to\infty$
and eventually $\|E_Nu_n\|_2\le\|u_n\|_2/2$ there. Orthogonality
in~\eqref{eq:W} and~\eqref{eq:innovationmoment} give, for
$Y_n=S_n/\sqrt n$,
\[
 \E Y_n^2\ge\tfrac12\|(I-E_N)u_n\|_2^2
          \ge\tfrac38\|u_n\|_2^2,\qquad
 \|Y_n\|_4\le C\|w_n\|_2\le C'_N\|u_n\|_2 .
\]
The Paley--Zygmund inequality for $Y_n^2$ contradicts tightness.
Hence $M:=\sup_n\|w_n\|_2<\infty$.

Identify $w_n$ with its cell function in $\mathcal H$ and write
$\psi_n=\psi_{n,1}$. By~\eqref{eq:W},
$(I-\mathcal C^*)w_n=\psi_n$. The coefficient averaging argument
above is independent of~\eqref{eq:spectral}. In particular,
$K=\mathcal Q-\mathcal A+\mathcal C\mathcal D$ is compact and
$\|\mathcal D^*\psi_n\|_2\to0$. Applying $I+\mathcal D^*$ gives
\[
 (I-\mathcal A^*-K^*)w_n=\psi_n+\mathcal D^*\psi_n .
\]
For fixed $z$ with $s=\Rea z>1/2$, take
$v_n(t)=\psi_n(t)(t/n)^{z-1}$. With
$\langle u,v\rangle=\int_1^\infty u(t)\overline{v(t)}\dd t$,
the preceding identity gives
\[
 \langle (I-\mathcal A-K)v_n,w_n\rangle
   =\langle v_n,\psi_n+\mathcal D^*\psi_n\rangle .
\]
By direct integration,
$\|v_n\|_2\to(2s-1)^{-1/2}$ and $\int\psi_n v_n\to1/z$.
Also $v_n\rightharpoonup0$ since its norm on every bounded
interval tends to zero, so $\|Kv_n\|_2\to0$. On $[1,n+1)$,
\[
 (\mathcal A v_n)(t)-\M_g(z)v_n(t)
 =-v_n(t)\int_0^{1/t}g(x)x^{z-1}\dd x .
\]
The integral tends to zero as $t\to\infty$ by~\eqref{eq:autoM}.
Splitting at a fixed large $t$ shows that the error tends to zero
in $L^2([1,n+1))$. Only this interval contributes to the pairing
with $w_n$. Thus
$(1-\M_g(z))\langle v_n,w_n\rangle=1/z+o(1)$.
Cauchy--Schwarz followed by $n\to\infty$ gives
\[
 \frac1{|z|}\le M\,\frac{|1-\M_g(z)|}{\sqrt{2\Rea z-1}} .
\]
This excludes zeros in the open half-plane. At a zero $z_0$ on its
boundary, analyticity would give $1-\M_g(z_0+u)=O(u)$ as
$u\downarrow0$. The right side would tend to zero and the left
side to $1/|z_0|$, a contradiction.
\end{proof}

\emph{Centered recursions.}
Let $\mathbf C$ satisfy the assumptions of Theorem~\ref{th:diff}
and~\eqref{eq:spectral}. For $Y=D+\mathbf C Y$, suppose the inputs $D_k$ are uniformly bounded and, after a fixed
prefix, are martingale differences with
$\E(D_k^2\mid\F_{k-1})\to s^2$ almost surely for a constant $s\ge0$.
Then~\eqref{eq:functionaldiff} holds for the partial sums of $Y$
with limit $sG$. The estimates~\eqref{eq:uniformkernel}--\eqref{eq:diffincrements}
depend only on $\mathbf C$. The criterion following~\eqref{eq:cltcrit}
gives the factor $s$, and Lemma~\ref{lem:energy} still applies by
Hoeffding's bound. For signs with $m_j=d_j+\sum_{k<j}\mathbf C_{jk}X_k$
and deterministic $d_j$, centering gives $Y_j=X_j-\E X_j$ and
$D_j=\xi_j$. The row bound in the strong law above gives
$m_j-\E X_j=(\mathbf C_{j,\cdot}T)\xi\to0$ almost surely. Hence it
suffices that $1-(\E X_j)^2\to s^2$.

\subsection{Growth of the mean response}\label{sec:growth}

Assume the hypotheses of Theorem~\ref{th:main} throughout
Sections~\ref{sec:growth}--\ref{sec:functional}. In particular,
$d<\rho<1$. To identify the growth of $B_n$, we first bound
$B_i/B_n$ and then pass to the limit in the recursion~\eqref{eq:y}.
We use the uniform convergence theorem, Potter bounds and Karamata's
theorem, with sequences embedded as step functions
\cite[Theorems~1.5.2, 1.5.6, 1.5.11 and~1.9.5]{BGT}.

\emph{Row estimates.}
Write $r'=r/(r-1)$, $p_0'=p_0/(p_0-1)$ and $x_0=c_0/2$.
Split $P=P^0+P^1$ with $P^0_{jk}=P_{jk}\ind{k\le x_0 j}$.
On this part of row $j$ the entire cell lies in $(0,c_0]$ since
$k/(j-1)\le c_0$. By \ref{hyp:int}, \ref{hyp:early} and
\eqref{eq:positive},
\begin{equation}\label{eq:splitrowbounds}
 \|P^0_{j,\cdot}\|_r\le C j^{d-1},\qquad
 \|P_{j,\cdot}\|_{p_0}\le Cj^{1/p_0-1}.
\end{equation}
For $s>d$ we have $(s-1)r'>-1$. H\"older's inequality on
$k\le x_0 j$ and the row mass bound in~\eqref{eq:positive} yield
\begin{equation}\label{eq:small}
 \sum_{k\le jx}P_{jk}(k/j)^{s-1}\le C_s x^{s-d}\qquad(0<x\le1).
\end{equation}
These bounds hold for each component. A slight decrease of $s$
absorbs any fixed power of $|\log(k/j)|$ in the summand.

\emph{Row averages.}
For a bounded sequence $(t_k)$ of Ces\`aro mean $\bar t$, the functions
$t_{\lceil nx\rceil}$ converge weakly-* to $\bar t$ on every bounded
interval in $(0,\infty)$. Subtraction of partial sums proves this for
interval indicators, then density gives the result for $L^1$ tests.
The convergence is uniform on compact families of tests by a finite
covering argument. We claim that, for $s>d$,
\begin{equation}\label{eq:meanrow}
 \frac1m\sum_{m\le j<2m}
 \left|\sum_{k<j}P_{jk}(k/j)^{s-1}t_k
       -\bar t\sum_h w_{jh}\M_h(s)\right|\longrightarrow0 .
\end{equation}
The same conclusion holds with a factor $H(k/j)$ in the sum over
$k$ and $H(x)$ in the integral defining $\M_h(s)$, uniformly over
any uniformly bounded family of functions $H$ on $(0,1]$ that is
equicontinuous on each $[\epsilon,1]$. Indeed, the supremum of
the absolute error in row $j$ over the family is at most
\[
 C_\epsilon\varepsilon_j^{\rm hist}+C\epsilon^{s-d}+o_j(1),\qquad
 \varepsilon_j^{\rm hist}=\sum_h\|f^{(h)}_{j-1}-f^{(h)}\|_1 .
\]
Express the sum as a histogram integral. For fixed
$0<\epsilon<c_0/2$ restrict both integrals to $[\epsilon,1]$.
For large $j$ the discarded parts are $O(\epsilon^{s-d})$
by~\eqref{eq:small} and the $L^r$ bound at zero, since cells
meeting $(0,\epsilon)$ have $k/j\le2\epsilon$. On $[\epsilon,1]$,
$|k/j-x|\le1/j$ for $x\in I_{j-1,k}$, so replacing $k/j$ by $x$
in the test costs $o_j(1)$ for fixed $\epsilon$. Replace the
histograms by their limits at cost $C_\epsilon\varepsilon_j^{\rm hist}$. The tests
against $t_{\lceil(j-1)x\rceil}$ on $[\epsilon,1]$ now form a relatively
compact family in $L^1$ by Arzel\`a--Ascoli and integrability of
$f^{(h)}$. Averaging and letting $\epsilon\downarrow0$
gives~\eqref{eq:meanrow} by~\ref{hyp:avg}. In particular,
$|b_j^\circ-1|$ has vanishing block averages by~\eqref{eq:rowM}
and~\eqref{eq:meanrow} with $t_k=\gamma_k$ and $s=\rho$.

For a bounded sequence $u_k\ge0$ with vanishing block averages
we have the stronger conclusion
\begin{equation}\label{eq:avgselect}
 \sum_{k<j}P_{jk}(k/j)^{s-1}u_k\longrightarrow0
 \qquad(s>d).
\end{equation}
Indeed, the part with $k\le j\epsilon$ is $O(\epsilon^{s-d})$
by~\eqref{eq:small}. On the remaining indices the bound from
\eqref{eq:splitrowbounds} is
$C_\epsilon(j^{-1}\sum_{k<j}u_k^{p_0'})^{1/p_0'}=o(1)$
since $u_k^{p_0'}\le Cu_k$ and vanishing block averages are
equivalent to vanishing Ces\`aro means for nonnegative sequences.

\emph{Column averages.}
The next estimate applies both to the weights $\alpha_j=1/j$
in Lemma~\ref{lem:growth} and to the normalized visit probabilities
in Lemma~\ref{lem:occupation}.
Fix $A>1$ and suppose $\alpha_j=\alpha_j^{(m)}\ge0$ satisfy
\[
 \sum_{m<j\le2Am}\alpha_j\varepsilon_j^{\rm hist}\to0,\qquad
 \sum_{j\ge2}\alpha_j w_{jh}\delta_{\log(j/m)}
 \longrightarrow\lambda w_h\dd t
 \quad\text{vaguely on }\R\quad(1\le h\le J).
\]
Here $\delta_{\log(j/m)}$ denotes a unit mass. Then for $s>d$,
\begin{equation}\label{eq:avcol}
 \frac1m\sum_{m\le k<2m}
 \left|\sum_{k<j\le Ak}\alpha_j j P_{jk}(k/j)^s
       -\lambda\int_{1/A}^1 x^{s-1}f(x)\dd x\right|\to0 .
\end{equation}
The second hypothesis gives $\sum_{m<j\le2Am}\alpha_j=O_A(1)$
since $\inf_{j\ge2}\sum_h w_{jh}>0$. Approximate each $f^{(h)}$
in $L^1$ by a continuous $g_h$ on $[0,1]$. Uniform continuity gives
\[
 \sum_{k<j}\left|P_{jk}-j^{-1}\sum_h w_{jh}g_h(k/j)\right|
 \le C\left(\varepsilon_j^{\rm hist}+\sum_h\|f^{(h)}-g_h\|_1\right)+o_j(1).
\]
Summing first over $k$ and using $j/m\le2A$ bounds the average
error by $C_A\sum_h\|f^{(h)}-g_h\|_1+o(1)$. For the continuous
approximations, along every sequence with $k/m\to u\in[1,2]$
the limiting test for rule $h$ is
$\one_{\{\log u<t\le\log(Au)\}}(ue^{-t})^s g_h(ue^{-t})$.
Its two possible discontinuities have zero limiting mass. Vague convergence and the substitution
$x=u e^{-t}$ therefore give the integral in~\eqref{eq:avcol}
with $f$ replaced by $\sum_h w_hg_h$, uniformly over the block.
Letting the approximation errors tend to zero proves~\eqref{eq:avcol}.

\begin{lemma}\label{lem:growth}
For any $d<b<\rho$ there are constants $C,C_A$ such that
\begin{equation}\label{eq:growthbound}
 \frac{B_i}{B_n}\le C(i/n)^b\quad(1\le i\le n),\qquad
 y_j\le C B_{j-1}/j\quad(j\ge2),\qquad
 B_{\lfloor An\rfloor}\le C_A B_n\quad(A>1).
\end{equation}
\end{lemma}
\begin{proof}
Let $J_n(s)=\sum_{i\le n}i^{-s}y_i$. We first prove that
\begin{equation}\label{eq:prebound}
 y_j\le C j^{d-1}J_{j-1}(d)\qquad(j\ge2).
\end{equation}
Suppose $y_i\le K i^{d-1}J_i(d)$ for $i<j$, as holds for $i=1$
if $K\ge1$. Write $J_*=J_{j-1}(d)$. Since $(d-1)(r'-1)=-d$,
\[
 \sum_{i<j}y_i^{r'}\le (KJ_*)^{r'-1}J_*,\qquad
 \sum_{x_0 j<i<j}y_i^{p_0'}
 \le (CKj^{d-1}J_*)^{p_0'-1}j^dJ_*,
\]
where the second inequality uses $\sum_{i<j}y_i\le j^dJ_*$.
Apply H\"older's inequality to $P^0$ and $P^1$ in~\eqref{eq:y}.
By~\eqref{eq:splitrowbounds},
$y_j\le C(K^{1/r}+K^{1/p_0}) j^{d-1}J_*$. A sufficiently large
$K$ closes the induction.

We next show $J_n(b)\to\infty$. Define $t_1=u_1=1$ and
\[
 t_j=\frac{\sum_h w_{jh}\M_h(b)}{\M(b)},\qquad
 u_j=\frac{1}{\M(b)}\sum_{k<j}P_{jk}(k/j)^{b-1}t_k
 \quad(j\ge2).
\]
Both sequences are bounded above and away from zero. The Ces\`aro
mean of $t_j$ is one. By~\eqref{eq:meanrow}, $|u_j-t_j|$ has
vanishing block averages. Hence~\eqref{eq:avgselect} gives
\[
 \frac a{u_j}\sum_{k<j}P_{jk}(k/j)^{b-1}u_k=a\M(b)+o(1)>1
\]
eventually, since $b<\rho$ and $a\M(\rho)=1$. Thus $j^{b-1}u_j$
is a subsolution of~\eqref{eq:y} beyond a finite prefix. Choosing
$c>0$ small on that prefix yields $y_j\ge c j^{b-1}u_j$ by induction,
which proves the divergence.

To obtain a bound uniform in $i/n$, choose an integer $A>1$ and
$\delta>0$ so that
\[
 \mathcal L=a\int_{1/A}^1 x^{b-1}f(x)\dd x>1+2\delta,\qquad
 L_i=a\sum_{i<j\le Ai}(i/j)^bP_{ji}.
\]
With $\alpha_j=1/j$, the hypotheses of~\eqref{eq:avcol} hold with
$\lambda=1$ by~\ref{hyp:avg} and Ces\`aro averaging for the weights
$w_{jh}$ against compactly supported tests in logarithmic coordinates.
Thus $e_i=|L_i-\mathcal L|$ has vanishing block averages.
Since $b>d$, dyadic summation gives
\[
 \sum_{i\ge k}i^{d-b-1}e_i
 \le C k^{d-b}\sup_{m\ge k}\frac1m\sum_{m\le i<2m}e_i
 =o(k^{d-b}).
\]
Using~\eqref{eq:prebound} with $J_i(d)$ in place of $J_{i-1}(d)$
to include $i=1$, we obtain
\[
 \sum_{i\le n}i^{-b}y_i e_i
 \le C\sum_{k\le n}k^{-d}y_k\sum_{i\ge k}i^{d-b-1}e_i
 =o(J_n(b)).
\]
Indeed, the inner sum divided by $k^{d-b}$ tends to zero and the
weights $k^{-b}y_k/J_n(b)$ give vanishing mass to each fixed
prefix. Summing~\eqref{eq:y} and retaining only the columns
$i\le n$ up to their respective rows $Ai$ gives
\[
 J_{An}(b)\ge\sum_{i\le n}i^{-b}y_i L_i
 =(\mathcal L+o(1))J_n(b)\ge(1+\delta)J_n(b)
\]
for all large $n$. Applying this at $\lfloor n/A\rfloor$ gives
$J_{\lfloor n/A\rfloor}(b)\le J_n(b)/(1+\delta)$. Hence
\[
 B_n\ge(n/A)^b\big[J_n(b)-J_{\lfloor n/A\rfloor}(b)\big]\ge c n^b J_n(b).
\]
Since $B_i\le i^b J_i(b)$, this proves the first bound
in~\eqref{eq:growthbound}. Using
$J_{j-1}(d)\le (j-1)^{b-d}J_{j-1}(b)$ in~\eqref{eq:prebound}
proves the second. Iteration of $B_j/B_{j-1}\le1+C/j$ gives the third.
\end{proof}

We use Deny's representation for positive harmonic measures in
Proposition~\ref{prop:rv} and Lemma~\ref{lem:occupation}.
In the first application no global bound on the harmonic density
is available a priori.

\begin{lemma}\label{lem:fourier}
Let $D$ be an absolutely continuous probability measure on $\R$
such that $D((0,\infty))=1$ or $D((-\infty,0))=1$.
Every nonnegative Radon measure $U$ on $\R$ satisfying $U=U*D$
is a constant multiple of Lebesgue measure.
\end{lemma}
\begin{proof}
The support of $D$ generates $\R$ as a closed subgroup.
By Deny~\cite[Theorem~$3'$ and Section~6, (7)--(8)]{Deny},
$U$ has density $\int_{\R} e^{st}\,\nu(\dd s)$ at $t$, where
$\nu$ is concentrated on the real roots of
$\int_{\R}e^{-sv}\,D(\dd v)=1$.
Since $v$ has a fixed strict sign $D$-almost surely, the only root
is zero.
\end{proof}

Both applications use the probability law
\[
 \mathcal D_\rho(\dd v)=a e^{-\rho v}f(e^{-v})\ind{v>0}\dd v
\]
or its reflection. By~\eqref{eq:mu} and $a\M(\rho)=1$, $\mathcal D_\rho$ has
mean $\mu_\rho$ and exponential moments
$\int e^{sv}\,\mathcal D_\rho(\dd v)=a\M(\rho-s)<\infty$
for $0<s<\rho-d$.
\begin{proposition}\label{prop:rv}
Locally uniformly for $x>0$,
\begin{equation}\label{eq:incrementlimit}
 \frac{n y_{\lceil nx\rceil}}{B_n\gamma_{\lceil nx\rceil}b_{\lceil nx\rceil}^\circ}
       \longrightarrow \rho x^{\rho-1}.
\end{equation}
Consequently $B\in\RV_\rho$ and $(y_j/(\gamma_j b_j^\circ))_{j\ge1}\in\RV_{\rho-1}$.
\end{proposition}
\begin{proof}
\emph{The averaged limit.}
Let $Y_n(x)=n y_{\lceil nx\rceil}/B_n$. By Lemma~\ref{lem:growth}
these functions are uniformly bounded on compact subintervals of
$(0,\infty)$ and satisfy $Y_n(x)\le Cx^{b-1}$ on $(0,1]$ for
$d<b<\rho$. From any subsequence extract a further subsequence
converging weakly-* in $L^\infty$ on every compact subinterval to
a function $Y$. For $j=\lceil nx\rceil\ge2$ write $t=(j-1)/n$ and
$\widehat f_j=\sum_h w_{jh} f_{j-1}^{(h)}$. By~\eqref{eq:y},
\begin{equation}\label{eq:Yrec}
 Y_n(x)=a\int_0^1\widehat f_j(z)Y_n(tz)\dd z.
\end{equation}
We claim that, along this subsequence, locally in $L^1(0,\infty)$,
\begin{equation}\label{eq:oscresponse}
 Y_n(x)-\sum_h w_{\lceil nx\rceil,h}Y^{(h)}(x)\longrightarrow0,
 \qquad Y^{(h)}(x)=a\int_0^1 f^{(h)}(z)Y(xz)\dd z .
\end{equation}
On each compact $x$ interval away from zero the part $z<\epsilon$
in either expression is $O(\epsilon^{b-d})$ by the power bound and
H\"older's inequality. On $z\ge\epsilon$ replacing the component
histograms by their limits costs at most $C_\epsilon\varepsilon_j^{\rm hist}$,
whose integral in $x$ tends to zero. The remaining integrals pair
$Y_n$ with
$t^{-1}f^{(h)}(w/t)\one_{\{\epsilon t\le w\le t\}}$. For $t$ in
a compact subinterval of $(0,\infty)$ these tests form a compact
family in $L^1$ by continuity of dilations. Weak-* convergence
is uniform over this family, and $|t-x|\le1/n$. Removing the
cutoff proves~\eqref{eq:oscresponse} and continuity of each $Y^{(h)}$.

Taking weak limits against continuous functions of compact support
and using Ces\`aro averaging for $w_{jh}$ now gives a continuous
representative
\[
 Y(x)=\sum_h w_hY^{(h)}(x)=a\int_0^1 f(z)Y(xz)\dd z.
\]
The bound at zero and $\int_0^1Y_n(x)\dd x=1$ give
$\int_0^1Y(x)\dd x=1$.

Set $H(t)=e^{(1-\rho)t}Y(e^t)$. With $z=e^{-v}$ the integral
equation becomes $H(t)=\int H(t-v)\,\mathcal D_\rho(\dd v)$.
Thus $H(t)\dd t$ is a nonnegative Radon measure invariant under
convolution with $\mathcal D_\rho$. Lemma~\ref{lem:fourier} and
continuity make $H$ constant. The normalization on $(0,1)$ gives
$Y(x)=\rho x^{\rho-1}$.

Thus every subsequential limit is the same. Integration gives
$B_{\lfloor nx\rfloor}/B_n\to x^\rho$, since the power bound
controls the part near zero and the final partial cell contributes
$O_x(1/n)$.

\emph{Individual increments.}
Since $Y^{(h)}(x)=a\M_h(\rho)Y(x)$, equation~\eqref{eq:oscresponse}
gives, along the full sequence,
\[
 Y_n(x)-\gamma_{\lceil nx\rceil}Y(x)\longrightarrow0
 \qquad\text{locally in }L^1(0,\infty).
\]
For $x_n\to x>0$ set $j=\lceil nx_n\rceil$ and $t=(j-1)/n$.
For $0<\epsilon<1$, the intervals $[\epsilon t,t]$ eventually
lie in $[\epsilon x/2,2x]$. Changing variables and interpolating
the local $L^1$ convergence with the uniform bound there give
\[
 \|Y_n(t\,\cdot)-\gamma_{\lceil(j-1)\,\cdot\rceil}
      Y(t\,\cdot)\|_{L^{p_0'}(\epsilon,1)}\longrightarrow0 .
\]
Pair with $\widehat f_j$ in~\eqref{eq:Yrec}, using its uniform
$L^{p_0}$ bound. The tails are uniformly $O(\epsilon^{b-d})$.
On the cell $I_{j-1,k}$ the multiplier is exactly $\gamma_k$.
Replacing $z^{\rho-1}$ by $(k/j)^{\rho-1}$ there costs
$O_\epsilon(1/j)$ away from zero and the discrete tail is bounded
by~\eqref{eq:small}. We obtain
\[
 Y_n(x_n)=\rho x^{\rho-1}a\sum_{k<j}P_{jk}\gamma_k(k/j)^{\rho-1}+o(1)
         =\rho x^{\rho-1}\gamma_j b_j^\circ+o(1).
\]
The two factors are bounded away from zero. This sequential
criterion gives local uniform convergence in~\eqref{eq:incrementlimit}.
Taking ratios at $\lfloor nx\rfloor/n$ and $1$ proves the last claim.
\end{proof}

\begin{proof}[Regular variation of the increments in Theorem~\ref{th:main}]
Both $b_j^\circ$ and $\gamma_j b_j^\circ$ have Ces\`aro mean one
by~\eqref{eq:meanrow} and boundedness of $\gamma$. If $y/\gamma$
or $y$ is regularly varying, division by $y/(\gamma b^\circ)$
shows that the corresponding factor $b^\circ$ or $\gamma b^\circ$
varies regularly. Its two-sided bounds force index zero.
Karamata's theorem then makes it asymptotic to its Ces\`aro mean.
The converse in each case follows from Proposition~\ref{prop:rv}.

For the intrinsic test~\eqref{eq:intrinsic}, denote its left side
by $l_j$. Both $l_j-\gamma_j$ and $\gamma_j(b_j^\circ-1)$ have
vanishing block means in absolute value by~\eqref{eq:meanrow}.
If either $l_j$ or $\gamma_j b_j^\circ$ tends to one, then
$|\gamma_j-1|$ has vanishing block means. Equation~\eqref{eq:avgselect}
now gives
\[
 |l_j-\gamma_j b_j^\circ|
 \le a\sum_{k<j}P_{jk}(k/j)^{\rho-1}|\gamma_k-1|\longrightarrow0 .
 \qedhere
\]
\end{proof}

\subsection{Renewal estimates for the memory coefficients}\label{sec:renew}

Dividing the mean recursion~\eqref{eq:y} by $y_j$ gives a
decreasing Markov chain. Its visit probabilities determine the
coefficients in~\eqref{eq:W}. Define
\begin{equation}\label{eq:Q}
 Q(j,k)=aP_{jk}y_k/y_j,\qquad k<j,\quad j\ge2.
\end{equation}
Set the other entries to zero. The row masses are one for $j\ge2$.
Let $(J_\ell)_{\ell\ge0}$ have transition matrix $Q$ up to its
first visit to $1$, where it stops. Write $Q(j,A)=\sum_{k\in A}Q(j,k)$
and $G(i,k)=\Prob_i(\text{visit }k)$, counting the initial state $i$.
Each state is visited at most once, so $G=I+GQ$. All products of
these triangular matrices are finite in each entry. For the initial
law $\pi_n(i)=y_i\ind{i\le n}/B_n$, backward substitution
in~\eqref{eq:W} gives
\begin{equation}\label{eq:visits}
 v_{n,k}:=\sum_i\pi_n(i)G(i,k)
 =\pi_n(k)+\sum_{j>k}v_{n,j}Q(j,k)
 =y_k A_{n,k},\qquad A_{n,k}:=\frac{W_{n,k}}{B_n}.
\end{equation}
In particular $A_{n,1}=1$ and $A_{n,k}=0$ for $k>n$.
The following normalization separates the oscillations of $y_k$
from the regularly varying sequence $B_k$. Write
$\widehat\gamma_k=ky_k/(\rho B_k)$. Equations~\eqref{eq:Q}
and~\eqref{eq:visits} give the exact identities
\begin{equation}\label{eq:visitfactor}
 \frac{Q(j,k)}{\widehat\gamma_k}
 =\frac{a}{\widehat\gamma_j}P_{jk}\frac{jB_k}{kB_j}
 \quad(k<j),\qquad
 B_k A_{n,k}=\frac{k v_{n,k}}{\rho\widehat\gamma_k}.
\end{equation}

For uniform recall with time-dependent $a_j$ we have
$Q(j,k)=y_k/B_{j-1}$. Induction on $i$ gives $G(i,k)=y_k/B_k$
for $i>k$, so $B_k A_{n,k}=1$ for $n\ge k$ by~\eqref{eq:visits}.
For general recall we obtain a limit in mean square over blocks
in~\eqref{eq:blockW}.

For $1\le p<\infty$ and an integer $m\ge1$, define
\[
 \|z\|_{p,m}
   =\left(\frac1m\sum_{m\le k<2m}|z_k|^p\right)^{1/p},
\]
extending finite rows by zero. The norm is taken in $k$.
By Proposition~\ref{prop:rv},
$\widehat\gamma_k=\gamma_k b_k^\circ+o(1)$.
Thus $\widehat\gamma_k$ is bounded above and away from zero.
Since $|b_k^\circ-1|$
has vanishing block averages by~\eqref{eq:meanrow},
$\|\widehat\gamma_k-\gamma_k\|_{p,m}\to0$ for each finite $p$.
In particular $\widehat\gamma$ has Ces\`aro mean one.

\emph{Short paths.}
Recall the split in~\eqref{eq:splitrowbounds}. Write $Q=Q_0+L$
with $Q_0(j,k)=aP^0_{jk}y_k/y_j$. On the support of $L$ we
have $x_0 j<k<j$, hence $0\le L\le CP$ by~\eqref{eq:visitfactor}.
Boundedness of the weights and~\ref{hyp:int} give
\[
 \|uL\|_{r_0}\le C\sum_h\||u|P^{(h)}\|_{r_0}\le C'\|u\|_{r_0}.
\]
Right multiplication by $L$ is a contraction on $\ell^1$ by the
row sum bound, hence bounded on $\ell^s$ for $1\le s\le r_0$
by interpolation.

A fixed number of transitions through $L$ suffices to pass from
exponent $1$ to $r$ on a block. Define
\[
 \sigma=\frac{1/p_0-1/r_0}{1-1/r_0},\qquad
 \frac1{s_t}=\frac1{r_0}+\sigma^t\left(1-\frac1{r_0}\right)
 \quad(t\ge0).
\]
As $0<\sigma<1$, $s_t$ increases from $1$ to $r_0>r$.
Choose an integer $h_0$ with $s_{h_0}\ge r$ and let
$D=2x_0^{-h_0}$. Write $\mathcal U=\sum_{t=0}^{h_0-1}L^t$ and
$G^\circ=G-\mathcal U$. Iterating $G=I+GQ_0+GL$ gives
\begin{equation}\label{eq:greensplit}
 G^\circ=G(Q_0\mathcal U+L^{h_0}).
\end{equation}
The matrix $\mathcal U$ acts boundedly on rows in $\ell^s$ for
$1\le s\le r_0$. Since $\mathcal U(i,k)=0$ unless
$x_0^{h_0}i\le k\le i$, we have $G^\circ(i,k)=G(i,k)$ on
$m\le k<2m$ whenever $i\ge Dm$. The same support restriction gives
\begin{equation}\label{eq:shortpaths}
 \|k(u\mathcal U)_k\|_{r,m}
 \le C m^{1-d}\left(\sum_{m\le i<Dm}|u_i|^r\right)^{1/r}
\end{equation}
for any row $u$.

\begin{lemma}\label{lem:blocks}
For any $0<\zeta<\rho-d$, uniformly over $j\ge m\ge1$,
\[
 \|k Q_0(j,k)\|_{r,m}\le C(m/j)^\zeta,\qquad
 Q(j,[1,m])\le C(m/j)^\zeta .
\]
For $j\ge2$, let $\mathcal D_j$ be the law of $\log(j/J_1)$ under
$\Prob_j$. These laws have uniformly bounded exponential moments
of every positive order below $\rho-d$. The expected number of visits
to each unit interval in logarithmic coordinates is bounded uniformly
over the interval and the starting law. More generally, if $\varpi_j$ is
the probability of visiting $j$ under any starting law, then
\begin{equation}\label{eq:weightedvisits}
 \sum_{j\ge M} \varpi_j(m/j)^\zeta
 \le C_\zeta(m/M)^\zeta,\qquad M\ge m\ge1.
\end{equation}
Moreover,
\begin{equation}\label{eq:vr}
 \sup_{i,m}\|kG^\circ(i,k)\|_{r,m}
 +\sup_{n,m}\|k v_{n,k}\|_{r,m}<\infty .
\end{equation}
\end{lemma}
\begin{proof}
\emph{Jumps and visits.}
Take $b=d+\zeta<\rho$. By~\eqref{eq:visitfactor} and
\eqref{eq:growthbound}, $Q(j,k)\le C P_{jk}(k/j)^{b-1}$. Thus
\eqref{eq:splitrowbounds} and~\eqref{eq:small} give
\[
 \|kQ_0(j,k)\|_{r,m}\le C m^{1-d}j^{d-1}(m/j)^{b-1}
 =C(m/j)^\zeta,\qquad Q(j,[1,m])\le C(m/j)^\zeta .
\]
For $0<s<\rho-d$, choosing $\zeta>s$ bounds the jump tail by
$\mathcal D_j([t,\infty))\le C e^{-\zeta t}$ and gives the asserted
exponential moments.

For $0<\tau<\log 2$ there are at most $j\tau$ integers strictly
between $je^{-\tau}$ and $j$. H\"older's inequality and
\eqref{eq:splitrowbounds} give $Q(j,\{k>je^{-\tau}\})\le
C\tau^{1-1/p_0}$. Choose $\tau$ so the bound is less than one.
In each logarithmic interval of length less than $\tau$, the number
of visits before stopping is then bounded by a geometric variable
in stochastic order, since the chain cannot return after leaving.
Subdivision and inclusion of the terminal visit give the unit-interval
bound. Summation over $[e^\ell M,e^{\ell+1}M)$, $\ell\ge0$,
gives~\eqref{eq:weightedvisits}.

\emph{Bounds on blocks.}
We extend the estimate for $Q_0$ to $Q_0\mathcal U$ and
$L^{h_0}$ in~\eqref{eq:greensplit}.
For $Q_0\mathcal U$ apply~\eqref{eq:shortpaths} to $u=Q_0(j,\cdot)$
and partition $[m,Dm)$ into a fixed number of doubling blocks.
Each block starting at $l\le j$ contributes at most
$C(m/l)^{1-d}(l/j)^\zeta\le C(m/j)^\zeta$, since $\zeta<1-d$.

For $L^{h_0}$ restrict $L$ to the square submatrix $R$ on
$[x_0^{h_0}j,j]$. Every path of length $h_0$ through $L$ from
$j$ stays there. By~\eqref{eq:splitrowbounds} each row of $R$
has $\ell^{p_0}$ norm at most $Cj^{1/p_0-1}$. Hence
\[
 \|uR\|_{p_0}\le Cj^{1/p_0-1}\|u\|_1,\qquad
 \|uR\|_{r_0}\le C\|u\|_{r_0}.
\]
Riesz--Thorin interpolation~\cite[Theorem~6.27]{Folland} with weight $\sigma^t$ on the first
estimate gives
\[
 \|uR\|_{s_{t+1}}\le Cj^{1/s_{t+1}-1/s_t}\|u\|_{s_t}.
\]
Starting with unit mass at $j$ and iterating for $0\le t<h_0$ yields
$\|L^{h_0}(j,\cdot)\|_{s_{h_0}}\le Cj^{1/s_{h_0}-1}$.
Since $s_{h_0}\ge r$ and the row has at most $j$ entries, its
$\ell^r$ norm is at most $Cj^{d-1}$. Hence
$\|kL^{h_0}(j,k)\|_{r,m}\le C(m/j)^{1-d}\le C(m/j)^\zeta$.
By~\eqref{eq:greensplit}, Minkowski's inequality and~\eqref{eq:weightedvisits},
\[
 \|kG^\circ(i,k)\|_{r,m}
 \le C\sum_{j\ge m}G(i,j)(m/j)^\zeta\le C'.
\]
For any $d<b<\rho$ we have $\pi_n(i)\le C i^{-1}(i/n)^b$
for $i\le n$ by~\eqref{eq:growthbound}. Thus~\eqref{eq:shortpaths}
gives
\begin{equation}\label{eq:shortinitial}
 \|k(\pi_n\mathcal U)_k\|_{r,m}\le C(m/n)^b\ind{m\le n}.
\end{equation}
Averaging $G^\circ$ against $\pi_n$ and adding this bound
proves~\eqref{eq:vr}.
\end{proof}

The proof of the next lemma follows the translation argument
of Korshunov~\cite[proof of Theorem~1]{Korshunov} for renewal measures.
His theorem assumes weak convergence of the jump laws at infinity.
Here the sampling rules can alternate indefinitely. We average them
against the occupation measure and condition on the transition into
each visited state to obtain a block mean-square estimate.

\begin{lemma}\label{lem:occupation}
As $m\to\infty$ and $i/m\to\infty$ along any joint sequence,
\begin{align}
 U_{i,m}:=\sum_{k\le i}G(i,k)\delta_{\log(k/m)}
   &\longrightarrow \mu_\rho^{-1}\dd t
       \quad\text{vaguely on }\R,\label{eq:vague}\\
 \|kG(i,k)-\gamma_k/\mu_\rho\|_{2,m}
   &\longrightarrow0.\label{eq:pointblock}
\end{align}
\end{lemma}
\begin{proof}
\emph{Averaging over visits.}
Write $t_j=\log(j/m)$. The unit-interval bound in
Lemma~\ref{lem:blocks} gives vague relative compactness of $U_{i,m}$.
If $(e_j)$ is bounded, nonnegative and has vanishing block averages,
then, uniformly in $i\ge Dl$,
\begin{equation}\label{eq:averagedtransition}
 \sum_{l\le j<2l}G(i,j)e_j
 \le C\left(\frac1l\sum_{l\le j<2l}e_j^{r'}\right)^{1/r'}
 \longrightarrow0\qquad(l\to\infty).
\end{equation}
Indeed, $G(i,j)=G^\circ(i,j)$ on this block, so
\eqref{eq:vr} applies. In particular~\eqref{eq:averagedtransition}
holds for the histogram errors $\varepsilon_j^{\rm hist}$ in Section~\ref{sec:growth}.

By~\eqref{eq:visitfactor} and regular variation of $B$,
\begin{equation}\label{eq:ratioreplace}
 \sum_{k<j}
 \left|\frac{Q(j,k)}{\widehat\gamma_k}
       -\frac{a}{\widehat\gamma_j}P_{jk}(k/j)^{\rho-1}\right|
 \longrightarrow0 .
\end{equation}
For $k\ge\epsilon j$ this follows from uniform convergence of
$B_k/B_j-(k/j)^\rho$ to zero. For $k<\epsilon j$ the sum is
$O(\epsilon^\zeta)$ by Lemma~\ref{lem:blocks} and~\eqref{eq:small},
where $0<\zeta<\rho-d$.

For each rule define
\[
 U^{(h)}_{i,m}=\sum_{j\ge2}G(i,j)\frac{w_{jh}}{\widehat\gamma_j}
                      \delta_{t_j},\qquad
 \mathcal D^{(h)}(\dd v)=a e^{-\rho v}f^{(h)}(e^{-v})\ind{v>0}\dd v .
\]
The mass of $\mathcal D^{(h)}$ is $a\M_h(\rho)$, and the
mixture $\sum_h w_h\mathcal D^{(h)}=\mathcal D_\rho$ has mass one.
Let $(z_k)$ be bounded with Ces\`aro mean $\bar z$.
Let $\Phi$ be bounded and continuous on $\R\times[0,\infty)$,
vanishing unless $t\ge -K$ and $t-v\le K$ for some $K>0$.
We claim that
\begin{equation}\label{eq:markedjump}
 \begin{aligned}
 &\sum_{j\ge2}G(i,j)\sum_{k<j}Q(j,k)\frac{z_k}{\widehat\gamma_k}
                      \Phi(t_j,\log(j/k))\\
 &\hspace{2em}=\bar z\sum_h\int_{\R}\int_0^\infty
                \Phi(t,v)\,\mathcal D^{(h)}(\dd v)\,
                U^{(h)}_{i,m}(\dd t)+o(1).
 \end{aligned}
\end{equation}
Fix $R>K$. Let $e_j$ be the supremum over $|t|\le R$ of the
absolute difference between the inner sum, with $t_j$ replaced
by $t$, and
\[
 \bar z\sum_h\frac{w_{jh}}{\widehat\gamma_j}
               \int\Phi(t,v)\,\mathcal D^{(h)}(\dd v).
\]
The sequence $(e_j)$ is bounded and has vanishing block averages
by~\eqref{eq:ratioreplace} and the uniform form of~\eqref{eq:meanrow}
with $s=\rho$ and $H(x)=\Phi(t,-\log x)$.
Only $O_R(1)$ doubling blocks are needed for $|t_j|\le R$,
with $i\ge Dl$ eventually on each $[l,2l)$. Hence the total error
there tends to zero by~\eqref{eq:averagedtransition}.
For $t>R$ both terms are $O_K(e^{-\zeta t})$ since $v\ge t-K$ on
the support, $\mathcal D_j$ has uniformly bounded exponential moments
at order $\zeta$ and $\int e^{\zeta v}\mathcal D^{(h)}(\dd v)
=a\M_h(\rho-\zeta)<\infty$. The unit-interval bound makes the
tail negligible as $R\to\infty$, proving~\eqref{eq:markedjump}.

\emph{Identification of the limit.}
If $\bar z=0$ and $\psi$ is continuous with compact support,
use $\Phi(t,v)=\psi(t-v)$ in~\eqref{eq:markedjump}. By $G=I+GQ$
and $t_i\to\infty$,
\begin{equation}\label{eq:markedvisits}
 \sum_k G(i,k)\frac{z_k}{\widehat\gamma_k}\psi(t_k)
 \longrightarrow0 .
\end{equation}
Thus for centered marks we can use~\eqref{eq:markedvisits}
before identifying any limit of $U^{(h)}_{i,m}$.
Along a subsequence with vague limit $U$ of $U_{i,m}$, take
$z_j=w_{jh}-w_h\widehat\gamma_j$ for $j\ge2$ and $z_1=0$.
These sequences have Ces\`aro mean zero. Since $t_1\to-\infty$,
\eqref{eq:markedvisits} gives
\begin{equation}\label{eq:weightedvague}
 U^{(h)}_{i,m}\longrightarrow w_h U
 \quad\text{vaguely},\qquad 1\le h\le J .
\end{equation}
The uniform bounds on unit intervals pass to $U$ and $w_hU$
by testing with continuous cutoffs on slightly larger intervals.
Now let $\psi$ be continuous and constant on each tail, possibly
with different constants. Telescoping along the chain gives
\begin{equation}\label{eq:telescoping}
 \psi(t_i)-\psi(t_1)=
 \sum_{j\ge2}G(i,j)\sum_{k<j}Q(j,k)[\psi(t_j)-\psi(t_k)] .
\end{equation}
Use~\eqref{eq:markedjump} with $z_k=\widehat\gamma_k$ and
$\Phi(t,v)=\psi(t)-\psi(t-v)$. By~\eqref{eq:weightedvague} and
the same exponential tail bound,
\[
 \psi(+\infty)-\psi(-\infty)
 =\int_{\R}\int_0^\infty [\psi(t)-\psi(t-v)]
                      \,\mathcal D_\rho(\dd v)\,U(\dd t) .
\]
Compactly supported tests give $U=U*\check{\mathcal D}_\rho$,
where the check denotes reflection about zero. Lemma~\ref{lem:fourier}
gives $U=c\,\dd t$. Choose a nondecreasing $\psi$ with tail values
zero and one. For $v\ge0$ the integral of $\psi(t)-\psi(t-v)$
over $t$ equals $v$. Tonelli's theorem gives $1=c\mu_\rho$.
This proves~\eqref{eq:vague} and~\eqref{eq:weightedvague} along
the full sequence.

\emph{The last transition.}
Fix $A>\max(2,1/x_0)$. Eventually $i>2Am$.
In $G(i,k)=\sum_{j>k}G(i,j)Q(j,k)$ for $m\le k<2m$,
first retain only $j\le Ak$. When $j>Ak$ the transition belongs
to $Q_0$, so the omitted part of $kG(i,k)/\widehat\gamma_k$
has block $L^r$ norm at most
$C\sum_{j>Am}G(i,j)(m/j)^\zeta\le C'A^{-\zeta}$
by Lemma~\ref{lem:blocks}. The retained part equals
\[
 a\sum_{k<j\le Ak}\frac{G(i,j)}{\widehat\gamma_j}jP_{jk}(k/j)^\rho
\]
up to a vanishing block $L^1$ error. Indeed, if $E_j$ denotes
the left side of~\eqref{eq:ratioreplace}, summing first over
$k$ and using $k/m\le2$ bounds this error by
$2\sum_{m<j\le2Am}G(i,j)E_j=o(1)$ for fixed $A$, by the
unit-interval bound. Apply~\eqref{eq:avcol} with
$\alpha_j=G(i,j)/\widehat\gamma_j$ and $s=\rho$.
Its hypotheses follow from~\eqref{eq:averagedtransition} for
$e_j=\varepsilon_j^{\rm hist}$ and~\eqref{eq:weightedvague} with $\lambda=1/\mu_\rho$.
The display therefore converges in block $L^1$ to
$(a/\mu_\rho)\int_{1/A}^1 x^{\rho-1}f(x)\dd x$.
Letting $A\to\infty$ gives $1/\mu_\rho$ as the block $L^1$ limit
of $kG(i,k)/\widehat\gamma_k$. The bound~\eqref{eq:vr} applies
since $i\ge Dm$ eventually. Interpolation with $r>2$ gives the
same limit in block $L^2$, and
$\|\widehat\gamma_k-\gamma_k\|_{2,m}\to0$ proves~\eqref{eq:pointblock}.
\end{proof}

We now compare visits to the block $[m,2m)$ from two starting
states far above it. For an integer $b\ge1$, let $H_b(i,\cdot)$
be the law of the first state in $[1,b]$ from $i$, including the
initial state if $i\le b$. For $b\ge2m$ the entrance state determines
the conditional law of all subsequent visits to the block, counting
the entrance itself. By Lemma~\ref{lem:occupation}, the two
entrance laws are close in total variation when $b$ and the ratios
of both starting states to $b$ are large. A moment bound controls
entrances far below $b$, so the comparison can be repeated at
successively smaller scales.

\begin{lemma}\label{lem:entrance}
There are numbers $v_k\in[0,1]$ and $\eta>0$ such that for all
$i,n,m\ge1$,
\begin{align}
 \|k(G^\circ(i,k)-v_k)\|_{2,m}
      &\le C(m/i)^\eta,\label{eq:pointdecay}\\
 \|k(v_{n,k}-v_k)\|_{2,m}
      &\le C(m/n)^\eta.\label{eq:decay}
\end{align}
In particular $v_{n,k}\to v_k$ at every fixed $k$, and
$\|kv_k-\gamma_k/\mu_\rho\|_{2,m}\to0$ as $m\to\infty$.
\end{lemma}
\begin{proof}
Fix $0<\zeta<\rho-d$. For $i>b$ a single crossing gives
\begin{equation}\label{eq:entrancelaw}
 H_b(i,u)=\sum_{j>b}G(i,j)Q(j,u),\quad 1\le u\le b,
 \qquad H_b(i,[1,xb])\le C x^\zeta,\quad 0<x\le1.
\end{equation}
Indeed, Lemma~\ref{lem:blocks} bounds $Q(j,[1,xb])$ by
$C(xb/j)^\zeta$. Summing against $G(i,j)$ gives the claim
by~\eqref{eq:weightedvisits}. Integrating this tail bound yields
$\sum_{u\le b}(b/u)^{\zeta/2}H_b(i,u)\le C$ uniformly in $i>b$.

We first show that
\begin{equation}\label{eq:entrancetv}
 \sum_{u\le b}|H_b(i,u)-H_b(j,u)|\longrightarrow0
 \quad\text{as } b\to\infty,\quad \min(i,j)/b\to\infty .
\end{equation}
For fixed $L>1$, the contribution from states above $Lb$ to
either crossing law is $O(L^{-\zeta})$ by~\eqref{eq:weightedvisits}.
The remaining difference is bounded in $\ell^1$ by
$\sum_{b<k\le Lb}|G(i,k)-G(j,k)|$. This tends to zero
by~\eqref{eq:pointblock} and Cauchy--Schwarz on finitely many
doubling blocks, since the two terms $\gamma_k/\mu_\rho$ cancel.
Letting $L\to\infty$ proves~\eqref{eq:entrancetv}.

\emph{A contraction at a fixed scale ratio.}
Write $\Delta(u)=H_b(i,u)-H_b(j,u)$ for $i,j>b$. An entrance
at $u\ll b$ leaves fewer scales on which to compare the chains.
To allow for this loss we weight the difference by a power of $b/u$.
Since $|\Delta|\le H_b(i,\cdot)+H_b(j,\cdot)$, Cauchy--Schwarz
and the moment bound after~\eqref{eq:entrancelaw} give
\[
 \sum_{u\le b}|\Delta(u)|(b/u)^{\zeta/4}
 \le \left(\sum_{u\le b}|\Delta(u)|\right)^{1/2}
      \left(\sum_{u\le b}|\Delta(u)|(b/u)^{\zeta/2}\right)^{1/2}
 \le C\left(\sum_{u\le b}|\Delta(u)|\right)^{1/2}.
\]
The joint limit in~\eqref{eq:entrancetv} gives integers $A\ge2$
and $b_0\ge1$ for which the left side is at most $1/2$ whenever
$b\ge b_0$ and $\min(i,j)\ge Ab$. Otherwise we could choose
counterexamples with $b\ge N$ and $\min(i,j)/b\ge N$ for every $N$.
With $A$ fixed, choose $0<\omega\le\zeta/4$ so that $(2A)^\omega<2$.

For $h=\min(i,j)$ we claim
\[
 D_m(i,j):=\|k(G(i,k)-G(j,k))\|_{1,m}\le K(m/h)^\omega
\]
with $K$ independent of $m,i,j$. The unit-interval bound of
Lemma~\ref{lem:blocks} gives $D_m(i,j)\le C$, since $k/m\le2$
on the block. This proves the claim for $h<A\max(2m,b_0)$ after
increasing $K$, as then $h/m\le A\max(2,b_0)$.

For the induction step take $b=\lfloor h/A\rfloor\ge\max(2m,b_0)$.
Every visit to $k\in[m,2m)$ occurs at or after entrance into $[1,b]$.
The strong Markov property and $\sum_{u\le b}\Delta(u)=0$ give
\[
 G(i,k)-G(j,k)=\sum_{u\le b}\Delta(u)\,[G(u,k)-G(b,k)].
\]
Subtracting $G(b,k)$ reduces the estimate to pairs $(u,b)$ with
smaller minimum $u\le b<h$. By induction on $h$,
\[
 \begin{aligned}
 D_m(i,j)&\le\sum_{u\le b}|\Delta(u)|D_m(u,b)\\
 &\le K(m/h)^\omega(h/b)^\omega
       \sum_{u\le b}|\Delta(u)|(b/u)^\omega
 \le K(m/h)^\omega(2A)^\omega/2,
 \end{aligned}
\]
where $h/b\le2A$. Thus the fixed contraction absorbs the change
of scale, giving power decay without a rate in~\eqref{eq:entrancetv}.

\emph{Averaging over the starting state.}
For $m=k$ the term at the left endpoint gives
$|G(i,k)-G(j,k)|\le D_k(i,j)$, so $v_k=\lim_{i\to\infty}G(i,k)$
exists. For each fixed block $G^\circ(i,k)=G(i,k)$ when $i\ge Dm$.
Hence~\eqref{eq:vr} gives $\sup_m\|kv_k\|_{r,m}<\infty$.
Let $j\to\infty$ in the bound for $D_m(i,j)$. For $i\ge Dm$,
interpolating with the block $L^r$ bound gives~\eqref{eq:pointdecay}
with $\eta=\omega(r-2)/(2(r-1))$. For $i<Dm$ use~\eqref{eq:vr}
and $(m/i)^\eta\ge D^{-\eta}$. Taking $i=m^2$ in
\eqref{eq:pointdecay} and~\eqref{eq:pointblock} gives
$\|kv_k-\gamma_k/\mu_\rho\|_{2,m}\to0$.

Choose $\max(d,\eta)<s<\rho$. The estimate for $\pi_n$ preceding
\eqref{eq:shortinitial} gives
\[
 \sum_i\pi_n(i)i^{-\eta}\le Cn^{-s}\sum_{i\le n}i^{s-1-\eta}
 \le C'n^{-\eta}.
\]
Since $v_{n,\cdot}=\pi_n G^\circ+\pi_n\mathcal U$,
Minkowski's inequality, \eqref{eq:pointdecay} and~\eqref{eq:shortinitial}
yield
\[
 \|k(v_{n,k}-v_k)\|_{2,m}
 \le Cm^\eta\sum_i\pi_n(i)i^{-\eta}+C(m/n)^s\ind{m\le n}
 \le C'(m/n)^\eta .
\]
\end{proof}

Write $A_n=(A_{n,k})_{k\ge1}$, $A_0=0$ and $h_k=v_k/y_k$.
For $\eta$ as in Lemma~\ref{lem:entrance}, define
\begin{equation}\label{eq:control}
 w_j^*=\frac1j\sum_{k=1}^j(k/j)^{2\eta}B_k^{-2},\qquad
 V_n^*=\sum_{j=1}^n w_j^*,\qquad V_0^*=0 .
\end{equation}
Write $V_\infty^*=\lim_nV_n^*$. At criticality $w_j^*$ is
comparable to $B_j^{-2}$.

\begin{proposition}\label{prop:block}
The visit probabilities and normalized rows satisfy
\begin{align}
 \|kv_{n,k}-\gamma_k/\mu_\rho\|_{2,m}
   &\longrightarrow0\quad (m\to\infty,\ n/m\to\infty),\label{eq:blocklim}\\
 \sum_{m\le k<2m} (A_{n,k}^2+h_k^2)
   &\le C m/B_m^2\le C'\sum_{m\le k<2m}B_k^{-2},\label{eq:Bsquare}
\end{align}
where~\eqref{eq:Bsquare} holds for all $m,n\ge1$.
For every $0\le n<l$,
\begin{equation}\label{eq:twotimes}
 \|A_l-A_n\|_2^2\le C(V_l^*-V_n^*),\qquad
 V_\infty^*\le C T_\infty .
\end{equation}
When $\rho=1/2$ this gives
\begin{equation}\label{eq:criticalincrements}
 \|A_l-A_n\|_2^2\le C(T_l-T_n).
\end{equation}
If $T_n\to\infty$, then $\rho=1/2$, $T\in\RV_0$,
$n/B_n^2=o(T_n)$ and
\begin{equation}\label{eq:criticaluniform}
 \frac1{T_n}\sum_{k\le n}(A_{n,k}-C_*/B_k)^2\longrightarrow0,
 \qquad \sum_k A_{n,k}^2\le C T_n .
\end{equation}
If $T_\infty<\infty$, then $A_n\to h$ in $\ell^2$.
\end{proposition}
\begin{proof}
\emph{Block estimates.}
Lemma~\ref{lem:entrance} gives~\eqref{eq:blocklim} with
$\gamma_k$ or $\widehat\gamma_k$, since their block $L^2$
distance tends to zero. By~\eqref{eq:visitfactor},
\[
 B_k A_{n,k}-C_\rho
 =\frac{kv_{n,k}-\widehat\gamma_k/\mu_\rho}{\rho\widehat\gamma_k}.
\]
The positive lower bound on $\widehat\gamma_k$ and~\eqref{eq:vr} give
\begin{equation}\label{eq:blockW}
 \sup_{m,n}\|B_k A_{n,k}\|_{r,m}<\infty,\qquad
 \|B_k A_{n,k}-C_\rho\|_{2,m}\to0
 \quad(m\to\infty,\ n/m\to\infty).
\end{equation}
The first bound passes to $h$ by coordinatewise convergence on
each fixed block. For the second, use $B_kh_k=kv_k/(\rho\widehat\gamma_k)$
and the last assertion of Lemma~\ref{lem:entrance}.
Thus $\|B_kh_k-C_\rho\|_{2,m}\to0$. Since $B_m\le B_k\le CB_m$
on $[m,2m)$ and $r>2$, the uniform bounds give~\eqref{eq:Bsquare}.

\emph{Increments in time.}
Monotonicity gives $w_j^*\ge c B_j^{-2}$ from the last half of
the sum in~\eqref{eq:control}. Reversing the sums gives
$V_\infty^*\le C T_\infty$ since $\sum_{j\ge k}j^{-1-2\eta}
\le C k^{-2\eta}$. For $\rho=1/2$, Karamata's theorem applied at
index $2\eta-1>-1$ gives $w_j^*\sim B_j^{-2}/(2\eta)$.
It remains to prove the first bound in~\eqref{eq:twotimes}.

For $1\le n<l$ let $\alpha_{n,l}=1-B_n/B_l$.
Splitting the initial law $\pi_l$ at $n$ in~\eqref{eq:visits} gives
\begin{equation}\label{eq:rowsplit}
 A_{l,k}-A_{n,k}
 =e_{n,l,k}+\sum_{i=n+1}^l\frac{y_i}{B_l}
                 \frac{G^\circ(i,k)-v_{n,k}}{y_k},\qquad
 e_{n,l,k}=\sum_{i=n+1}^l\frac{y_i\mathcal U(i,k)}{B_l y_k}.
\end{equation}
On the support of $\mathcal U$, $k/i\ge x_0^{h_0}$ and
$y_i/y_k\le C$ by Proposition~\ref{prop:rv}. Since right
multiplication by $\mathcal U$ is bounded on $\ell^2$,
\[
 \sum_k e_{n,l,k}^2
 \le \frac{C}{B_l^2}\|\one_{(n,l]}\mathcal U\|_2^2
 \le C(l-n)/B_l^2\le C(T_l-T_n).
\]
\emph{Coordinates below $2n$.}
Write $R_{n,l,k}$ for the second term in~\eqref{eq:rowsplit}.
For $i>n$, inserting the same limiting visit probabilities $v_k$
in both rows and applying Lemma~\ref{lem:entrance} gives
\[
 \|k(G^\circ(i,k)-v_{n,k})\|_{2,m}
 \le C\big[(m/i)^\eta+(m/n)^\eta\big]\le 2C(m/n)^\eta .
\]
On $[m,2m)$ we have $ky_k=\rho\widehat\gamma_k B_k\ge cB_m$.
Minkowski's inequality and $\sum_{n<i\le l}y_i/B_l=\alpha_{n,l}$
therefore give
\[
 \left(\sum_{m\le k<2m}|R_{n,l,k}|^2\right)^{1/2}
 \le \frac{C\sqrt m}{B_m}\sum_{i=n+1}^l\frac{y_i}{B_l}
      \|k(G^\circ(i,k)-v_{n,k})\|_{2,m}
 \le \frac{C'\sqrt m}{B_m}\alpha_{n,l}(m/n)^\eta .
\]
We sum the squares over $m=1,2,4,\ldots$ with $m<2n$.
For $m\le n$, monotonicity of $B$ gives
\[
 (m/n)^{2\eta}m/B_m^2
 \le 2^{1+2\eta}\sum_{m/2<k\le m}(k/n)^{2\eta}B_k^{-2}.
\]
These intervals are disjoint. At most one dyadic $m$ lies in $(n,2n)$,
and its contribution is $O(n/B_n^2)$. Thus~\eqref{eq:control}
and $w_n^*\ge cB_n^{-2}$ give
\[
 \sum_{k<2n}|R_{n,l,k}|^2\le C\alpha_{n,l}^2 n w_n^*.
\]
By~\eqref{eq:growthbound}, $y_i/B_l\le C/i$ for $n<i\le l$,
so $\alpha_{n,l}\le C\min(1,(l-n)/n)$. For $n<j\le2n$, retaining
$k\le n$ in~\eqref{eq:control} gives
$w_j^*\ge(n/j)^{1+2\eta}w_n^*$. Consequently
\[
 \alpha_{n,l}^2 n w_n^*
 \le C\min(n,l-n)w_n^*
 \le C'\sum_{j=n+1}^{\min(l,2n)}w_j^*
 \le C'(V_l^*-V_n^*).
\]

\emph{Remaining coordinates.}
For $k\ge2n$ only $A_l$ remains. Use doubling blocks starting at
$2n$ (at $1$ if $n=0$) with left endpoints $m\le l$.
By~\eqref{eq:Bsquare} and monotonicity,
\[
 \sum_{m\le k<2m} A_{l,k}^2\le C m/B_m^2
 \le C'\sum_{m/2<k\le m}B_k^{-2}.
\]
The intervals on the right are disjoint and contained in $(n,l]$.
Together with the bound on $e_{n,l,\cdot}$ and
$T_l-T_n\le C(V_l^*-V_n^*)$, this proves~\eqref{eq:twotimes}.
At $\rho=1/2$, $w_j^*\le C B_j^{-2}$ gives~\eqref{eq:criticalincrements}.

\emph{Limits of the rows.}
For $T_\infty<\infty$, \eqref{eq:twotimes} makes the rows Cauchy in
$\ell^2$ with coordinatewise limit $h$. If $\rho>1/2$, Potter's
bound gives $T_\infty<\infty$. For any positive $B\in\RV_{1/2}$,
uniform regular variation gives, for each fixed $A>1$,
\begin{equation}\label{eq:slowT}
 T_n-T_{\lfloor n/A\rfloor}\sim(n/B_n^2)\log A .
\end{equation}
Letting $A$ increase shows $n/B_n^2=o(T_n)$, and applying the same
formula on proportional intervals gives $T\in\RV_0$.

Now suppose $T_n\to\infty$. Given $\epsilon>0$,
\eqref{eq:blockW} and regular variation give
\[
 \sum_{m\le k<2m}(A_{n,k}-C_*/B_k)^2
 \le\epsilon\sum_{m\le k<2m}B_k^{-2}
\]
whenever $m\ge M$ and $n/m\ge A$ for sufficiently large $M,A$.
Sum over the blocks with $m=2^j\le n$, ending the last block
at $n$. By~\eqref{eq:Bsquare}, the initial blocks
contribute $O_M(1)$ and those with $m>n/A$ contribute
$O_A(n/B_n^2)$, including the final partial block. Dividing by
$T_n$ and letting $\epsilon\downarrow0$ proves the first assertion
of~\eqref{eq:criticaluniform}. The second is~\eqref{eq:criticalincrements}
with initial index zero.
\end{proof}

\begin{proof}[Series representation in Remark~\ref{rem:amplitudes}]
When $T_\infty<\infty$, we have $A_n\to h$ in $\ell^2$ and $h_1=1$.
By~\eqref{eq:W} and~\eqref{eq:innovationmoment}, for every finite
$p\ge1$,
\begin{equation}\label{eq:limitZ}
 S_n/B_n\xrightarrow{L^p} Z=X_1+\sum_{k\ge2}h_k\xi_k .
\end{equation}
In particular $\E Z=\E X_1$. Boundedness of the square sums and
\eqref{eq:exponentialbound} give locally uniform convergence of
the moment generating functions.

Since $\|B_kh_k-C_\rho\|_{2,m}\to0$ by the argument following~\eqref{eq:blockW},
nonnegativity of $h_k$ gives
$\sum_{m\le k<2m}h_k\ge c m/B_{2m}\to\infty$ as $\rho<1$.
Also $|m_j|\le\overline a<1$ for $j\ge2$ by~\eqref{eq:positive}.
Lemma~\ref{lem:serieslaw} therefore gives full support, absence
of atoms and~\eqref{eq:series-square}, also conditional on
either initial sign of positive probability. In particular the law cannot be Gaussian.
\end{proof}

\subsection{Functional limits at and above criticality}\label{sec:functional}

Write $\widehat S_m=S_m/B_m$ for $m\ge1$ and $\widehat S_0=0$.
When $T_n\to\infty$, the approximation in~\eqref{eq:criticaluniform}
leads to the weighted sums $\widehat M_m=C_*\sum_{k\le m}D_k/B_k$.

\begin{lemma}\label{lem:criticaltime}
Under the hypotheses of Theorem~\ref{th:main}(i), let $Y_n$ be
the polygonal interpolation through $(T_m/T_n,\widehat S_m/\sqrt{T_n})$,
$m\ge0$. For every $0<L<\infty$,
\begin{equation}\label{eq:criticalpath}
 Y_n\Rightarrow C_*\mathcal B\qquad\text{in }C([0,L]).
\end{equation}
Moreover, for every $1\le p<\infty$,
\begin{equation}\label{eq:uniformapprox}
 \frac1{\sqrt{T_n}}\left\|
 \max_{T_m\le LT_n}|\widehat S_m-\widehat M_m|\right\|_p\longrightarrow0.
\end{equation}
\end{lemma}
\begin{proof}
Let $U_n$ interpolate $\widehat M_m/\sqrt{T_n}$ on the same grid.
At grid times $s,t$ its coefficient rows have inner product
$C_*^2(s\wedge t)$, hence squared distance $C_*^2|t-s|$.
For $Y_n$ the corresponding bound is~\eqref{eq:criticalincrements}.
Stop at the first node at or above $L$, at most $L+1/T_n$ since
$B_m\ge1$. Lemma~\ref{lem:energy} gives joint tightness and uniform
bounds on every moment of both suprema.

By Theorem~\ref{th:slln} and the row estimate in its proof,
$m_j\to0$ almost surely. The largest coefficient in $U_n$ is at most
$C_*/\sqrt{T_n}$, so replacing $D_1$ by $\xi_1$ changes the
path by at most $C_*|\E X_1|/\sqrt{T_n}$ uniformly.
Applying the criterion following~\eqref{eq:cltcrit}
to linear combinations gives the Brownian finite-dimensional
limits at convergent grid times, hence at arbitrary times by
\eqref{eq:energyincrements} and the mesh bound $1/T_n$.

It remains to pass from the coefficient approximation at one
time to an estimate on the whole path. For $1\le p<\infty$,
\eqref{eq:criticaluniform} and~\eqref{eq:innovationmoment} give
$\|\widehat S_m-\widehat M_m\|_p=o(\sqrt{T_m})$. Separating a fixed
prefix and interpolating between neighboring nodes yields
\[
 e_{n,p}:=\sup_{0\le t\le L}\|Y_n(t)-U_n(t)\|_p
 \le \max_{T_m\le (L+1)T_n}
 \frac{\|\widehat S_m-\widehat M_m\|_p}{\sqrt{T_n}}\longrightarrow0 .
\]
Divide $[0,L]$ into $M$ equal intervals. Use
$\max_i|x_i|^p\le\sum_i|x_i|^p$ at the endpoints and
\eqref{eq:energymodulus} with $\alpha=1/4$ for the oscillations.
This gives
\[
 \left\|\sup_{0\le t\le L}|Y_n(t)-U_n(t)|\right\|_p
 \le (M+1)^{1/p}e_{n,p}+C_{p,L}M^{-1/4}.
\]
Let $n\to\infty$ first and then $M\to\infty$. This proves
\eqref{eq:uniformapprox} and transfers the Brownian limit to $Y_n$.

In particular, for any finite list of deterministic indices with
$T_{m_{n,i}}/T_n\to t_i<\infty$,
\begin{equation}\label{eq:criticalarray}
 (\widehat S_{m_{n,i}}/\sqrt{T_n})_i\Rightarrow(C_*\mathcal B_{t_i})_i .
\end{equation}
\end{proof}

We give the passage to ordinary time in a form also used in
Section~\ref{sec:fixedproof}. Let $b\in\RV_\beta$, $\beta>0$,
and let $J\in\RV_0$ be strictly increasing, with $b_0=J_0=0$.
Suppose $Y_n\Rightarrow Y$ in $D([0,L])$, $L\ge1$, with $Y$ continuous,
and $Y_n(J_m/J_n)=S_m/(b_m\sqrt{J_n})$ for $1\le m\le n$.
For $r_n=\lceil n\max(1,T)\rceil$ and $m=\lfloor nt\rfloor$,
\begin{equation}\label{eq:linearreturn}
 \frac{S_m}{b_n\sqrt{J_n}}=\frac{b_m}{b_n}
 \sqrt{\frac{J_{r_n}}{J_n}}\,Y_{r_n}(J_m/J_{r_n}),
 \qquad 0\le t\le T .
\end{equation}
The left side converges to $t^\beta Y(1)$ jointly with
$Y_{r_n}\Rightarrow Y$. Indeed $J_{r_n}/J_n\to1$ and
$J_m/J_{r_n}\to1$ uniformly on $[\delta,T]$ for each $\delta>0$.
The uniform convergence theorem~\cite[Theorem~1.5.2]{BGT} gives
$b_m/b_n\to t^\beta$ uniformly on $[0,T]$, including zero since
$\beta>0$ and the step extension is bounded on compact intervals.
As the limit of $Y_{r_n}$ is continuous, asymptotic uniform
equicontinuity in probability allows us to replace the time
argument by $1$ on $[\delta,T]$. On $[0,\delta]$ the resulting
error, including replacement of the multiplier by $t^\beta$, is
bounded by $(2\delta^\beta+o(1))\|Y_{r_n}\|_\infty$ for fixed
$\delta$. Letting $\delta\downarrow0$ proves
\[
 \sup_{0\le t\le T}
 \left|\frac{S_{\lfloor nt\rfloor}}{b_n\sqrt{J_n}}
             -t^\beta Y_{r_n}(1)\right|\longrightarrow0
 \quad\text{in probability}.
\]

The same uniform convergence shows that if $S_m/b_m\to Z$ almost
surely and $\sup_{m\ge1}|S_m/b_m|\in L^p$, then
\begin{equation}\label{eq:asreturn}
 \sup_{0\le t\le T}|S_{\lfloor nt\rfloor}/b_n-t^\beta Z|\to0
 \quad\text{almost surely and in }L^p .
\end{equation}
Indeed, discard a fixed prefix, negligible after division by $b_n$,
then let its length increase and apply dominated convergence.

\begin{proof}[Proof of Theorem~\ref{th:main} and Corollary~\ref{cor:clock}]
Section~\ref{sec:growth} gives the assertions on regular variation.
By Proposition~\ref{prop:block}, $T_n\to\infty$ implies $\rho=1/2$
and $T\in\RV_0$. In this case take $b_n=B_n$, $J_n=T_n$
and $Y_n$ from Lemma~\ref{lem:criticaltime} in~\eqref{eq:linearreturn}.
This proves~\eqref{eq:functionallinearcrit} with $\mathcal Z=\mathcal B_1$.
At $t=1$ this gives~\eqref{eq:crit}. The limit also holds
conditionally on every event of positive probability in $\F_\infty$.
Indeed, the criterion following~\eqref{eq:cltcrit} gives conditional
convergence for $U_n$ in Lemma~\ref{lem:criticaltime}, and
\eqref{eq:uniformapprox} transfers it to $Y_n$.
The bounds
\eqref{eq:criticaluniform} and~\eqref{eq:exponentialbound} yield
the moment and moment generating function limits in
Remark~\ref{rem:amplitudes}.
For a finite family of time changes in Corollary~\ref{cor:clock},
choose $L$ larger than $1$ and all the values $v(1)$.
For each clock the identity
\[
 \frac{S_{\sigma_n(t)}}{B_{\sigma_n(t)}\sqrt{T_n}}
 =\sqrt{\frac{T_{r_n}}{T_n}}\,
 Y_{r_n}\!\left(\frac{T_{\sigma_n(t)}}{T_{r_n}}\right)
\]
holds also when $\sigma_n(t)>r_n$, since the interpolation uses
all nodes. The time arguments converge uniformly to $v$ by
monotonicity and continuity of $v$, since $T_{r_n}/T_n\to1$.
All these arguments therefore belong to $[0,L]$ for large $n$.
Applying the continuous mapping
theorem to the same $Y_{r_n}$ here and in~\eqref{eq:linearreturn}
gives~\eqref{eq:generalclock} jointly with~\eqref{eq:functionallinearcrit}.
For~\eqref{eq:criticalclock},
$T_1=1$ and $T_{m+1}-T_m\le1$ give
\begin{equation}\label{eq:clocklimit}
 \sup_{0\le t\le1}|T_{\tau_n(t)}/T_n-t|\le1/T_n\to0 ,
\end{equation}
which yields~\eqref{eq:functionalcrit}.
Under~\eqref{eq:logresponse}, integral comparison gives the stated
equivalent for $T_n$, hence~\eqref{eq:functionallogcrit}
by~\eqref{eq:generalclock} with $v(t)=t^{1-2\lambda}$.

If $T_\infty<\infty$, apply~\eqref{eq:energymax} to the coefficients
$A_j-A_m$ at times $V_j^*-V_m^*$ for $m\le j\le l$.
By~\eqref{eq:twotimes}, letting $l\to\infty$ gives
\[
 \left\|\sup_{j\ge m}|\widehat S_j-\widehat S_m|\right\|_p
 \le C_p\sqrt{V_\infty^*-V_m^*}\longrightarrow0 .
\]
The diameter of the tail is nonincreasing and at most twice
the supremum inside this norm, so it tends to zero almost surely.
The limit of $\widehat S_m$ is $Z$ by~\eqref{eq:limitZ}, and $m=0$
bounds the full supremum in $L^p$. Equation~\eqref{eq:asreturn}
now gives~\eqref{eq:uniformsummable}.
\end{proof}

\subsection{Critical scales and logarithmic corrections}\label{sec:scales}

\subsubsection*{Prescribing the response}

To prescribe the asymptotics of $B_n$ it suffices to solve
the response recursion from some index onwards.

\begin{lemma}\label{lem:finiteforcing}
Under the hypotheses of Theorem~\ref{th:main}, let $g_j>0$ and
$e_j=g_j-a\sum_{k<j}P_{jk}g_k$, with $e_j=0$ for $j>N$. Then
\begin{equation}\label{eq:finiteforcing}
 \frac{\sum_{j\le n}g_j}{B_n}\longrightarrow
 c=\sum_{j=1}^N e_j\frac{v_j}{y_j}\in(0,\infty).
\end{equation}
\end{lemma}
\begin{proof}
By~\eqref{eq:W} with deterministic input $e$ and~\eqref{eq:visits},
the ratio for $n\ge N$ is $\sum_{j=1}^N e_j v_{n,j}/y_j$,
which tends to $c$ by Lemma~\ref{lem:entrance}.
For $j>N$, $g_j/y_j$ is the $Q(j,\cdot)$-average of earlier ratios
by~\eqref{eq:Q}. Thus all ratios, and hence their weighted averages,
lie between the minimum and maximum of the first $N$ ratios.
\end{proof}

\begin{proof}[Proof of Remark~\ref{rem:finitechanges}]
Apply Lemma~\ref{lem:finiteforcing} to $g=\widetilde y$.
Then $\widetilde B_n/B_n\to c>0$, giving the same summability
criterion and, by weighted averaging in the divergent case,
$\widetilde T_n/T_n\to c^{-2}$. The last part of Example~\ref{eg:vanishing}
changes just the third row and gives different limiting second moments
in the summable case.
\end{proof}

\begin{lemma}\label{lem:prescribe}
Fix $f$ and $(a_j)$ as in the one-component construction of
Theorem~\ref{th:inverse}. For every positive $L_0\in\RV_0$ the
perturbations can be chosen so that $B_n\sim b\sqrt n L_0(n)$
for some $b>0$. In fact $r_j=\gamma_j j^{-1/2}L_0(j)$ then solves
the response recursion for all large $j$.
\end{lemma}
\begin{proof}
Here $\rho=1/2$ and $\gamma_j=a_j/a$ for $j\ge2$.
Write $g_j=j^{-1/2}L_0(j)$. For each fixed measurable $\varphi$ with $\varphi=1$ or $|\varphi|\le f$,
\begin{equation}\label{eq:weightedpotter}
 \int_0^1\varphi(x)\frac{r_{\lceil nx\rceil}}{g_n}\dd x
 \longrightarrow \int_0^1\varphi(x)x^{-1/2}\dd x .
\end{equation}
Indeed, $\varphi(x)g_{\lceil nx\rceil}/g_n\to\varphi(x)x^{-1/2}$
in $L^1$. Potter's bound gives the majorant
$C|\varphi(x)|x^{-1/2-\epsilon}$, integrable for sufficiently
small $\epsilon>0$ by admissibility of $f$. Now apply the averaging
argument preceding~\eqref{eq:meanrow} to the bounded sequence
$\gamma_j$ of Ces\`aro mean one.

We want the average of $r_1,\ldots,r_n$ under the perturbed law
to be $r_{n+1}/a_{n+1}=g_{n+1}/a$. This determines the tilt
\begin{equation}\label{eq:beta}
 \beta_n=
 \frac{g_{n+1}/a-\int_0^1 f(x)r_{\lceil nx\rceil}\dd x}
      {\int_0^1 f(x)(\bar x-x)r_{\lceil nx\rceil}\dd x}
\end{equation}
for all large $n$. After division by $g_n$ the numerator tends to
$1/a-\M(1/2)=0$ by~\eqref{eq:weightedpotter}. For independent $U,U'$ of density $f$ the denominator divided by
$g_n$ tends to
\[
 \tfrac12\E\big[(U-U')((U')^{-1/2}-U^{-1/2})\big]>0 .
\]
The expectation is finite since $\M(1/2)<\infty$, and the integrand
is positive off the diagonal. Thus $\beta_n\to0$.
Take $\beta_n=0$ on a finite prefix so that $|\beta_n|<1$ throughout.

The densities $f(x)[1+\beta_n(\bar x-x)]$ integrate to one.
Their cell masses satisfy~\eqref{eq:rowtests} with envelope $2f$
and $\Delta_n\le|\beta_n|$, giving~\ref{hyp:int}--\ref{hyp:early}.
By construction $r_j=a_j\sum_{k<j}P^{(1)}_{jk}r_k$ eventually.
Lemma~\ref{lem:finiteforcing} and~\eqref{eq:weightedpotter} with
$\varphi=1$ give $B_n\sim c^{-1}\sum_{j\le n}r_j
\sim(2/c)\sqrt n L_0(n)$.
\end{proof}

\begin{proof}[Proof of Theorem~\ref{th:inverse}]
Let $t_n=B_n\sqrt{T_n}$ if $T_n\to\infty$ and $t_n=B_n$ otherwise.
At criticality $B\in\RV_{1/2}$, $T\in\RV_0$ and
$n/B_n^2=o(T_n)$ by Proposition~\ref{prop:rv} and the argument
following~\eqref{eq:slowT}. Thus $t\in\RV_{1/2}$ and
$t_n/\sqrt n\to\infty$. The series $\sum t_n^{-2}$ converges
precisely when $T_\infty<\infty$. Indeed in the divergent case
\[
 t_n^{-2}=\frac{T_n-T_{n-1}}{T_n}\sim\log(T_n/T_{n-1}) .
\]
Write $S_n/t_n\Rightarrow Z_0$ as in Remark~\ref{rem:amplitudes}.
If $S_n/b_n\Rightarrow Y$ with $Y$ nondegenerate,
the convergence-of-types theorem~\cite[Theorem~14.2]{Billingsley}
gives $t_n/b_n\to c\in(0,\infty)$ and $Y\stackrel d=cZ_0$.
This proves necessity and identifies the possible types of limits.
Rescaling the paths in Theorem~\ref{th:main} by $t_n/b_n$ also
gives the process limits, taking $Y=cZ_0$ on the space of the walk
in the summable case.

Conversely, let $b_n=\sqrt n L(n)$ as in the statement.
If $\sum b_n^{-2}<\infty$, apply Lemma~\ref{lem:prescribe} with
$L_0=L$ and use Theorem~\ref{th:main}(ii).
If $\sum b_n^{-2}=\infty$, we need to account for the factor
$\sqrt{T_n}$ in the normalization. Define
\[
 \Pi_0=1,\quad \Pi_n=\prod_{j=1}^n(1+b_j^{-2}),\qquad
 L_0(n)=L(n)/\sqrt{\Pi_{n-1}} .
\]
Then $\Pi_n\to\infty$ since $\log(1+b_j^{-2})\sim b_j^{-2}$.
For each fixed $c>0$, uniform slow variation of $L$ gives
\[
 \log(\Pi_{\lfloor cn\rfloor}/\Pi_n)
   =\frac{\log c+o(1)}{L(n)^2}\longrightarrow0 .
\]
Hence $L_0$ is slowly varying. Lemma~\ref{lem:prescribe} yields
$B_n\sim\kappa b_n/\sqrt{\Pi_{n-1}}$ for some $\kappa>0$.
Since $\Pi_j-\Pi_{j-1}=\Pi_{j-1}b_j^{-2}$,
\[
 T_n\sim\kappa^{-2}\sum_{j\le n}\Pi_{j-1}b_j^{-2}
       =\kappa^{-2}(\Pi_n-1),\qquad
 \frac{B_n\sqrt{T_n}}{b_n}
 \sim\sqrt{\frac{\Pi_n-1}{\Pi_{n-1}}}\longrightarrow1 .
\]
Thus~\eqref{eq:crit} gives variance $C_*^2$. Applying the construction
to $(\sqrt v/C_*)b_n$ gives variance $v$ under normalization by
$b_n$, for any $v>0$.
\end{proof}

\subsubsection*{Comparison of logarithmic corrections}

Under the hypotheses of Theorem~\ref{th:main}, substituting
$\gamma_j j^{\rho-1}H(u_j)$ in~\eqref{eq:y}, with $u_j=1+\log j$,
gives the normalized residual
\[
 \mathcal R_j(H)=a\sum_{k<j}P_{jk}\frac{\gamma_k}{\gamma_j}
              (k/j)^{\rho-1}H(u_k)-H(u_j).
\]

\begin{lemma}\label{lem:comparison}
Assume moment balance~\eqref{eq:balance} and let $H>0$ with
$(H(u_j))_{j\ge1}\in\RV_0$. If $\mathcal R_j(H)\ge0$ eventually, then
\[
 \frac{B_n/n^\rho}{B_k/k^\rho}
 \ge (1-o(1))\frac{H(u_n)}{H(u_k)}
 \quad\text{uniformly for }n\ge k,\quad k\to\infty .
\]
For $\mathcal R_j(H)\le0$ eventually, the corresponding upper
bound holds with $1+o(1)$.
\end{lemma}
\begin{proof}
By Proposition~\ref{prop:rv} and~\eqref{eq:balance},
\[
 z_j=\frac{\gamma_j j^{\rho-1}H(u_j)}{y_j}
       \sim\frac{j^\rho H(u_j)}{\rho B_j}
\]
is slowly varying. By~\eqref{eq:Q}, $Qz(j)-z_j$ has the sign of
$\mathcal R_j(H)$. Start the chain at $n>k$ and let $\tau$ be
its first entrance time into $[1,k]$. For all sufficiently large $k$,
nonnegative residuals above $k$ give by optional stopping at $\tau\le n$
\[
 z_n\le\E_n z_{J_\tau}=(1+o(1))z_k
 \qquad\text{uniformly for }n>k .
\]
Indeed, \eqref{eq:entrancelaw} gives
$\sup_{n>k}\E_n(k/J_\tau)^{\zeta/2}\le C$.
Thus $z_{J_\tau}/z_k\to1$ in probability uniformly in $n>k$
by uniform slow variation on compact subintervals of $(0,1]$.
Potter's bound $z_{J_\tau}/z_k\le C(k/J_\tau)^{\zeta/4}$ gives
uniform integrability. For nonpositive residuals the optional
stopping inequality is reversed.
\end{proof}

\begin{proof}[Proof of Proposition~\ref{prop:log} and Corollary~\ref{cor:second}]
\emph{Logarithmic moments.}
In the sum defining $\mathcal R_j$ let $v=\log(j/k)$.
The weights have total mass $b_j^\circ$ bounded away from zero
and uniformly bounded exponential moments of $v$ at every order
below $\rho-d$ by~\eqref{eq:small}. On $v<\eta<\log 2$ their
mass is at most $C\eta^{1-1/p_0}$ by~\eqref{eq:splitrowbounds}
and H\"older's inequality. Thus their first moment $\mu_j$ is
bounded above and away from zero. Boundedness of $\lambda_j$
then implies~\eqref{eq:balance} by~\eqref{eq:rowdefect}.

For positive $H\in C^2[1,\infty)$ assume
$\ell_H(u)=uH'(u)/H(u)$ and $u^2H''(u)/H(u)$ are bounded.
Then $H(u_j)$ is slowly varying and
\begin{equation}\label{eq:expansion}
 \frac{\mathcal R_j(H)}{H(u_j)}
   =\frac{\mu_j}{u_j}\bigl(\lambda_j-\ell_H(u_j)\bigr)
     +O_H(u_j^{-2}) .
\end{equation}
Indeed for $v\le u_j/2$, Taylor expansion gives
$H(u_j-v)/H(u_j)=1-v\ell_H(u_j)/u_j+O_H(v^2/u_j^2)$,
since bounded $\ell_H$ makes $H$ comparable on doubling intervals.
For larger $v$ the ratio is at most polynomial in $u_j$ since
$u_j-v=u_k\ge1$, whereas the mass is exponentially small.

\emph{Response asymptotics.}
Take $H(u)=u^s$. For $s_-<\lambda<s_+$ the residuals are
eventually positive for $s_-$ and negative for $s_+$.
Lemma~\ref{lem:comparison} gives
\[
 (1-o(1))(u_n/u_k)^{s_-}
 \le (B_n/B_k)(k/n)^\rho
 \le (1+o(1))(u_n/u_k)^{s_+}
\]
uniformly for $n\ge k$ as $k\to\infty$.
Take $n=\lfloor e^{tx}\rfloor$, $k=\lfloor e^x\rfloor$ for $t>1$.
Since $u_n/u_k\to t$, letting $x\to\infty$ and then
$s_\pm\to\lambda$ gives $L_\rho(tx)/L_\rho(x)\to t^\lambda$.
Reciprocals give the result for $0<t<1$.

Under~\eqref{eq:lograte}, choose $0<\delta<\min(1,\epsilon)$ and
$H_\pm(u)=u^\lambda(1\pm u^{-\delta}/2)$. Then
\[
 \ell_{H_\pm}(u)=\lambda\mp\frac{\delta}{2u^\delta\pm1}.
\]
By~\eqref{eq:expansion}, $\mathcal R_j(H_+)>0$ and
$\mathcal R_j(H_-)<0$ eventually. As $H_\pm(u)\sim u^\lambda$,
Lemma~\ref{lem:comparison} shows that $\log[B_j/(j^\rho u_j^\lambda)]$
is Cauchy. Thus $B_n\sim b n^\rho u_n^\lambda$ for some $b>0$.

At $q=q_c$ and $\lambda=1/2$ take
$H(u)=u^{1/2}(1+\log u)^s$. Now $\ell_H(u_j)=1/2+s/\omega_j$,
so the leading term in~\eqref{eq:expansion} is
$(\kappa_j-s)\mu_j/(u_j\omega_j)$.
If $\kappa_j\to\theta$, compare $s_-<\theta<s_+$ as above,
with $k=\lfloor\exp(e^x)\rfloor$, $n=\lfloor\exp(e^{tx})\rfloor$
for $t>1$. Since $\omega_n/\omega_k\to t$ and
$(u_n/u_k)^{1/2}\sim e^{(t-1)x/2}$, the comparison gives
$\mathcal J(tx)/\mathcal J(x)\to t^\theta$.

\emph{Critical clocks.}
At $q=q_c$ write $\mathcal J(x)=e^{-x/2}L_{1/2}(e^x)$ for $x\ge0$.
Integrating on $[\log k,\log(k+1))$ and substituting $x=e^v$
above $1$ give, for $n\ge2$,
\[
 T_n=\int_0^{\log(n+1)}L_{1/2}(x)^{-2}\dd x
 =\int_0^1L_{1/2}(x)^{-2}\dd x
  +\int_0^{\log\log(n+1)}\mathcal J(v)^{-2}\dd v .
\]
For either $G=L_{1/2}$ or $G=\mathcal J$ with $G\in\RV_\eta$,
Karamata's theorem~\cite[Proposition~1.5.9a and Theorem~1.5.11]{BGT}
applies to $I_G(y)=\int_0^y G(x)^{-2}\dd x$.
For $\eta<1/2$, $I_G(y)\sim yG(y)^{-2}/(1-2\eta)$.
For $\eta>1/2$ the integral converges at infinity.
For $\eta=1/2$, $I_G$ is slowly varying.

In the first case, using $L_{1/2}(\log n)=B_n/\sqrt n$ and
$\mathcal J(\log\log n)=B_n/\sqrt{n\log n}$ gives
\begin{equation}\label{eq:BTime}
 \begin{aligned}
 \lambda<1/2:\quad &
 B_n^2T_n\sim\frac{n\log n}{1-2\lambda},&
 \frac{T_{\lfloor n^t\rfloor}}{T_n}&\to t^{1-2\lambda},\\
 \theta<1/2:\quad &
 B_n^2T_n\sim\frac{n\log n\log\log n}{1-2\theta},&
 \frac{T_{M_n(t)}}{T_n}&\to t^{1-2\theta}.
 \end{aligned}
\end{equation}
Indeed, for fixed $t>0$ the upper endpoints at $\lfloor n^t\rfloor$
and $M_n(t)$ are asymptotic to $t\log n$ and $t\log\log n$,
respectively. At zero the indices are $1$ and $2$.
The Gaussian limits follow from~\eqref{eq:crit} and~\eqref{eq:generalclock}.
In particular, under~\eqref{eq:lograte} with $\lambda=1/2$,
$\kappa_j\to0$. The second line gives~\eqref{eq:functionalloglog}
and $T_n\sim b^{-2}\log\log n$.
The summable cases follow by rescaling~\eqref{eq:uniformsummable}.

For $\eta\ge1/2$, consider the increment from zero to a fixed $t>0$
of the corresponding process in~\eqref{eq:functionallogcrit}
or~\eqref{eq:functionalloglog}. If $T_n\to\infty$, then $\eta=1/2$
and the clock ratio tends to one at $t$ and zero at the origin by
slow variation of $I_G$. The increment thus converges in law to
$\Normal(0,C_*^2)$ by~\eqref{eq:criticalarray}. If $T_\infty<\infty$,
it converges almost surely to $(Z-\widehat S_i)/\sqrt{T_\infty}$,
where $i=1$ or $2$, respectively. This is nonzero almost surely
since $Z$ has no atoms and $\widehat S_i$ has finite range.
In either case the limiting law is the same for every $t>0$.
Choose $\epsilon>0$ for which the limiting law assigns positive
mass to $\{|x|>\epsilon\}$. For each $0<\delta<1$ take $t=\delta/2$.
Billingsley's modulus satisfies $w'_x(\delta)\ge|x(t)-x(0)|$ for
$0<t<\delta$, so the $J_1$ tightness criterion fails~\cite[(12.6) and Theorem~13.2(ii)]{BillConv}.

\emph{Realizing the second correction.}
For any $\theta\in\R$ use Lemma~\ref{lem:prescribe} with
$L_0(j)=u_j^{1/2}\omega_j^\theta$. The trial increments satisfy
the recursion eventually. Hence~\eqref{eq:expansion} with
$H(u)=u^{1/2}(1+\log u)^\theta$ gives
$\kappa_j=\theta+O_\theta(\omega_j/u_j)$.
At $\theta=1/2$ write $\psi_j=1+\log\omega_j$ and take
$L_0(j)=\sqrt{u_j\omega_j}\,\psi_j^p$, $p\in\R$.
The additional factor contributes $p/(\omega_j\psi_j)$ to
$\ell_H(u_j)$, whence
$\kappa_j=1/2+p/\psi_j+O(\omega_j/u_j)\to1/2$.
By integral comparison $T_\infty<\infty$ precisely for $p>1/2$.
For $p=0$ we have $T_n\sim b^{-2}\log\log\log n$ and the scale
in~\eqref{eq:loglog} acquires the factor $\sqrt{\log\log\log n}$
with limiting variance $C_*^2$.
\end{proof}

\begin{proof}[Proof of Corollary~\ref{cor:log}]
The one-time limits follow from~\eqref{eq:BTime}, \eqref{eq:crit}
and Proposition~\ref{prop:log}(ii). For the process limit
\eqref{eq:applicationscriticalclock}, write $z=\log n$, $L=L_{1/2}$
and $J(x)=T_{\lfloor e^x\rfloor}$.
With $Y_n$ from Lemma~\ref{lem:criticaltime} the process on the left is
\[
 \mathcal X_n(t)=L(tz)\sqrt{T_n/z}\,Y_n(J(tz)/T_n).
\]
By~\eqref{eq:BTime} and regular variation the multiplier converges
to $t^\lambda/\sqrt{1-2\lambda}$ uniformly on $[\delta,1]$
for each $\delta>0$. Hence~\eqref{eq:functionallogcrit} gives
the asserted limit there.

To include zero, choose $0<\alpha<1/2$ close enough to $1/2$ that
$\nu=\lambda+\alpha(1-2\lambda)>0$. By~\eqref{eq:energymodulus},
$\sup_{0<s\le1}|Y_n(s)|/s^\alpha$ is bounded in $L^2$ uniformly in $n$.
Since $J\in\RV_{1-2\lambda}$, the function $G=LJ^\alpha$
is locally bounded and varies regularly with index $\nu$. Thus
\[
 \left\|\sup_{0\le t\le\delta}|\mathcal X_n(t)|\right\|_2
 \le C L(z)\sqrt{T_n/z}\,\sup_{0\le t\le\delta}\frac{G(tz)}{G(z)}
 \le C'(\delta^\nu+o(1))
\]
by the uniform convergence theorem~\cite[Theorem~1.5.2]{BGT}.
The limit is $O(t^\nu)$ almost surely at zero by
$\alpha$-H\"older continuity of Brownian paths. Letting $\delta\downarrow0$
proves~\eqref{eq:applicationscriticalclock}.
\end{proof}

\begin{proof}[Proof of Corollary~\ref{cor:fixed}]
The interval masses satisfy~\eqref{eq:rowtests} with $H=f$
and $\Delta_n=0$. The coupling $K_{n+1}=\lceil nU\rceil$ with $U$
of density $f$ gives $|K_{n+1}/(n+1)-U|\le1/n$, so
\eqref{eq:rowcdferror} holds with $\epsilon=1-1/p_0$.
Since $\gamma_j=1$ and $a\M(\rho)=1$, \eqref{eq:rowmellinerror}
at $s=\rho$ gives~\eqref{eq:logcond} with $\lambda=0$.
Apply~\eqref{eq:logvar} and Proposition~\ref{prop:log}(ii).
\end{proof}


\subsection{Fixed-weight limits}\label{sec:fixedproof}


We first record a maximal estimate for the remainder in the
weighted martingale decomposition. Let $(V_m)$ be a martingale such
that $(|V_m|^p/m^{p/2})_{m\ge1}$ is uniformly integrable for some
$p\ge2$. For $b\in\RV_\beta$, $\beta\ge1/2$, let
$J_n=\sum_{m\le n}b_m^{-2}$. Then
\begin{equation}\label{eq:fixedmax}
 \begin{aligned}
 J_\infty<\infty&\quad\Longrightarrow\quad
 V_m/b_m\to0\ \text{a.s.},\quad \sup_{m\ge1}|V_m/b_m|\in L^p,\\
 J_n\to\infty&\quad\Longrightarrow\quad
 J_n^{-1/2}\max_{1\le m\le n}|V_m/b_m|\to0\ \text{in }L^p .
 \end{aligned}
\end{equation}
Indeed, the variables $Z_i=(\max_{j\le h}|V_j|/\sqrt h)^p$,
$h=2^{i+1}$, $i\ge0$, are uniformly integrable. Doob's inequality
for the submartingale $(|V_j|/\sqrt h-K)_+$ bounds
$\E[Z_i\ind{Z_i>(2K)^p}]$ by $C_p\E[(|V_h|/\sqrt h-K)_+^p]$.
On $2^i\le m<2^{i+1}$, regular variation gives
$|V_m/b_m|^p\le C z_i^{p/2} Z_i$, where $z_i=2^i/b_{2^i}^2$.
Comparison with the preceding block gives
$\sum_{2^i\le n}z_i\le C J_n$. If $J_\infty<\infty$, then
$\sum_i z_i^{p/2}\E Z_i<\infty$, proving the first assertion.
Otherwise $\beta=1/2$ and $\max_{2^i\le n}z_i=o(J_n)$
by~\eqref{eq:slowT} applied to $b$. In
$\E\max_{2^i\le n}(z_i/J_n)^{p/2}Z_i$, the part with $Z_i\le K$
therefore tends to zero for fixed $K$. The rest is bounded by
$C\sup_i\E[Z_i\ind{Z_i>K}]$, which tends to zero as $K\to\infty$.

\begin{proof}[Proof of Proposition~\ref{prop:singularweights}]
For $0<\eta<\min(\alpha,1)$, Potter's bound gives
\[
 \sum_{k\le n}p_{n,k}^2\le\max_{k\le n}w_k/H_n=O(n^{-\eta}).
\]
Thus Theorem~\ref{th:slln} applies. Write $t_j=w_j/H_{j-1}\sim\alpha/j$.
Testing Ces\`aro convergence against $1/x$ on $[u,v]\subset(0,\infty)$
as before~\eqref{eq:meanrow} gives
\begin{equation}\label{eq:fixedavgtest}
 \sum_{un<j\le vn}(a_j-a)t_j\longrightarrow0 .
\end{equation}
Hence $\ell\in\RV_0$. If $\alpha>1/2$ and $\theta<1/2$, then
$1-\M_g(z)=(z-\theta)/(z+\alpha-1)$ on $\Rea z\ge1/2$.
Theorem~\ref{th:diff} and Remark~\ref{rem:amplitudes} give
\eqref{eq:fixedfunctional} and fixed-time moment convergence.
For $\theta<1/2$, including $\theta=0$, squaring the integral
formula for $K_{\alpha,a}$ and applying Fubini's theorem gives
\begin{equation}\label{eq:powerV}
 \int_0^1 K_{\alpha,a}(1,x)^2\dd x
 =1+\frac{2a\alpha}{1-\theta}
     +\frac{2(a\alpha)^2}{(1-2\theta)(1-\theta)}=V_{\alpha,a}.
\end{equation}

\emph{The weighted martingale.}
The remaining cases have $\theta>0$, since $\alpha\le1/2$
implies $\theta\ge(1+a)/2>0$. We derive the decomposition for
all $\theta>0$, including $a=0$ for use in
Example~\ref{eg:fixedzero}. Choose $N\ge1$ so that $1+a_jt_j>0$ for
$j>N$. For $n\ge N$ define
\[
 \mathcal A_n=\prod_{j=N+1}^n(1+a_jt_j),\qquad
 M_n=\mathcal A_n^{-1}\sum_{k\le n}w_kX_k,\qquad
 c_n=\mathcal A_n/H_n,\qquad d_n=w_n/\mathcal A_n .
\]
Then $M_j-M_{j-1}=d_j\xi_j$ for $j>N$, as in~\cite[(3.3)]{MM}
for constant positive reinforcement. Since $H_j/H_{j-1}=1+t_j$,
\[
 \log(1+a_jt_j)-a\log(1+t_j)=(a_j-a)t_j+O(t_j^2).
\]
Summing and using~\eqref{eq:fixedslow} gives
$\mathcal A_n\sim c_{\mathcal A}H_n^a L_0(n)^{1-a}/\ell(n)$
with $c_{\mathcal A}>0$. Write $D=\alpha^a/c_{\mathcal A}$. Then
\begin{equation}\label{eq:weighted-asymptotics}
 d_n\sim D/b_n,\qquad c_nd_n=w_n/H_n\sim\alpha/n,
 \qquad c_n\sim\alpha b_n/(Dn).
\end{equation}

For $0\le m<N$ extend the martingale by $M_m=\E(M_N\mid\F_m)$.
Let $\Lambda_m=\sum_{N\le i<m}a_{i+1}c_i$ with empty sums equal
to zero. Summation by parts in $X_{i+1}=\xi_{i+1}+a_{i+1}c_iM_i$
for $i\ge N$ gives
\begin{equation}\label{eq:weighted-coefficients}
 S_m=S_{m\wedge N}+\Lambda_m M_m+R_m,\qquad
 R_m=\sum_{N<j\le m}(1-d_j\Lambda_j)\xi_j,\quad m\ge0 .
\end{equation}
With $c_j=0$ for $j<N$, Potter's bound gives
$c_{\lceil mx\rceil}/c_m\to x^{\theta-1}$ in $L^1(0,1)$.
Testing against $a_{\lceil mx\rceil+1}$ as in~\eqref{eq:fixedavgtest}
yields
\[
 \frac{\Lambda_m}{b_m}\longrightarrow
 L:=\frac{a\alpha}{D\theta},\qquad
 1-d_j\Lambda_j\longrightarrow 1-DL .
\]
When $a_j\ge0$ for all $j\ge2$, take $N=1$. Then
$B_m=1+w_1\Lambda_m$ by taking expectations with a positive start.

\emph{Diffusion for singular weights.}
Suppose $0<\theta<1/2$ and let $m=\lfloor nt\rfloor$.
For $j=\lceil nx\rceil$, Potter's bound with $\theta+\epsilon<1/2$
gives
\[
  (b_nd_j,1-d_j\Lambda_j)\ind{N<j\le m}
  \longrightarrow (Dx^{-\theta},1-DL)\ind{x\le t}
  \quad\text{in }L^2(0,\infty),
\]
where the left side is zero for $j\le N$.
Since $d_j$ is bounded and $b_n=o(\sqrt n)$, the maximal
coefficient after division by $\sqrt n$ tends to zero, as does
$b_nM_N/\sqrt n$.
The criterion following~\eqref{eq:cltcrit} and the truncation
argument after Lemma~\ref{lem:energy} therefore give, jointly
on compact time intervals,
\[
 \frac1{\sqrt n}\big(b_n M_m,R_m\big)
 \Rightarrow
 \left(D\int_0^t x^{-\theta}\dd\mathcal B_x,\,
             (1-DL)\mathcal B_t\right).
\]
Both limits use the same Brownian motion.
Applying~\eqref{eq:asreturn} to the deterministic sequence
$\Lambda$ gives $\Lambda_{\lfloor nt\rfloor}/b_n\to Lt^\theta$
locally uniformly. Now~\eqref{eq:weighted-coefficients}
gives~\eqref{eq:fixedfunctional}.

\emph{Critical and superdiffusive cases.}
For $\theta\ge1/2$, the coefficients of $R$ are bounded, so
\eqref{eq:innovationmoment} at a higher order permits the use of
\eqref{eq:fixedmax} for every $p\ge2$.
If $\theta=1/2$ and $I_n\to\infty$, then $J_n=I_n$,
$\sum_{N<j\le n}d_j^2\sim D^2I_n$ and~\eqref{eq:slowT} gives
$I\in\RV_0$ and $\ell(n)^2=o(I_n)$. The increments of $I$ are
bounded, so $I_{\iota_n(t)}/I_n\to t$ uniformly. The truncated
rows $(d_j\ind{N<j\le\iota_n(t)}/\sqrt{I_n})_j$ have vanishing
maximal entry and squared norms tending to $D^2t$.
By the same criterion and tightness argument,
$M_{\iota_n(\cdot)}/\sqrt{I_n}\Rightarrow D\mathcal B$ in $D([0,1])$.

Since the inverse clock visits every index through $n$, we obtain
\[
 \max_{1\le m\le n}
 \frac{|S_m/b_m-LM_m|}{\sqrt{I_n}}\longrightarrow0
 \quad\text{in probability}.
\]
Indeed, in~\eqref{eq:weighted-coefficients} use~\eqref{eq:fixedmax}
for $R$ and $\inf_m b_m>0$ for the bounded term $S_{m\wedge N}$. To replace $\Lambda_m/b_m$
by $L$, remove a fixed prefix and use tightness of
$\max_{m\le n}|M_m|/\sqrt{I_n}$. This proves~\eqref{eq:weightedsignedcrit}
since $LD=2a\alpha$. Now~\eqref{eq:linearreturn} with $J=I$
gives~\eqref{eq:fixedcriticalfunctional} jointly, using
$I_{\iota_n(t)}/I_{r_n}\to t$ uniformly and $I_{r_n}/I_n\to1$.
In both Gaussian cases~\eqref{eq:energymax} for the normalized
martingales and~\eqref{eq:fixedmax} for the critical remainder
give uniform integrability of all fixed-time powers.

Otherwise $\sum_{j>N}d_j^2<\infty$, so $M_m\to M_\infty$ almost
surely and its supremum has all finite moments by Doob's inequality
and~\eqref{eq:innovationmoment}. Since $\sum_j b_j^{-2}<\infty$,
\eqref{eq:fixedmax} gives $R_m/b_m\to0$ almost surely with supremum
in every finite $L^p$. Thus $S_m/b_m\to Z=LM_\infty$ and
\eqref{eq:asreturn} yields~\eqref{eq:fixednongaussianfunctional}.
As $\theta<1$, $\sum_{j>N}d_j=\infty$. Apply Lemma~\ref{lem:serieslaw}
with $V=M_N$ and $|m_j|\le\sup_i|a_i|<1$, then multiply by
$L\ne0$ to obtain the asserted properties of the law.
\end{proof}

\begin{proof}[Proof of Corollary~\ref{cor:twolog}]
The decomposition~\eqref{eq:weighted-coefficients} uses only
the conditional mean and holds here with $N=1$. For centered
fresh variables of variance $\sigma^2$ let $Z_n$ interpolate
the points
\[
 (0,0),\qquad \left(I_m/I_n,\, S_m/(b_m\sqrt{I_n})\right),\quad m\ge1.
\]
We first show that $Z_n\Rightarrow (2\alpha-1)\sigma\mathcal B$
in $C([0,H])$ for every finite $H>0$.

Suppose first that the fresh variables are bounded. For both
$X_j$ and $X_j^2-\sigma^2$ the conditional expectation given the
past is the same weighted average of the preceding variables
multiplied by $a$. The contraction argument in the proof of
Theorem~\ref{th:slln} applies to each sequence, since the rows
are the same and the martingale differences are bounded.
Thus $\E(\xi_j^2\mid\F_{j-1})\to\sigma^2$ almost surely.
Let $r$ be the first index with $I_r\ge H I_n$. The increments
of $I$ are bounded, so $I_r/I_n\to H$ and the mesh tends to zero.
As in the proof of Proposition~\ref{prop:singularweights}(ii),
the interpolation of $M_m/\sqrt{I_n}$ on this grid converges to
$D\sigma\mathcal B$. Indeed $\sum_{j\le m}d_j^2\sim D^2 I_m$,
the maximal normalized coefficient tends to zero, and
$d_j^2\le C b_j^{-2}=C(I_j-I_{j-1})$ for $j\ge2$.
Thus Lemma~\ref{lem:energy} applies to the successive truncations
after rescaling the bounded martingale differences. The initial
term $M_1/\sqrt{I_n}$ is negligible.
At grid times tending to $s,t$, orthogonality gives the limiting
covariance $D^2\sigma^2(s\wedge t)$ for the two normalized sums. For bounded inputs
$\E R_m^4=O(m^2)$ by~\eqref{eq:innovationmoment} after rescaling,
so the uniform integrability in~\eqref{eq:fixedmax} holds at $p=2$.
As $I_r/I_n\to H$, the same approximation up to $r$ and
$\Lambda_m/b_m\to L$ prove the assertion with $LD=2\alpha-1$.

For the truncation step we need a bound independent of the law of
the fresh variable. Each $X_j$ has that same law, so
$\E\xi_j^2\le\sigma^2$. By orthogonality, boundedness of
$1-d_j\Lambda_j$ and~\eqref{eq:weighted-asymptotics},
\[
 \E R_m^2\le C\sigma^2m,\qquad
 \E M_m^2\le C\sigma^2 I_m .
\]
On $h\le m<2h$, Doob's inequality bounds the expectation
of $\max |R_m/b_m|^2$ by $C\sigma^2 h/b_h^2$.
Summing over dyadic $h\le r$ as in~\eqref{eq:fixedmax} and
applying Doob's inequality to $M$ on $[1,r]$ give
\[
 \E\max_{1\le m\le r}|S_m/b_m|^2\le C\sigma^2 I_r ,
\]
since $\Lambda_m/b_m$ is bounded and $\inf_m b_m>0$.
Let $Z_n^{(K)}$ denote the interpolation obtained with the same
recall choices and fresh steps
$Y_j^{(K)}=Y_j\ind{|Y_j|\le K}-\E[Y_j\ind{|Y_j|\le K}]$.
The difference walk has centered fresh steps of variance
$v_K=\Var(Y_1\ind{|Y_1|>K})$. The maximal bound and linear
interpolation up to the first node at or above $H$ give
\[
 \E\sup_{0\le u\le H}|Z_n(u)-Z_n^{(K)}(u)|^2
 \le C v_K I_r/I_n\le C_H v_K\longrightarrow0
 \quad(K\to\infty)
\]
uniformly for large $n$. Since $\Var(Y_1^{(K)})\to1$, this proves
the assertion with only a second moment assumption.

For $t\in[0,A]$ take $H>1+A$. At $m=\lfloor n^t\rfloor$ we have
$I_m/I_n\to1$ and $b_m/\sqrt{n^t\log n}\to\sqrt t$ uniformly
away from zero. The latter ratio is at most $C\sqrt{t+1/\log n}$
on the whole interval. At $m=\lfloor x_n(t)\rfloor$ we have
$I_m/I_n\to t$ uniformly by monotonicity, and
$b_m/\sqrt{x_n(t)(\log n)^t}$ is bounded and tends to one
uniformly away from zero. On $[0,\delta]$ the first path, up to the common factor
$\sqrt{I_n/\log\log n}$, is bounded in absolute value by
$C\sqrt{\delta+1/\log n}\sup_{u\le H}|Z_n(u)|$.
The second is bounded by $C\sup_{u\le 2\delta}|Z_n(u)|$ for all
large $n$ with $\delta>0$ fixed. Both bounds vanish in probability
as $n\to\infty$ followed by $\delta\downarrow0$, since the
limiting process is continuous and starts at zero. Evaluating the same $Z_n$
at the two sets of nodes and using $I_n\sim\log\log n$ proves
\eqref{eq:twolog}.
\end{proof}

\subsubsection*{Zero average reinforcement}
Suppose~\eqref{eq:fixedcesaro} holds with $a=0$ and
$0<\alpha\le1/2$. In~\eqref{eq:weighted-coefficients}
we now have $\theta=1-\alpha\ge1/2$ and $\Lambda_m=o(b_m)$.
For every $T>0$ and $1\le p<\infty$,
\begin{equation}\label{eq:zeroexpansion}
 \frac1{\sqrt n}
 \left\|\max_{m\le nT}\left|S_m-\sum_{j\le m}\xi_j-\Lambda_m M_n\right|
 \right\|_p\longrightarrow0 .
\end{equation}
Indeed, let $Q_m=1+\max_{k\le m}|\Lambda_k|$.
Equation~\eqref{eq:asreturn} applied to $\Lambda$ gives
$Q_m=o(b_m)$, hence $Q_jd_j=o(1)$.
Both martingales
\[
 U_m=\sum_{N<j\le m} Q_jd_j\xi_j,\qquad
 \sum_{N<j\le m}\Lambda_jd_j\xi_j
\]
have maxima through $r_n=\lceil n\max(1,T)\rceil$ of order
$o(\sqrt n)$ in $L^p$ by Doob's inequality
and~\eqref{eq:innovationmoment} at order $p\vee2$.
The second estimate replaces $R_m$ by the innovation sum up to
a bounded prefix. For $m\le r_n$, summation by parts with
decreasing weights $Q_m/Q_j$ gives
\[
 |\Lambda_m(M_{r_n}-M_m)|\le 2\max_{k\le r_n}|U_k|.
\]
Finally $Q_{r_n}\|M_{r_n}-M_n\|_p\le
C_p Q_{r_n}(\sum_{n<j\le r_n}d_j^2)^{1/2}=o(\sqrt n)$ by
regular variation. This proves~\eqref{eq:zeroexpansion}.

If $\sum_{j>N}d_j^2<\infty$, the rescaled innovation path and
$M_n$ converge jointly to a Brownian motion and an independent
copy of $M_\infty$, by the change-of-law argument following
\eqref{eq:varianceerror}. Otherwise $\theta=1/2$ and
$s_n^2=\sum_{N<j\le n}d_j^2\sim D^2 I_n\to\infty$.
The same joint convergence holds with $M_n/s_n$ and an independent
standard normal variable. Indeed, the coefficient inner products
are bounded by
$\sum_{N<j\le n}d_j/(\sqrt n\,s_n)\sim 2D\ell(n)/s_n\to0$.
The criterion following~\eqref{eq:cltcrit} gives the joint
finite-dimensional limits, and Lemma~\ref{lem:energy} gives
tightness of the innovation path.

For Example~\ref{eg:fixedzero} take $N=1$. Then
$\sum_{j\ge2}a_jt_j<\infty$, so $\mathcal A_n\to A>0$,
$c_n\sim\alpha A n^{-\alpha}$ and $d_n\sim n^{\alpha-1}/A$.
Thus $M_\infty$ exists and has the stated distributional properties
by Lemma~\ref{lem:serieslaw}. When $\nu>0$,
$\Lambda_n\sim(\alpha A/\nu)n^\nu$, and otherwise
$\Lambda_n=O(1+\log n)$. Equation~\eqref{eq:zeroexpansion} gives
\eqref{eq:zeroexample} with $Y=(\alpha A/\nu)M_\infty$ at equality,
using monotonicity of $\Lambda$ for uniformity at zero.
If $\nu>1/2$, apply~\eqref{eq:fixedmax} to $R$ with $m^\nu$ in place
of $b_m$. Then~\eqref{eq:asreturn}
gives the strong limit with $Y=(\alpha A/\nu)M_\infty$.


\section*{Statements and Declarations}


\noindent\textit{Data availability.} No datasets were generated or
analysed for the mathematical results of this article.

\medskip
\noindent\textit{Use of artificial intelligence.}
The research questions, methodological framework, 
and organization of the manuscript are the authors' original work. 
The authors used ChatGPT (OpenAI) and Kimi (Moonshot AI) to polish the English, 
check for errors and inconsistencies, 
suggest revisions to the proofs, and especially identifying the relevant literature 
on the examples in Section \ref{sec:examples} and the Supplementary material.
 The authors evaluated all suggestions, revised the manuscript as appropriate, 
and take full responsibility for the content of the paper.

\medskip
\noindent\textit{Origin of the project.}
This project began in December 2017, when
Shaochen Wang asked what the asymptotic
behavior of the elephant random walk would be if the recalled
step were chosen according to a general sampling distribution. 
Research on the problem continued intermittently over the following years. 
Nearly nine years later, AI tools helped us revisit the model, explore it further, 
and develop the broader understanding presented in this paper.
We feel fortunate to have had the opportunity to pursue this
question for so long and to bring the work to its present form.


\clearpage
\begingroup
\makeatletter
\renewcommand{\addcontentsline}[3]{}
\makeatother
\begin{center}
{\large\bfseries Supplementary material\par}
\vspace{4pt}
\emph{Sampling densities and functional limits for elephant random walks}
\end{center}
\noindent
We use the notation and hypotheses of the main paper. Sections,
results, equations and examples numbered with an S belong to this
supplement. All other such references are to the main paper unless
a source is specified. Bibliographic references are numbered
separately with an S prefix.

\setcounter{section}{0}
\setcounter{equation}{0}
\setcounter{theorem}{0}
\setcounter{example}{0}
\renewcommand{\thesection}{S\arabic{section}}
\renewcommand{\theexample}{S\arabic{example}}

\suppsection{Further sampling laws}\label{sec:further}
The first two examples compare weights that decay on the scale
of the whole history with weights that concentrate near its end.
We then consider a moving singularity and independent choices
among several sampling rules.

\suppsubsection{Location and age}
For a function $w$ of bounded variation and positive integral,
the argument of Section~\ref{ex:windows} applies to
$p_{n,k}=w(k/n)/\sum_{i=1}^n w(i/n)$ with nonnegative $w$.
Use uniform recall if the denominator vanishes.
\begin{example}[Exponential weights and their effective window]\label{eg:exponentialwindow}
Alves et al.~\cite[(6)]{supp:AlvesExp} scale the decay length by the
elapsed time $n$. In the model of de Lacerda et al.~\cite[(1)--(2)]{supp:LacerdaMixed},
all steps since a given fraction of that time have equal weight.
Both rules use $x_{n,k}=k/n$ and
\begin{equation}\label{eq:expweights}
 w_{c,\lambda_0}(x)=
 \begin{cases} e^{-\lambda_0(1-x/c)},&0\le x<c,\\1,&c\le x\le1,
 \end{cases}
 \qquad Z=1-c+\frac{c(1-e^{-\lambda_0})}{\lambda_0},
 \quad 0<c\le1,\quad\lambda_0>0 .
\end{equation}
Here $c=1$ gives pure exponential weights. In the mixed model,
the breakpoint is $A=cn$. The normalizing factor $1/(nZ)$ in
\cite[(2)]{supp:LacerdaMixed} is based on integration. The discrete
normalizing sum is $nZ+O(1)$. Rounding $A$ by a bounded amount
changes the weight function uniformly by $O(n^{-1})$.

The effective rectangular window proposed
in~\cite[(8)--(9)]{supp:AlvesExp} and~\cite[(3)]{supp:LacerdaMixed}
has relative length $Z$. Its critical probability is strictly
larger than that of the original rule. More precisely,
\[
 \frac34<q_c<\frac{3+\sqrt{1-Z}}4 .
\]
Indeed $w=w_{c,\lambda_0}$ is nonconstant and nondecreasing,
so $w/Z$ strictly favors later steps over uniform recall.
This gives the lower bound by the stochastic ordering in
Section~\ref{ex:mixtures}. For the upper bound apply
\eqref{eq:windowbounds} with $c$ replaced by $Z$.
The density is bounded by $1/Z$ and is positive on the entire
interval, which excludes equality. Monotonicity also gives
diffusion for $q<1/2$ by Remark~\ref{rem:diff}.

For $c=1$, $\lambda_0=5$, $q=19/20$, this difference changes
the regime, as suggested by the simulations discussed
after~\cite[(3)]{supp:LacerdaMixed}. A random variable $U$ of density
$w/Z$ satisfies $\E U=4/5+1/(e^5-1)<81/100$.
The bound in terms of the mean gives $q_c<19/20$, so the
exponential walk is superdiffusive. The proposed window gives diffusion
since $Z<1/5$ and its critical probability exceeds $19/20$.
\end{example}

\begin{example}[$q$-exponential weights]\label{eg:qexp}
Moura et al.~\cite[(2), (7)--(8)]{supp:MouraQExp} use the full history
and start with $X_1=1$. Denote their shape parameter by $\eta$
to distinguish it from the copying probability $q$.
For $\eta>2$ and decay constant $\lambda_0>0$ (one in their paper),
the weights $[1+(\eta-1)\lambda_0(n-k)]^{-1/(\eta-1)}$
give~\eqref{eq:ageweights} with
\[
 h_n=n,\qquad \delta=\frac1{\eta-1},\qquad
 b=\frac1{(\eta-1)\lambda_0}.
\]
The effective window in~\cite[(9)--(10)]{supp:MouraQExp} leads to a
prediction of eventual diffusion. Its discrete length
$1/\max_k p_{n,k}$ is of order $n^{1-\delta}$.
Nevertheless, the probability of recalling one of the first
$\lfloor xn\rfloor$ steps tends to $1-(1-x)^{1-\delta}>0$
for every $0<x<1$. For the original sampling rule all three
regimes occur for each fixed $\eta>2$.
\end{example}

\begin{remark}\label{rem:applicationboundary}
At $\delta=1$ the sampling measures in~\eqref{eq:ageweights}
concentrate at one, but the collision probability is still of
order $(\log n)^{-2}$ for both proportional and power-law windows
\cite[Proposition~2 and Corollary~1]{supp:Cruz}. As noted in
Section~\ref{ex:draws}, Theorem~\ref{th:slln} applies.
For $\delta>1$ the newest step has limiting probability
$b^{-\delta}/H_\infty(b)>0$.

In the family of Example~\ref{eg:qexp}, $\delta=1$ corresponds
to $\eta=2$ and $\delta>1$ to $1<\eta<2$. At $0\le\eta<1$ the weights
$[1-(1-\eta)\lambda_0(n-k)]_+^{1/(1-\eta)}$ have a finite lag cutoff. At $\eta=1$ the rule is geometric,
$p_{n,k}=(1-r_{\rm age})r_{\rm age}^{n-k}/(1-r_{\rm age}^n)$, $r_{\rm age}=e^{-\lambda_0}$.
Then $\sum_k p_{n,k}^2\to(1-r_{\rm age})/(1+r_{\rm age})$.
Thus~\ref{hyp:int} fails, as does the collision criterion in
Theorem~\ref{th:slln} when $a\ne0$. The Brownian
limit for the geometric rule is due to Cruz-Su\'arez~\cite[Theorem~3]{supp:Cruz}.
In~\eqref{eq:expweights} the decay length grows with the history,
giving a nondegenerate limiting density.
\end{remark}

\suppsubsection{Preference for a fixed fraction of the history}
Fix $0<u<1$, $0<\kappa<1$, $b>0$ and $\sigma\in\{0,1\}$.
Let $t_n=un+\sigma\sqrt n$ and
\begin{equation}\label{eq:peak}
 p_{n,k}=\frac{(b+|k-t_n|)^{-\kappa}}{\sum_{i=1}^n(b+|i-t_n|)^{-\kappa}}.
\end{equation}
Both choices have limiting density
\[
 f(x)=\frac{|x-u|^{-\kappa}}{Z},\qquad
 Z=\frac{u^{1-\kappa}+(1-u)^{1-\kappa}}{1-\kappa}.
\]
To see this, observe that uniformly in $0\le l\le n$,
\[
 \sum_{k=1}^l(b+|k-t_n|)^{-\kappa}
 = n^{1-\kappa}\int_0^{l/n}|x-t_n/n|^{-\kappa}\dd x+O(1).
\]
By the variation estimate in Section~\ref{ex:windows}, the sum
differs from the integral of $(b+|y-t_n|)^{-\kappa}$ on $[0,l]$
by at most $2b^{-\kappa}$.
Removing $b$ costs at most
$2\int_0^\infty [y^{-\kappa}-(y+b)^{-\kappa}]\dd y<\infty$.
The integral over $[0,l/n]$ is H\"older continuous of order
$1-\kappa$ in both the upper endpoint and the center. This gives~\eqref{eq:rowcdferror} with
$\epsilon=(1-\kappa)/2$. Also $f_n\to f$ pointwise off $u$ and hence
in $L^1$ by Scheff\'e's lemma.

For Lemma~\ref{lem:rowtest}(i), take $P^0$ to be the restriction
of $P$ to $k\le uj/4$, where $P_{jk}=O(1/j)$. On the remaining
part $P^1$ of each row, for
$1<p_0<\min(2,1/\kappa)$,
\[
 j^{p_0-1}\sum_{uj/4<k<j}P_{jk}^{p_0}
 \le Cj^{\kappa p_0-1}
       \sum_{k<j}(1+|k-t_{j-1}|)^{-\kappa p_0}=O(1).
\]
Since $t_{n+1}-t_n\ge u$, each unit interval contains a bounded
number of centers. Hence the corresponding column sums satisfy
\[
 \sum_{k<j<4k/u}P_{jk}
 \le C k^{\kappa-1}\sum_{0\le l\le Ck}(1+l)^{-\kappa}=O(1).
\]
Thus the positive threshold is given by~\eqref{eq:mellin}, with
\[
 \M(z)=\frac{u^{z-\kappa}\mathrm B(z,1-\kappa)
       +\int_u^1 x^{z-1}(x-u)^{-\kappa}\dd x}{Z},\qquad \Rea z>0.
\]
The preceding distribution function bound therefore gives the
critical scale $\sqrt{n\log n}$ by~\eqref{eq:rowmellinerror}.

For $\sigma=1$ and $\kappa\ge1/2$, the column bound applies
and~\eqref{eq:rowtests} fails for every integrable envelope. Indeed, along $n=(4l)^2$ the cells containing
$t_n/n=u+1/(4l)$ are pairwise disjoint for all large $l$.
Each carries probability of order $n^{\kappa-1}$, of which the
allowed excess in~\eqref{eq:rowtests} is only $O(n^{1/s-1})$
for some $s>2$.
The required envelope masses would have divergent sum.

\suppsubsection{Random choices among sampling laws}
\begin{example}[Independent choices of the sampling rule]\label{eg:iidrules}
In~\eqref{eq:positive} let $(w_{j1},\ldots,w_{jJ})$, $j\ge2$, be i.i.d.\
nonnegative vectors, independent of the randomness generating the
walk, with $\sum_h\E w_{jh}=1$ and
$0<\underline a\le a\sum_h w_{jh}\le\overline a<1$ almost surely.
Take the cell masses of fixed admissible densities $f^{(h)}$.
Averaging each transition over the new vector gives the fixed
mixture with weights $w_h=\E w_{jh}$. For almost every fixed
environment the same weights enter~\eqref{eq:positive} by the
strong law. In fact, at and above criticality the conditional
mean response satisfies
\begin{equation}\label{eq:iidenvironment}
 B_n\sim b\,n^\rho \quad\text{for some environment-dependent } b>0 .
\end{equation}
Thus the conditional critical limit in~\eqref{eq:applicationscriticalclock}
is again $C_*\mathcal B$.

Indeed, for $r_{jk}^{(h)}=P^{(h)}_{jk}(k/j)^{\rho-1}$ we have
$\sum_{k<j}r_{jk}^{(h)}=O(1)$ by~\eqref{eq:small}. The cell bounds
in~\eqref{eq:splitrowbounds} give
$\max_{k<j}r_{jk}^{(h)}\le C(j^{d-\rho}+j^{1/p_0-1})=O(j^{-\eta})$
for some $\eta>0$. Hence $\sum_{k<j}(r_{jk}^{(h)})^2=O(j^{-\eta})$.
Apply the concentration estimate in the proof of
Theorem~\ref{th:slln} to the independent bounded centered variables
$\gamma_k-1$ with weights $j^{\eta/4}r_{jk}^{(h)}$. This gives
\[
 \sum_{k<j}r_{jk}^{(h)}(\gamma_k-1)=o(j^{-\eta/4})\qquad\as
\]
for every $h$. Also $\sum_{k<j}r_{jk}^{(h)}-\M_h(\rho)$ decays
at a polynomial rate by~\eqref{eq:rowmellinerror}.
Multiplying by $aw_{jh}/\gamma_j$ and summing over $h$ gives
$b_j^\circ=1+O(j^{-\eta'})$ for some $\eta'>0$.
Since $\inf_{j\ge2}\mu_j>0$ by the logarithmic moment estimate in
Section~\ref{sec:scales}, Proposition~\ref{prop:log}(ii) applies
with $\lambda=0$.
\end{example}

\suppsection{Retention of selected steps}\label{sec:retention}

\suppsubsection{Arbitrary retained sets}
Consider the model of Mulay, Sahasrabudhe and
Thacker~\cite[(1.3)--(1.4)]{supp:MST} with $0<q<1$ and $|b|<1$.
Draw an index uniformly from $\{1,\ldots,n\}$. On the retained set
$J_n$ copy or reverse the selected step with $a=2q-1$. On the
discarded set $E_n=\{1,\ldots,n\}\setminus J_n$ draw a fresh sign
of mean $b$. Thus $E_n=D_n$, $q=p$ and $b=2\lambda-1$ in their
notation. Write $d_n=|E_n|$ and $r_n=|J_n|/n$. Then
\[
 m_{n+1}=\frac an\sum_{k\in J_n}X_k+\frac{bd_n}{n}.
\]
The change in the probability of a positive step relative to uniform
recall with the same initial law is at most $(|a|+|b|)d_n/(2n)$. Hence the path laws are
equivalent when $\sum_n(d_n/n)^2<\infty$ by the likelihood-ratio
argument in Section~\ref{ex:mixtures} of the paper.
For arbitrary deterministic sets we study the centered walk
$U_n=S_n-\bar S_n$ with $\bar S_n=\E S_n$.

\begin{proposition}\label{prop:tamper}
Let $0<q<1$ and $|b|<1$.
\begin{enumerate}[label=\textup{(\roman*)}]
\item For arbitrary deterministic sets, $U_n/n\to0$ almost surely.
If $r_n\to r_*\in[0,1]$, then almost surely
\[
 m_n\longrightarrow v,\qquad S_n/n\longrightarrow v,\qquad
 v=\frac{b(1-r_*)}{1-ar_*}.
\]
If $b=0$, both limits are zero without assuming convergence of $r_n$.
\item Suppose $r_n\to r_*\in[0,1]$. If $r_*=0$, then
$U_{\lfloor n\cdot\rfloor}/\sqrt n\Rightarrow\sqrt{1-b^2}\,\mathcal B$
in $D([0,\infty))$.

If $r_*>0$, fill each of the finitely many empty $J_n$ with
$\{1,\ldots,n\}$ and take $r_n=1$ there when forming the
auxiliary array. The original sets still define the walk.
Assume that uniform sampling on the resulting sets satisfies
\ref{hyp:avg} with density $f$. Write $g=ar_* f$ and
$q_*=(1+ar_*)/2$.

For $q_*<q_c$ assume~\eqref{eq:spectral} if $a<0$. Then
\eqref{eq:functionaldiff} holds for $U$ with limit $\sqrt{1-v^2}\,G$.
For $q_*\ge q_c$ define $B,T$ by~\eqref{eq:y} using the filled
array with reinforcement $ar_n$ at step $n+1$. The functional
limits of Theorem~\ref{th:main} and Corollary~\ref{cor:clock}
hold for $U$, with Gaussian limits multiplied by $\sqrt{1-v^2}$.
In the summable case the amplitude is centered, non-Gaussian
and atomless, with full support.
\item For $b=0$ one may replace $U$ by $S$ in (ii), allowing a
constant shift of the summable amplitude. The recurrence and
escape conclusions of Remark~\ref{rem:amplitudes} apply.
\end{enumerate}
\end{proposition}

\begin{proof}
For $j=n+1$ let $C_{jk}=a\ind{k\in J_n}/n$ for $k<j$. Then
\[
 X_j-\E X_j=\sum_{k<j}C_{jk}(X_k-\E X_k)+\xi_j.
\]
The absolute row sums are at most $|a|<1$ and the squared row norms
at most $1/n$. The contraction argument in the proof of
Theorem~\ref{th:slln} gives $m_j-\E X_j\to0$ and $U_j/j\to0$
almost surely. Subtracting $v$ from the mean recursion leaves the
forcing term $(av-b)(r_n-r_*)=o(1)$ if $r_n\to r_*$. The same
contraction gives $\E X_j\to v$. For $b=0$ take $v=0$ and the
forcing vanishes for every sequence of sets.

If $r_*=0$, the subprobability rows $\ind{k\in J_n}/n$ have
histograms bounded by one with $L^1$ norms tending to zero,
giving $g=0$ in~\eqref{eq:signedrows}. For $r_*>0$ the filled
sampling rows have bounded histograms, hence satisfy~\ref{hyp:int}
and~\ref{hyp:early}. Use~\eqref{eq:signedrows} with multiplier
$ar_n$, or for $a>0$ use~\eqref{eq:positive} with mean reinforcement
$ar_*$ and $w_{n+1,1}=r_n/r_*$.

Let $\widetilde C$ be the coefficients after filling, with
$\widetilde C=C$ if $r_*=0$. In~\eqref{eq:W} use the matrix
$\widetilde C$ and the inputs
\[
 D_1=X_1-\E X_1,\qquad
 D_j=\xi_j+\sum_{k<j}(C_{jk}-\widetilde C_{jk})(X_k-\E X_k)
 \quad(j\ge2).
\]
Only a fixed finite prefix can differ from the innovations.
Since $1-m_j^2\to1-v^2$, the centered recursion at the end of
Section~\ref{sec:diff} gives the diffusive limit with
$s=\sqrt{1-v^2}$. On the divergent critical clock the same
factor follows from the proof of Lemma~\ref{lem:criticaltime}
using the criterion following~\eqref{eq:cltcrit}. Indeed,
\eqref{eq:visits} bounds each prefix coefficient by
$1/(y_k\sqrt{T_n})$, and the increment bounds are unchanged.
When $T_\infty<\infty$, the prefix coefficients converge by
\eqref{eq:visits} and~\eqref{eq:decay}. The limiting series
in~\eqref{eq:limitZ} has a bounded initial term and the same
tail coefficients as for the filled array. These coefficients are
square summable with divergent sum by the argument following
\eqref{eq:limitZ}. The initial term is measurable at the last
modified step, or at step one if there were no changes. Since
$|m_j|\le\max(|a|,|b|)<1$ for $j\ge2$, Lemma~\ref{lem:serieslaw}
and the maximal estimate in Section~\ref{sec:functional} apply.

For $b=0$, use $D_1=X_1$ and replace $X_k-\E X_k$ by $X_k$
in the finite adjustment. This adds a deterministic shift to the
summable limit. The conditional Gaussian convergence following
\eqref{eq:varianceerror} gives recurrence, and atomlessness gives
escape in the summable case.
\end{proof}

For exogenous random sets, independent of all draws used to
generate the walk, condition on $\mathcal J=\sigma(J_n:n\ge1)$.
Then $\bar S_n=\E(S_n\mid\mathcal J)$,
$m_j=\E(X_j\mid\F_{j-1}\vee\mathcal J)$ and $\xi_j=X_j-m_j$.
The velocity formula holds for every almost sure limit $r_*$
of $r_n$, including random limits. It applies to non-nested
exogenous sets (cf.~\cite[Remark~3]{supp:MST}) and recovers
\cite[Theorem~1.8]{supp:MST} for renewal sets in the parameter range
considered here.

\suppsubsection{Nested retention}
Suppose the decision to retain a step is made at its birth, so
$J_n=\{j\le n:I_j=1\}$ for $I_j\in\{0,1\}$. The retained displacement
then satisfies a scalar recursion. This gives the following conditional
limits directly from the indicators, independently of~\ref{hyp:avg}.

\begin{proposition}\label{prop:nested}
Let $0<q<1$ and $|b|<1$. Assume that the retention indicators
$(I_j)_{j\ge1}$ are deterministic or independent of all random
draws used to generate the walk, including $X_1$.
Suppose that for some $r_*\in(0,1]$
the series $\sum_{j\ge1}(I_j-r_*)/j$ converges almost surely.
Then $r_n\to r_*$ by Kronecker's lemma. Write $\theta=ar_*$,
$s_v=\sqrt{1-v^2}$ and $h_t(x)=\int_1^{t/x}u^{\theta-1}\dd u$
for $0<x\le t$. For almost every environment the following limits
hold conditionally on $\mathcal J$ for $U_n=S_n-\E(S_n\mid\mathcal J)$.
\begin{enumerate}[label=\textup{(\roman*)}]
\item If $\theta<1/2$, then in $D([0,\infty))$,
\begin{equation}\label{eq:nesteddiff}
 \frac{U_{\lfloor nt\rfloor}}{\sqrt n}\Rightarrow
 s_v\left[\int_0^t(1+\theta h_t(x))\dd\mathcal B_x
     +a\sqrt{r_*(1-r_*)}\int_0^t h_t(x)\dd\mathcal B'_x\right],
\end{equation}
where $\mathcal B$ and $\mathcal B'$ are independent Brownian motions.
\item If $\theta=1/2$, then in $D([0,1])$,
\begin{equation}\label{eq:nestedcrit}
 \left(\frac{U_{\lfloor n^t\rfloor}}{\sqrt{n^t\log n}}\right)_{0\le t\le1}
 \Rightarrow\left(\frac{s_v}{\sqrt{r_*}}\,\mathcal B_t\right)_{0\le t\le1}.
\end{equation}
\item If $\theta>1/2$, then $n^{-\theta}U_{\lfloor nt\rfloor}$
converges almost surely, locally uniformly in $t\ge0$, to $t^\theta Z$.
The conditional law of $Z$ is non-Gaussian, has full support and has no atoms.
\end{enumerate}
For $b=0$ we may replace $U$ by $S$, allowing a shift of $Z$.
\end{proposition}

\begin{proof}
Fix the environment. By Proposition~\ref{prop:tamper}(i),
$m_j\to v$ almost surely. Write $\zeta_1=X_1-\E(X_1\mid\mathcal J)$
and $\zeta_j=\xi_j$ for $j\ge2$. Define
\[
 \Phi_m=\prod_{i<m}(1+a I_{i+1}/i),\qquad
 M_m=\sum_{j\le m}I_j\zeta_j/\Phi_j,\qquad
 \Lambda_m=\sum_{i<m}\Phi_i/i .
\]
Taking logarithms gives $\Phi_m\sim c m^\theta$ with $c>0$,
since replacing $1/j$ by $1/(j-1)$ for $j\ge2$ costs a summable
error. The centered retained sum is $\Phi_m M_m$ by induction.
Summing the centered conditional means $a\Phi_i M_i/i$ as
in~\eqref{eq:weighted-coefficients} gives
\begin{equation}\label{eq:nestedrow}
 U_m=\sum_{j\le m}\left(1+a I_j\frac{\Lambda_m-\Lambda_j}{\Phi_j}\right)\zeta_j
 =a\Lambda_m M_m+\sum_{j\le m}(1-aI_j\Lambda_j/\Phi_j)\zeta_j .
\end{equation}

For $\theta<1/2$ the ratio $(\Lambda_m-\Lambda_j)/\Phi_j$ is at
most $C(1+h_1(j/m))$ and equals
$(1+o(1))[h_1(j/m)+O(1/j)]$ uniformly for $m\ge j\to\infty$.
Indeed, uniformly replace $\Phi_i/\Phi_j$ by $(i/j)^\theta$ up
to a relative $o(1)$ and compare the decreasing summand with its
integral. Since $h_1^2$ is integrable, the maximal coefficient
divided by $\sqrt n$ vanishes on bounded time intervals.
In the row inner products at $s,t$, use $I_j^2=I_j$ and the
Ces\`aro test preceding~\eqref{eq:meanrow} away from zero, then
remove the cutoff by the same integrable bound. The limiting
integrand on $(0,s\wedge t)$ is
$1+\theta(h_s+h_t)+a^2r_*h_sh_t$.
The criterion following~\eqref{eq:cltcrit} supplies the factor
$s_v^2$, giving~\eqref{eq:nesteddiff} in finite dimensions.
For tightness separate the two terms of the first sum
in~\eqref{eq:nestedrow}, factoring out $a$. Both coefficient
vectors increase coordinatewise from zero. After division by
$\sqrt n$ their squared norms tend to $t$ and
$tr_*\int_0^1 h_1^2$, respectively. For either sequence of
vectors $(c_m)$, monotonicity gives
$\|c_l-c_m\|_2^2\le\|c_l\|_2^2-\|c_m\|_2^2$ for $l\ge m$.
Use the squared norms as time parameters in Lemma~\ref{lem:energy},
merging repeated nodes.

If $\theta\ge1/2$, then $\Lambda_m\sim c m^\theta/\theta$.
The last sum in~\eqref{eq:nestedrow} is a martingale with bounded
coefficients and fourth moments $O(m^2)$ by~\eqref{eq:innovationmoment}.
Thus~\eqref{eq:fixedmax} applies with $p=2$ and $b_m=m^\theta$.
When $\theta=1/2$, partial summation gives
$\sum_{j\le m}I_j/\Phi_j^2\sim r_*\log m/c^2$.
The same Gaussian criterion and Lemma~\ref{lem:energy}, using these
squared norms divided by $\log n$ as time parameters, give
$M_{\lfloor n^t\rfloor}/\sqrt{\log n}\Rightarrow
s_v\sqrt{r_*}\,\mathcal B_t/c$. Indeed, the normalized squared norms at
$\lfloor n^t\rfloor$ converge to $r_*t/c^2$ uniformly on $[0,1]$
by monotonicity and continuity of the limit. The multiplier
$a\Lambda_{\lfloor n^t\rfloor}/\sqrt{n^t}$ is bounded and tends to
$ac/\theta$ uniformly away from zero.
Continuity at zero now gives~\eqref{eq:nestedcrit}.

For $\theta>1/2$, $M$ is bounded in $L^2$. Hence
$m^{-\theta}U_m\to Z=(ac/\theta)M_\infty$ almost surely by
\eqref{eq:fixedmax}, giving the locally uniform limit by separating
a finite prefix. Since $r_*>0$ and $\theta<1$, the coefficients
$I_j/\Phi_j$ are square summable but not absolutely summable.
Lemma~\ref{lem:serieslaw} gives the assertions on the conditional law.
For $b=0$, taking $\zeta_1=X_1$ in~\eqref{eq:nestedrow} gives the
uncentered limits.
\end{proof}

For $b=0$ the argument following~\eqref{eq:varianceerror} gives
recurrence in both Gaussian regimes. Conditional atomlessness gives
escape in absolute value for $\theta>1/2$.

The distinction between independent and predictable retention
matters for the conditional limits. Take $a=b=0$ and a fair
initial sign, so the signs are independent and fair. If $I_1=1$
and $I_{j+1}=\ind{X_j=1}$, the series in
Proposition~\ref{prop:nested} converges almost surely for $r_*=1/2$
by the $L^2$ martingale convergence theorem. Yet $\mathcal J$
reveals every sign, so $U_n=0$ for all $n$.

\begin{example}[Renewal and periodic retention]\label{eg:cycles}
As in~\cite[Definitions~1.3--1.4]{supp:MST}, a cycle retains $\tau$
steps and discards the next $\sigma$. Take the successive pairs
independent of the draws generating the walk. It suffices that
the pairs be i.i.d., with positive integer cycle lengths,
$\E\tau>0$ and $\E[(\tau+\sigma)^p]<\infty$ for some $1<p<2$.
This includes assumptions (A1)--(A2) there. For
$r_*=\E\tau/\E(\tau+\sigma)$ the cycle rewards
$\tau-r_*(\tau+\sigma)$ are centered and have finite $p$th
moment. Their sum over the first $k$ cycles is $o(k^{1/p})$
almost surely by the Marcinkiewicz--Zygmund strong law.
The $k$th cycle length is also $o(k^{1/p})$ almost surely by
Borel--Cantelli. Including the unfinished cycle thus gives
$e_n:=\sum_{j\le n}(I_j-r_*)=o(n^{1/p})$ almost surely.
Partial summation verifies the hypothesis of
Proposition~\ref{prop:nested}. For fair fresh signs and $0<q<1$ this gives the transition
proposed for the renewal model in~\cite[Problem~1.14]{supp:MST}.
The threshold is $1/2+1/(4r_*)$ if $r_*>1/2$, with only diffusion
otherwise. For $b\ne0$ the conditional mean may differ from $nv$.

For a periodic pattern with at least one retained step per period,
$e_n$ is bounded and we may center at $nv$, allowing a shift in
Proposition~\ref{prop:nested}(iii).
Indeed, $\bar S_m-mv$ is obtained from
the first sum in~\eqref{eq:nestedrow} by replacing $\zeta_1$ by
$\bar S_1-v$ and $\zeta_{j+1}$ by $(av-b)e_j/j$.
For $\theta<1/2$, bound the coefficients by $C(m/j)^\delta$
with $\max(0,\theta)<\delta<1/2$, giving
$\bar S_m-mv=O(m^\delta)$. For $\theta\ge1/2$ the coefficients
divided by $m^\theta$ converge for fixed $j$ and are bounded by
$Cj^{-\theta}$, so $(\bar S_m-mv)/m^\theta$ converges by domination.

For $\theta<1/2$ the variance at time one in~\eqref{eq:nesteddiff}
is, by the integrals in~\eqref{eq:powerV},
\[
 (1-v^2)\left(1+\frac{2\theta}{1-\theta}
       +\frac{2a^2r_*}{(1-\theta)(1-2\theta)}\right).
\]
For the periodic pattern $k=1$, $\mu=2$
in~\cite[Theorem~1.10(ii)]{supp:MST}, take $p=\lambda=1/2$.
All signs after the first are independent and fair, so the
variance under the normalization in (1.19) of that paper
is $1$, in agreement with the formula above.
\end{example}

\begin{example}[The position of the retained steps]\label{eg:positions}
Let $b=0$, $a=9/10$ and retain $\max(1,\lfloor n/3\rfloor)$
indices. Keeping the earliest gives $g=a\one_{(0,1/3)}$ and
$\M_g(1/2)=2a/\sqrt3>1$. Keeping the latest gives
$\M_g(1/2)=2a(1-\sqrt{2/3})<1$. Both arrays satisfy the row
conditions by Section~\ref{ex:windows}. By
Proposition~\ref{prop:tamper}(iii), the first walk escapes to
infinity in absolute value and the second visits every integer
infinitely often. In the first construction $E_n$ fails to increase under
inclusion, and in the second $J_n$ fails to increase. Thus both
are non-nested in the sense of~\cite[Definition~1.1]{supp:MST}. In the setting of
\cite[Problem~1.15]{supp:MST}, the same limiting retained fraction
$1/3$ can thus give different phases when the retained locations vary.

More generally, under Proposition~\ref{prop:tamper}(ii) with
$r_*>0$, the products $r_n f_n$ are indicators and a subsequence
converges almost everywhere to $r_* f$. Hence $f\le1/r_*$.
By~\eqref{eq:windowbounds},
\[
 2(1-\sqrt{1-r_*})\le r_*\,\M(1/2)\le 2\sqrt{r_*}.
\]
The latest and earliest sets attain the two bounds, respectively.
For $0<a<1$, superdiffusion requires $ar_*\,\M(1/2)>1$.
It is therefore possible for some choice of locations and $a$
exactly when $r_*>1/4$. When $r_*>3/4$ a single $a<1$ sufficiently
close to one works for every such limiting density.

For fair fresh signs the tightness bounds require no histogram
limit. Apply Proposition~\ref{prop:cap} with $c=r_*$,
reinforcement $ar_n$ at step $n+1$ and arbitrary sampling rows
when $J_n$ is empty. In particular, if $0<r_*\le1/4$, the rescaled
paths are tight for every $|a|<1$. If
$2ar_*\ge1+\sqrt{1-r_*}$, the one-time laws on the diffusive
scale are not tight and $\E S_n^2/n\to\infty$.
\end{example}

\suppsubsection{A vanishing fraction of discarded steps}
Return to deterministic sets $J_n$ with $d_n=o(n)$.
The retained histograms have $L^1$ distance
$2d_n/n$ from one for all large $n$. The centered fluctuations have the phase boundary
$q=3/4$ suggested in~\cite[Problem~1.13]{supp:MST}. The normalization
at this boundary can still depend on the discarded sets.
For $a<0$ the spectral condition follows from Remark~\ref{rem:diff}.
Let $\Psi_n=\prod_{i<n}(1+a/i)\sim n^a/\Gamma(1+a)$.
For $a\ge1/2$, write $R_n$ for the fraction of the response carried
by the discarded steps. For all large $n$, \eqref{eq:y} gives
\begin{equation}\label{eq:tamperloss}
 R_n=\frac1{B_n}\sum_{k\in E_n} y_k,\qquad
 \frac{B_{n+1}/\Psi_{n+1}}{B_n/\Psi_n}=1-\frac{aR_n}{n+a}.
\end{equation}
In particular $B_n=O(n^a)$, so $T_\infty=\infty$ at $a=1/2$.
By Proposition~\ref{prop:tamper}(iii), for $b=0$ the walk is
recurrent for $q\le3/4$ and escapes in absolute value for $q>3/4$.
Conditioning extends this conclusion to exogenous sets with
$d_n=o(n)$ almost surely. This treats the one-dimensional recurrence question
in~\cite[Problem~1.16]{supp:MST} for these sets, fair fresh signs
and $0<q<1$.

For $a\ge1/2$, the bound $0\le R_n\le1$ and~\eqref{eq:tamperloss} give
\[
 B_n\sim c n^a\quad(c>0)
 \quad\Longleftrightarrow\quad \sum_n R_n/n<\infty .
\]
Now $B\in\RV_a$ by Theorem~\ref{th:main}. For $0<s<a$, Potter's
bound gives $y_k/B_n\le C B_k/(kB_n)\le C n^{-s}k^{s-1}$ for
$1\le k\le n$. Summing the largest $d_n$ terms of this bound gives
$R_n\le C(d_n/n)^s$. Hence $d_n=O(n^\eta)$ with $0\le\eta<1$
preserves the classical normalizations of $U$ for every choice of
the discarded positions.

\begin{example}[Deleting the most recent steps]\label{eg:deletion}
Write $u_n=1+\log n$. Discard the latest $d_n\sim Dn/u_n^\beta$ steps with $D>0$ and
$0<\beta\le1$. Then $B_n/\Psi_n\to0$ for $a\ge1/2$.
Indeed, $1\le B_{i+1}/B_i\le1+a/i$ gives
$B_{i-d_i}/B_n=1+O(u_n^{-\beta})$ uniformly for $n-d_n\le i<n$.
Summing $y_{i+1}=a B_{i-d_i}/i$ over these $i$ yields
$R_n=(ad_n/n)(1+O(u_n^{-\beta}))$, so $\sum_n R_n/n$ diverges.
If eventually $d_n=\lfloor Dn/u_n\rfloor$, taking logarithms
in~\eqref{eq:tamperloss} gives $B_n\sim c n^a u_n^{-Da^2}$
since the error is $O(1/(nu_n^2))$ per step.

At $a=1/2$, define $H_n=nu_n^\beta/B_n^2$. Substitution of
$B_{n+1}/B_n=1+a(1-R_n)/n$ gives
\[
 B_n^2(H_{n+1}-H_n)=u_n^\beta R_n+\beta u_n^{\beta-1}+o(1)
 \longrightarrow D/2+\one_{\{\beta=1\}} .
\]
Summing against $B_n^{-2}$ and using $T_n\to\infty$ yields
$B_n^2T_n/(nu_n^\beta)\to V_\beta=2/(D+2\one_{\{\beta=1\}})$.
Since $v=0$ and $C_*=1$, \eqref{eq:functionallinearcrit} gives
\[
 \left(\frac{U_{\lfloor nt\rfloor}}{\sqrt{nu_n^\beta}}\right)_{t\ge0}
 \Rightarrow\bigl(\sqrt{V_\beta t}\,\mathcal Z\bigr)_{t\ge0}.
\]
For $D=1$ the variance at time one is $2/3$ if $\beta=1$ and
$2$ if $0<\beta<1$. For $a>1/2$, $U_n/n^a\to0$ almost surely.
\end{example}

\emph{Effect of centering.}
For $d_n=O(n^\eta)$, $0\le\eta<1$, the recursion for the mean gives
\[
 \bar S_{n+1}=(1+a/n)\bar S_n+bd_n/n-\frac an\sum_{k\in E_n}\E X_k .
\]
If $a\ge1/2$ and $\eta<a$, the increments of $\bar S_n/\Psi_n$
are $O(n^{\eta-1-a})$, hence absolutely summable. Thus centering
may be omitted, allowing a shift above criticality.
If $a<1/2$ and $d_n/\sqrt n\to d_\infty<\infty$, then
$\sum_{k\in E_n}\E X_k=o(\sqrt n)$ by Proposition~\ref{prop:tamper}(i).
Dividing by $\Psi_{n+1}$ and using Karamata's theorem gives
$\bar S_n/\sqrt n\to bd_\infty/(1/2-a)$, hence drift
$bd_\infty\sqrt t/(1/2-a)$ in the uncentered limit.
This includes the deterministic cases of~\cite[Theorem~1.7]{supp:MST}
in our parameter range. For larger sets the mean may dominate
the fluctuations. For instance, if $a=0$, $b\ne0$ and
$d_n\sim n^\eta$ with $1/2<\eta<1$, then $\bar S_n\sim bn^\eta/\eta$.
The steps after the first are independent in this case.
Hoeffding's inequality~\cite{supp:Hoeffding} gives
$\Prob(|U_n|>\epsilon n^\eta)\le2\exp(-c_\epsilon n^{2\eta-1})$,
so $S_n\sim bn^\eta/\eta$ almost surely by Borel--Cantelli.
With $d_n=1$ instead, the walk is recurrent by equivalence
with uniform recall. Thus even when $d_n/n\to0$, a bias in the
fresh signs can change recurrence at the same copying probability.

\suppsection{Other increment rules}\label{ex:extensions}

Urn models and stochastic approximation provide methods for
more general responses~\cite{supp:GM,supp:ZhangRecursive,supp:PR}. See also Zhang~\cite{supp:ZhangSA}.
We first identify the cases in which the conditional mean reduces
to~\eqref{eq:linear}.

\suppsubsection{Reduction to uniform recall}
\begin{example}[Affine responses]\label{eg:fixedaffine}
Consider the generalized walk of Maulik, Roy and
Sadhukhan~\cite[(2.5) and Example~2.5.1]{supp:MRS} or the multiple-extraction
walk of Podder and Roy~\cite{supp:PR}.
Let $\phi(u)=1/2+\lambda(u-1/2)$, $|\lambda|\le1$, and denote
the copying parameter by $p$. The fraction $U$ of positive signs
in the full history or in a uniform sample, with or without
replacement, satisfies $\E(2U-1\mid\F_n)=S_n/n$ for every admissible
sample size. Since
$\Prob(X_{n+1}=1\mid\F_n,U)=p\phi(U)+(1-p)(1-\phi(U))$, we obtain
\[
 m_{n+1}=(2p-1)\lambda S_n/n,\qquad q=\tfrac12[1+(2p-1)\lambda].
\]
The conditional mean identifies the sign law, so we recover
uniform recall with copying probability $q$. For a fixed sample
size $k$ without replacement the rule starts after $k$ independent
steps. When $0<q<1$, every such prefix has positive probability
under uniform recall with a fair start. Conditioning on it preserves
the Gaussian limits by the argument after~\eqref{eq:varianceerror}.
In the summable regime the conditional law of $Z$ still has no atoms
and has full support by Lemma~\ref{lem:serieslaw}. Averaging over
the finitely many prefixes gives the result for the prescribed
initial law. A nonlinear response generally depends on more than
the conditional mean of $U$.
\end{example}

\suppsubsection{Coordinate walks}
On $\mathbb Z^D$, choose the first step from the $2D$ directions
$\pm e_j$ with any initial law. Repeat the recalled direction with
probability $p\in(0,1)$ and take each other direction with probability
$(1-p)/(2D-1)$. This includes the uniform and smooth amnesia models
of Bertenghi~\cite{supp:BertenghiMulti} and Chen and Laulin~\cite{supp:ChenLaulin}.
For $\epsilon\in\{-1,1\}^D$, the projection $x\mapsto\epsilon^\top x$
gives a sign walk with copying probability
$q=p+(D-1)(1-p)/(2D-1)$. Thus the reinforcement parameter and
the positive threshold are
\[
 a=\frac{2Dp-1}{2D-1},\qquad
 p_c=\frac{1+(2D-1)/\M(1/2)}{2D}.
\]
For the switching model~\eqref{eq:positive}, recall $k$ with
probability $aP_{jk}/a_j$ and take $p_j=[1+(2D-1)a_j]/(2D)$.

The scalar limits in Theorems~\ref{th:slln}, \ref{th:diff}
and~\ref{th:main} and Corollary~\ref{cor:clock} extend to this walk
under the same conditions, including~\eqref{eq:spectral} for the
diffusive limit, with the same normalizations. A basis of sign projections
gives the strong laws and tightness with continuous limits.
In the summable case it gives convergence to $t^\rho\mathbf Z$
as in~\eqref{eq:uniformsummable}. Every sign projection of
$\mathbf Z$ has the corresponding non-Gaussian law.

For the Gaussian limits, write $V_j$ for the vector step and
$Y_j(e)=\ind{V_j=e}-1/(2D)$ for each direction $e$. Given the
full vector history,
\[
 \E(Y_j(e)\mid V_1,\ldots,V_{j-1})=\sum_{k<j}C_{jk}Y_k(e).
\]
The absolute row sums are uniformly less than one and~\ref{hyp:int}
gives polynomial decay of the squared row norms. The argument of
Theorem~\ref{th:slln} for bounded innovations thus gives conditional
direction probabilities tending to $1/(2D)$ almost surely. Adding
the probabilities of $\pm e_i$ gives the $i$th conditional second
moment. Mixed second moments vanish, so the conditional covariance
matrices of $V_j$ tend to $I_D/D$. Since the coefficients in~\eqref{eq:W}
are common to all coordinates, the criterion following~\eqref{eq:cltcrit}
applied to linear combinations of times and coordinates gives
$D$ independent copies of the scalar Gaussian limit divided by
$\sqrt D$.

\suppsubsection{Random increment sizes}
Let $(Y_j^+)$ and $(Y_j^-)$ be two i.i.d. sequences, independent
of each other and of the sign walk, with means $\mu_\pm$ and finite
variances $\sigma_\pm^2$. At time $j$ take $Y_j^+$ when $X_j=1$
and $Y_j^-$ otherwise. Write $S_m^Y$ for the sum of these increments.
Following the decomposition for smooth amnesia in
Coletti, Dos Santos and Valle~\cite[(2.4) and Theorems~2.1--2.4]{supp:CSV}, write
\[
 S_m^Y-md_Y=b_Y S_m+R_m^Y,\quad
 d_Y=\tfrac12(\mu_++\mu_-),\quad b_Y=\tfrac12(\mu_+-\mu_-),
 \quad\sigma_Y^2=\tfrac12(\sigma_+^2+\sigma_-^2).
\]
Here the centered remainder is
\[
 R_m^Y=\sum_{j\le m}
 \big[\ind{X_j=1}(Y_j^+-\mu_+)+\ind{X_j=-1}(Y_j^--\mu_-)\big].
\]
For recall of the largest of $m$ distinct indices as
in~\eqref{eq:maxsampling}, the laws of $L$ and $-L$, $L>0$,
give the random lengths of Dhillon, Ghosh and Kataria~\cite[Section~4]{supp:DGK}.

Replace $S_m$ by $S_m^Y-md_Y$ and keep the normalizations of the
sign walk. In~\eqref{eq:functionaldiff} the limit becomes
$b_YG+\sigma_Y\mathcal B'$ with $\mathcal B'$ a Brownian motion
independent of $G$. In~\eqref{eq:functionallinearcrit}
and~\eqref{eq:generalclock} multiply the limits by $b_Y$.
In~\eqref{eq:uniformsummable} convergence to $b_Yt^\rho Z$ holds
almost surely and in $L^2$. If $b_Y=0$, the centered partial sums
have limit $\sigma_Y\mathcal B'$ on the $\sqrt n$ scale in all
three regimes.

Indeed, conditionally on the signs, the process $(R_m^Y)_{m\ge0}$
has the law of the sum of two independent centered walks evaluated
at the respective counts $(m\pm S_m)/2$. By the strong law,
the rescaled counts converge locally uniformly to $t/2$.
Donsker's theorem~\cite[Theorem~14.1]{supp:BillConv} and continuity of
Brownian paths give the conditional limit $\sigma_Y\mathcal B'$
on the diffusive scale. The limiting law is deterministic, so
bounded convergence applied to products of bounded continuous
functions gives independence from the limiting sign process.

With all signs known initially, $R^Y$ is a martingale as the
sizes are revealed. The variables $(R_m^Y)^2/m$ converge in law
to $\sigma_Y^2\mathcal Z^2$ and their means tend to $\sigma_Y^2$
by conditioning on the counts. Thus they are uniformly integrable.
Under Theorem~\ref{th:main}, apply~\eqref{eq:fixedmax} with
$p=2$, $b=B$ and $J=T$.
If $T_\infty<\infty$, \eqref{eq:asreturn} gives zero limit for $R^Y$.
If $T_n\to\infty$, take $N_n=\max(n,\sigma_n(1))$.
Since $T_{N_n}=O(T_n)$, we obtain
\[
 \max_{1\le m\le N_n}\frac{|R_m^Y|}{B_m\sqrt{T_n}}
 \longrightarrow0\quad\text{in }L^2.
\]
This proves the assertion for~\eqref{eq:generalclock}.
In ordinary time the diffusive bound suffices since
$n=o(B_n^2T_n)$ by~\eqref{eq:slowT}.
For Proposition~\ref{prop:singularweights}(i) the conditional
argument above suffices. In parts~(ii) and~(iii) apply
\eqref{eq:fixedmax} with $b$ from~\eqref{eq:fixedslow} and
$J_n=\sum_{j\le n}b_j^{-2}$, taking $\sigma_n=\iota_n$ in part~(ii).
This gives the corresponding weak limits and, in part~(iii),
convergence almost surely and in $L^2$.

\suppsection{Majority voting on growing trees}\label{ex:broadcast}

K\"ursten~\cite{supp:Kursten} related the classical walk to clusters
in random recursive trees. We consider a tree in which the parent
of each vertex is chosen according to the sampling rule of the walk.
Give the root a fair sign. Vertex $n+1$ chooses parent $k$
with deterministic probability $p_{n,k}$, independently of the
history. Vertex $j\ge2$ inherits its parent's sign with
probability $(1+a_j)/2$ and flips it otherwise, independently
along the edges. The sum of the first $n$ signs is $S_n$ with
$C_{jk}=a_jp_{j-1,k}$. Let $e_n$ be the probability that the majority
of all $n$ signs misidentifies the root, with fair tie breaking.
This probability averages over the tree and the signs.
For uniform attachment with constant reinforcement the threshold
in the flip probability is $1/4$~\cite{supp:ADLV}.
For broadcasting and majority voting under degree-dependent
attachment see~\cite[Definitions~1--4]{supp:AHS}.

\begin{corollary}\label{cor:majority}
Suppose $\mathbf C$ has the form~\eqref{eq:positive} with component
conditions \ref{hyp:int}--\ref{hyp:avg}, and also \ref{hyp:early}
when $q\ge q_c$. For $q<q_c$ we also allow a single such rule with
$a_j\ge0$ satisfying~\eqref{eq:fixedcesaro}, where $q=(1+a)/2$.
Then
\[
 e_n\longrightarrow
 \begin{cases}
  1/2,& q<q_c\ \text{or}\ (q=q_c,\ T_\infty=\infty),\\
  \Prob(Z<0\mid X_1=1)\in(0,1/2),& q\ge q_c,\ T_\infty<\infty .
 \end{cases}
\]
For the fixed weights of Proposition~\ref{prop:singularweights}
with any $\alpha>0$, $a_j\ge0$ and $a>0$, the same two limits
apply in parts~(i)--(ii) and part~(iii), respectively, with
$Z$ from that proposition.
\end{corollary}
\begin{proof}
Condition on a positive root by symmetry. The Gaussian limits
are centered and nondegenerate. In the summable case the limit
law is atomless with full support. Thus ties have vanishing
probability and only the strict upper bound remains to be proved.

In both summable cases a positive multiple $V$ of $Z$ has the form
$X_1+\sum_{j\ge2}h_j\xi_j$ with $h_j\ge0$ and $h\in\ell^2$.
Use~\eqref{eq:limitZ} for the first assertion of the corollary.
For fixed weights take $V=M_\infty/w_1$ and $h_j=d_j/w_1$
with $N=1$ in Section~\ref{sec:fixedproof}. Write $V_m$ for
the partial sum through $m$.

Couple opposite roots using common parents. At birth $j$, copy
the parent with probability $a_j$ and otherwise use a fresh fair
sign common to both trees. The displacements are ordered at every
time, so their normalized limits satisfy $V^+\ge V^-$ almost surely.
By symmetry and atomlessness,
\[
 1-2\Prob(V^+<0)=\Prob(V^+>0>V^-).
\]
The innovations of either walk remain martingale differences
for the joint filtration, with conditional variances at most one.
Choose $m$ with $\sum_{j>m}h_j^2<1/4$. Given the joint history
through $m$, both tails then have mean zero and variance below
$1/4$. On any event in this history with $V_m^+\ge1$
and $V_m^-\le-1$, the conditional probability on the right is at
least $1/2$ by Chebyshev's inequality and a union bound.

If all $a_j>0$, the first $m-1$ births all copy with positive
probability, giving $V_m^\pm=\pm(1+\sum_{j=2}^m(1-a_j)h_j)$.
For fixed weights with some $a_j=0$, require every birth with
$a_j>0$ through $m$ to copy the root directly, an event of
probability $a_jw_1/H_{j-1}>0$ at each such birth. At the other
births choose each common sign opposite to the current weighted
subtotal of these signs, breaking ties freely. By induction its
absolute value is at most $\max_{j\le m}w_j=o(H_m)$, by the maximal
weight bound in Section~\ref{sec:fixedproof}. This finite
choice of signs has positive probability.
The weight of the copying vertices is at least
$\sum_{j=2}^m a_jw_j\sim aH_m$ by the Ces\`aro test
preceding~\eqref{eq:meanrow} and $L^1$ convergence of the histograms.
Since $V_m^\pm=M_m^\pm/w_1$ and
$H_m/\mathcal A_m\to\infty$ by~\eqref{eq:weighted-asymptotics},
the required inequalities hold for all sufficiently large $m$.
\end{proof}

\begin{example}[Scaled attachment]\label{eg:fixedscaled}
In the trees of Devroye, Fawzi and Fraiman~\cite{supp:DFF}, the parent
after relabelling is $1+\lfloor nU_n\rfloor$, where the $U_n$ are
independent with common density $f$. Thus $p_{n,k}=F(I_{n,k})$.
For constant reinforcement $0\le a<1$ and admissible $f$,
Corollaries~\ref{cor:fixed} and~\ref{cor:majority} give the flip
threshold $1-q_c$, with $e_n\to1/2$ at equality.

If $U_n$ is the $\beta$th power of a uniform variable, $\beta>0$,
then $w_k=k^{1/\beta}-(k-1)^{1/\beta}$.
For $0<\beta<2$ the threshold is $\beta/4$. For $\beta\ge2$
the array violates \ref{hyp:int} by Section~\ref{ex:rv}, but
$\alpha=1/\beta\le1/2$ gives $\theta>1/2$ whenever $a>0$.
Thus $\lim_n e_n\in(0,1/2)$ for $0<a<1$ by the fixed-weight
case of Corollary~\ref{cor:majority}. At $a=0$ the signs are
independent and $e_n\to1/2$.
\end{example}

\begin{example}[Two attachment rules at criticality]\label{eg:fixedhoppe}
Hoppe trees~\cite{supp:LN} have $w_1=\vartheta>0$ and $w_k=1$
for $k\ge2$. For constant $0\le a<1$, Section~\ref{ex:rv}
and Corollary~\ref{cor:majority} give the flip threshold $1/4$
for every root weight, with $e_n\to1/2$ at equality.
In~\eqref{eq:mixture} the limiting attachment density is also
uniform and the flip probability is $1/4$ for every $\gamma$.
Here $e_n\to1/2$ for $\gamma\le1$, while $\lim_n e_n<1/2$ for
$\gamma>1$.
\end{example}

\endgroup

\begingroup
\small

\begin{thebibliography}{99}
\setlength{\itemsep}{.3pt}
\setlength{\baselineskip}{10.5pt}
\bibitem{BaurMemory}
E. Baur, On a class of random walks with reinforced memory,
\doi{10.1007/s10955-020-02602-3}{\emph{J. Stat. Phys.}
\textbf{181} (2020), 772--802}.
\bibitem{BB}
E. Baur and J. Bertoin, Elephant random walks and their connection to P\'olya-type urns,
\doi{10.1103/PhysRevE.94.052134}{\emph{Phys. Rev. E} \textbf{94} (2016), 052134}.
\bibitem{Bercu}
B. Bercu, A martingale approach for the elephant random walk,
\doi{10.1088/1751-8121/aa95a6}{\emph{J. Phys. A Math. Theor.} \textbf{51} (2018), 015201}.
\bibitem{BL}
M. Bertenghi and L. Laulin, A universal scaling limit for diffusive amnesic step-reinforced random walks,
\doi{10.30757/ALEA.v22-19}{\emph{ALEA Lat. Am. J. Probab. Math. Stat.} \textbf{22} (2025), 517--536}.
\bibitem{BRO}
M. Bertenghi and A. Rosales-Ortiz, Joint invariance principles for
random walks with positively and negatively reinforced steps,
\doi{10.1007/s10955-022-02993-5}{\emph{J. Stat. Phys.}
\textbf{189} (2022), article~35}.
\bibitem{BertoinDonsker}
J. Bertoin, How linear reinforcement affects Donsker's theorem for
empirical processes,
\doi{10.1007/s00440-020-01001-9}{\emph{Probab. Theory Relat. Fields}
\textbf{178} (2020), 1173--1192}.
\bibitem{BertoinScaling}
J. Bertoin, Scaling exponents of step-reinforced random walks,
\doi{10.1007/s00440-020-01008-2}{\emph{Probab. Theory Relat. Fields}
\textbf{179} (2021), 295--315}.
\bibitem{BertoinNRBM}
J. Bertoin, Universality of noise reinforced Brownian motions,
in \emph{In and Out of Equilibrium 3: Celebrating Vladas Sidoravicius},
Progress in Probability \textbf{77}, Birkh\"auser, Cham, 2021,
\doi{10.1007/978-3-030-60754-8_7}{pp.~147--161}.
\bibitem{BertoinCounter}
J. Bertoin, Counterbalancing steps at random in a random walk,
\doi{10.4171/JEMS/1403}{\emph{J. Eur. Math. Soc.}
\textbf{26} (2024), 2655--2677}.
\bibitem{Billingsley}
P. Billingsley, \emph{Probability and Measure}, 3rd ed., Wiley,
New York, 1995.
\bibitem{BillConv}
P. Billingsley, \emph{Convergence of Probability Measures},
2nd ed., Wiley, New York, 1999.
\bibitem{BGT}
N. H. Bingham, C. M. Goldie and J. L. Teugels, \emph{Regular Variation}, Cambridge University Press, Cambridge, 1987.
\bibitem{BorgesGaussian}
G. M. Borges, A. S. Ferreira, M. A. A. da Silva, J. C. Cressoni,
G. M. Viswanathan and A. M. Mariz, Superdiffusion in a non-Markovian
random walk model with a Gaussian memory profile,
\doi{10.1140/epjb/e2012-30378-5}{\emph{Eur. Phys. J. B}
\textbf{85} (2012), article~310}.
\bibitem{ChenLaulin}
J. Chen and L. Laulin, Analysis of the smoothly amnesia-reinforced
multidimensional elephant random walk,
\doi{10.1007/s10955-023-03176-6}{\emph{J. Stat. Phys.}
\textbf{190} (2023), article~158}.
\bibitem{CGS}
C. F. Coletti, R. Gava and G. M. Sch\"utz, Central limit theorem and related results for the elephant random walk,
\doi{10.1063/1.4983566}{\emph{J. Math. Phys.} \textbf{58} (2017), 053303}.
\bibitem{CGSStrong}
C. F. Coletti, R. Gava and G. M. Sch\"utz, A strong invariance principle
for the elephant random walk,
\doi{10.1088/1742-5468/aa9680}{\emph{J. Stat. Mech. Theory Exp.}
(2017), 123207}.
\bibitem{Cressoni}
J. C. Cressoni, G. M. Viswanathan, A. S. Ferreira and M. A. A. da Silva, Alzheimer random walk model: Two previously overlooked diffusion regimes,
\doi{10.1103/PhysRevE.86.042101}{\emph{Phys. Rev. E} \textbf{86} (2012), 042101}.
\bibitem{CressoniPRL}
J. C. Cressoni, M. A. A. da Silva and G. M. Viswanathan,
Amnestically induced persistence in random walks,
\doi{10.1103/PhysRevLett.98.070603}{\emph{Phys. Rev. Lett.}
\textbf{98} (2007), 070603}.
\bibitem{Cruz}
H. Cruz-Su\'arez, Weighted-memory random walks: effective reinforcement and memory-induced anomalous transport,
\doi{10.1088/1751-8121/aea8ab}{\emph{J. Phys. A Math. Theor.} \textbf{59} (2026), 385003}.
\bibitem{Deny}
J. Deny, Sur l'\'equation de convolution $\mu=\mu\star\sigma$,
\emph{S\'eminaire
de th\'eorie du potentiel} \textbf{4} (1959--1960), exp.~5, 1--11.
\bibitem{DFF}
L. Devroye, O. Fawzi and N. Fraiman,
Depth properties of scaled attachment random recursive trees,
\doi{10.1002/rsa.20391}{\emph{Random Structures Algorithms}
\textbf{41} (2012), 66--98}.
\bibitem{DGK}
M. Dhillon, S. Ghosh and K. K. Kataria, On elephant random walk with delayed amnesia,
\pre{2606.21111v2}, 2026.
\bibitem{DK}
M. Dhillon and K. K. Kataria, On elephant random walk with random memory,
\doi{10.1016/j.spl.2025.110610}{\emph{Statist. Probab. Lett.} \textbf{230} (2026), 110610}.
\bibitem{FanQi}
X. Fan and Y. Qi, A generalized elephant random walk with
time-dependent memory, \pre{2610.16065v1}, 2026.
\bibitem{Folland}
G. B. Folland, \emph{Real Analysis: Modern Techniques and Their
Applications}, 2nd ed., Wiley, New York, 1999.
\bibitem{GLS}
G. Gripenberg, S.-O. Londen and O. Staffans,
\doi{10.1017/CBO9780511662805}{\emph{Volterra Integral and Functional Equations}},
Cambridge University Press, Cambridge, 1990.
\bibitem{GLR}
H. Gu\'erin, L. Laulin and K. Raschel,
A fixed-point equation approach for the superdiffusive elephant random walk,
\doi{10.1214/24-AIHP1534}{\emph{Ann. Inst. Henri Poincar\'e Probab. Stat.}
\textbf{62} (2026), 973--1005}.
\bibitem{GSLimited}
A. Gut and U. Stadtm\"uller, Variations of the elephant random walk,
\doi{10.1017/jpr.2021.3}{\emph{J. Appl. Probab.}
\textbf{58} (2021), 805--829}.
\bibitem{GSIncreasing}
A. Gut and U. Stadtm\"uller, The elephant random walk with gradually
increasing memory,
\doi{10.1016/j.spl.2022.109598}{\emph{Statist. Probab. Lett.}
\textbf{189} (2022), 109598}.
\bibitem{HH}
P. Hall and C. C. Heyde, \emph{Martingale Limit Theory and Its Application}, Academic Press, New York, 1980.
\bibitem{HLP}
G. H. Hardy, J. E. Littlewood and G. P\'olya,
\emph{Inequalities}, 2nd ed., Cambridge University Press, 1952.
\bibitem{Hayes}
N. D. Hayes, Roots of the transcendental equation associated with a
certain difference-differential equation,
\doi{10.1112/jlms/s1-25.3.226}{\emph{J. London Math. Soc.}
\textbf{25} (1950), 226--232}.
\bibitem{Hoeffding}
W. Hoeffding, Probability inequalities for sums of bounded random variables,
\doi{10.1080/01621459.1963.10500830}{\emph{J. Amer. Statist. Assoc.}
\textbf{58} (1963), 13--30}.
\bibitem{HX}
Z. Hu and S. Xue, The elephant random walk with proportionally growing recent memory,
\pre{2611.17664v1}, 2026.
\bibitem{Janson}
S. Janson, Functional limit theorems for multitype branching processes
and generalized P\'olya urns,
\doi{10.1016/j.spa.2003.12.002}{\emph{Stochastic Process. Appl.}
\textbf{110} (2004), 177--245}.
\bibitem{Kenkre}
V. M. Kenkre, Analytic formulation, exact solutions, and generalizations
of the elephant and the Alzheimer random walks,
\pre{0708.0034v2}, 2007.
\bibitem{Korshunov}
D. Korshunov, The key renewal theorem for a transient Markov chain,
\doi{10.1007/s10959-007-0132-8}{\emph{J. Theoret. Probab.} \textbf{21} (2008), 234--245}.
\bibitem{KU}
V. Kr\"atschmer and M. Urusov, A Kolmogorov--Chentsov type theorem on
general metric spaces with applications to limit theorems for
Banach-valued processes,
\doi{10.1007/s10959-022-01207-8}{\emph{J. Theoret. Probab.}
\textbf{36} (2023), 1454--1486}.
\bibitem{KT}
N. Kubota and M. Takei, Gaussian fluctuation for superdiffusive
elephant random walks,
\doi{10.1007/s10955-019-02414-0}{\emph{J. Stat. Phys.}
\textbf{177} (2019), 1157--1171}.
\bibitem{KM}
U. K\"uchler and B. Mensch, Langevin's stochastic differential equation
extended by a time-delayed term,
\doi{10.1080/17442509208833780}{\emph{Stochastics Stochastics Rep.}
\textbf{40} (1992), 23--42}.
\bibitem{KS}
U. K\"uchler and M. S{\o}rensen, Statistical inference for discrete-time
samples from affine stochastic delay differential equations,
\doi{10.3150/11-BEJ411}{\emph{Bernoulli}
\textbf{19} (2013), 409--425}.
\bibitem{LacerdaBias}
K. J. C. C. de Lacerda, J. C. Cressoni, G. M. Viswanathan
and M. A. A. da Silva, Log-periodicity can appear in a non-Markovian
random walk even if there is perfect memory of its history,
\doi{10.1209/0295-5075/130/20004}{\emph{EPL}
\textbf{130} (2020), 20004}.
\bibitem{LaulinReinforced}
L. Laulin, New insights on the reinforced elephant random walk using
a martingale approach,
\doi{10.1007/s10955-021-02834-x}{\emph{J. Stat. Phys.}
\textbf{186} (2022), article~9}.
\bibitem{Laulin}
L. Laulin, Introducing smooth amnesia to the memory of the elephant random walk,
\doi{10.1214/22-ECP495}{\emph{Electron. Commun. Probab.} \textbf{27} (2022), paper no.~54}.
\bibitem{MM}
A. Majumdar and K. Maulik, Functional limit theorems and phase transition for step reinforced random walks with regularly varying memory,
\pre{2505.05921v4}, 2025, revised 2026.
\bibitem{MouraQExp}
T. R. S. Moura, G. M. Viswanathan, M. A. A. da Silva,
J. C. Cressoni and L. R. da Silva, Transient superdiffusion in
random walks with a $q$-exponentially decaying memory profile,
\doi{10.1016/j.physa.2016.02.005}{\emph{Phys. A}
\textbf{453} (2016), 259--263}.
\bibitem{Nakano}
Y. Nakano, Elephant random walks and fractional Brownian motions, \pre{2612.01525v1}, 2026.
\bibitem{Nishiguchi}
J. Nishiguchi, Stability region and critical delay,
\pre{2109.10426v2}, 2022.
\bibitem{PR}
M. Podder and A. Roy, Elephant random walks with multiple extractions and
general reinforcement functions,
\doi{10.1007/s10959-025-01471-4}{\emph{J. Theoret. Probab.}
\textbf{39} (2026), article~17}.
\bibitem{RTT1}
R. Roy, M. Takei and H. Tanemura, The elephant random walk in the triangular array setting,
\doi{10.1017/jpr.2024.106}{\emph{J. Appl. Probab.} \textbf{62} (2025), 997--1009}.
\bibitem{RTT2}
R. Roy, M. Takei and H. Tanemura, Elephant random walk with varying memory,
\doi{10.1007/s13226-025-00900-8}{\emph{Indian J. Pure Appl. Math.} \textbf{57} (2026), 215--233}.
\bibitem{RudinFA}
W. Rudin, \emph{Functional Analysis}, 2nd ed., McGraw-Hill, New York, 1991.
\bibitem{ST}
G. M. Sch\"utz and S. Trimper, Elephants can always remember: Exact long-range memory effects in a non-Markovian random walk,
\doi{10.1103/PhysRevE.70.045101}{\emph{Phys. Rev. E} \textbf{70} (2004), 045101(R)}.
\bibitem{Shiozawa}
Y. Shiozawa, Limiting behaviors of generalized elephant random walks,
\doi{10.1063/5.0105789}{\emph{J. Math. Phys.} \textbf{63} (2022), 123504}.
\bibitem{SilvaWindow}
M. A. A. da Silva, J. C. Cressoni and G. M. Viswanathan,
Discrete-time non-Markovian random walks: The effect of memory
limitations on scaling,
\doi{10.1016/j.physa.2005.08.066}{\emph{Phys. A}
\textbf{364} (2006), 70--78}.
\bibitem{ZhangSA}
L.-X. Zhang, A stochastic algorithm approach for the elephant random walk
with applications, 2024, \pre{2405.12495v4}.
\end{thebibliography}
\endgroup


\clearpage
\clearpage
\begingroup
\small

\begin{thebibliography}{S99}
\setlength{\itemsep}{.3pt}
\setlength{\baselineskip}{10.5pt}
\bibitem[S1]{supp:ADLV}
L. Addario-Berry, L. Devroye, G. Lugosi and V. Velona,
Broadcasting on random recursive trees,
\doi{10.1214/21-AAP1686}{\emph{Ann. Appl. Probab.}
\textbf{32} (2022), 497--528}.
\bibitem[S2]{supp:AHS}
E. Althaus, L. Hartung and R. Steiner,
A random walk approach to broadcasting on random recursive trees,
\doi{10.1007/s10959-026-01519-z}{\emph{J. Theoret. Probab.}
\textbf{39} (2026), article~65}.
\bibitem[S3]{supp:AlvesExp}
G. A. Alves, J. M. de Ara\'ujo, J. C. Cressoni, L. R. da Silva,
M. A. A. da Silva and G. M. Viswanathan, Superdiffusion driven by
exponentially decaying memory,
\doi{10.1088/1742-5468/2014/04/P04026}{\emph{J. Stat. Mech. Theory Exp.}
(2014), P04026}.
\bibitem[S4]{supp:BertenghiMulti}
M. Bertenghi, Functional limit theorems for the multi-dimensional
elephant random walk,
\doi{10.1080/15326349.2021.1971092}{\emph{Stoch. Models}
\textbf{38} (2022), 37--50}.
\bibitem[S5]{supp:BillConv}
P. Billingsley, \emph{Convergence of Probability Measures},
2nd ed., Wiley, New York, 1999.
\bibitem[S6]{supp:ChenLaulin}
J. Chen and L. Laulin, Analysis of the smoothly amnesia-reinforced
multidimensional elephant random walk,
\doi{10.1007/s10955-023-03176-6}{\emph{J. Stat. Phys.}
\textbf{190} (2023), article~158}.
\bibitem[S7]{supp:CSV}
C. F. Coletti, R. S. Dos Santos and G. Valle,
Limit theorems for amnesic elephant random walks with random
increment sizes, \pre{2609.14871v1}, 2026.
\bibitem[S8]{supp:Cruz}
H. Cruz-Su\'arez, Weighted-memory random walks: effective reinforcement and memory-induced anomalous transport,
\doi{10.1088/1751-8121/aea8ab}{\emph{J. Phys. A Math. Theor.} \textbf{59} (2026), 385003}.
\bibitem[S9]{supp:DFF}
L. Devroye, O. Fawzi and N. Fraiman,
Depth properties of scaled attachment random recursive trees,
\doi{10.1002/rsa.20391}{\emph{Random Structures Algorithms}
\textbf{41} (2012), 66--98}.
\bibitem[S10]{supp:DGK}
M. Dhillon, S. Ghosh and K. K. Kataria, On elephant random walk with delayed amnesia,
\pre{2606.21111v2}, 2026.
\bibitem[S11]{supp:GM}
U. Gangopadhyay and K. Maulik, Almost sure convergence of randomized urn
models with application to elephant random walk,
\doi{10.1016/j.spl.2022.109642}{\emph{Statist. Probab. Lett.}
\textbf{191} (2022), 109642}.
\bibitem[S12]{supp:Hoeffding}
W. Hoeffding, Probability inequalities for sums of bounded random variables,
\doi{10.1080/01621459.1963.10500830}{\emph{J. Amer. Statist. Assoc.}
\textbf{58} (1963), 13--30}.
\bibitem[S13]{supp:Kursten}
R. K\"ursten, Random recursive trees and the elephant random walk,
\doi{10.1103/PhysRevE.93.032111}{\emph{Phys. Rev. E}
\textbf{93} (2016), 032111}.
\bibitem[S14]{supp:LacerdaMixed}
K. J. C. C. de Lacerda, L. R. da Silva, G. M. Viswanathan,
J. C. Cressoni and M. A. A. da Silva, A random walk model with a
mixed memory profile: Exponential and rectangular profile,
\doi{10.1016/j.physa.2022.127301}{\emph{Phys. A}
\textbf{597} (2022), 127301}.
\bibitem[S15]{supp:LN}
K. Leckey and R. Neininger, Asymptotic analysis of Hoppe trees,
\doi{10.1239/jap/1363784435}{\emph{J. Appl. Probab.}
\textbf{50} (2013), 228--238}.
\bibitem[S16]{supp:MRS}
K. Maulik, P. Roy and T. Sadhukhan, Asymptotic properties of generalized
elephant random walks, \pre{2406.19383v2}, 2024, revised 2026.
\bibitem[S17]{supp:MouraQExp}
T. R. S. Moura, G. M. Viswanathan, M. A. A. da Silva,
J. C. Cressoni and L. R. da Silva, Transient superdiffusion in
random walks with a $q$-exponentially decaying memory profile,
\doi{10.1016/j.physa.2016.02.005}{\emph{Phys. A}
\textbf{453} (2016), 259--263}.
\bibitem[S18]{supp:MST}
V. Mulay, N. Sahasrabudhe and D. Thacker, Tampered memory elephant
random walk on one-dimensional integer lattice,
\pre{2607.28614v1}, 2026.
\bibitem[S19]{supp:PR}
M. Podder and A. Roy, Elephant random walks with multiple extractions and
general reinforcement functions,
\doi{10.1007/s10959-025-01471-4}{\emph{J. Theoret. Probab.}
\textbf{39} (2026), article~17}.
\bibitem[S20]{supp:ZhangRecursive}
L.-X. Zhang, Central limit theorems of a recursive stochastic algorithm
with applications to adaptive designs,
\doi{10.1214/16-AAP1187}{\emph{Ann. Appl. Probab.}
\textbf{26} (2016), 3630--3658}.
\bibitem[S21]{supp:ZhangSA}
L.-X. Zhang, A stochastic algorithm approach for the elephant random walk
with applications, 2024, \pre{2405.12495v4}.
\end{thebibliography}
\endgroup
\end{document}